\documentclass[11pt]{amsart}
\usepackage{amssymb}
\usepackage{xcolor}
\usepackage{amsmath}
\usepackage{amsthm}
\usepackage{newtxtext,newtxmath,mathtools}
\usepackage{enumitem}
\usepackage{tikz}
\usetikzlibrary{arrows.meta}
\usepackage{needspace}
\setlist[enumerate]{leftmargin=1.5em}
\setlist[itemize]{leftmargin=1.5em}
\usepackage[a4paper,left=1in,right=1in,top=.75in,bottom=.75in]{geometry}

\AddToHook{cmd/normalsize/after}{%
  \setlength{\abovedisplayskip}{6pt plus 2pt minus 1pt}%
  \setlength{\belowdisplayskip}{6pt plus 2pt minus 1pt}%
  \setlength{\abovedisplayshortskip}{3pt plus 1.5pt minus 1pt}%
  \setlength{\belowdisplayshortskip}{4.5pt plus 1.5pt minus 1pt}%
}

\usepackage{hyperref}
\hypersetup{hidelinks}
\makeatletter
\def\section{\@startsection{section}{1}%
  \z@{.7\linespacing\@plus\linespacing}{.5\linespacing}%
  {\normalfont\bfseries\centering}}
\makeatother

\usepackage{caption}
\newtheorem{thm}{Theorem}[section]
\newtheorem{cor}[thm]{Corollary}
\newtheorem{lem}[thm]{Lemma}
\newtheorem{prop}[thm]{Proposition}
\newtheorem{defn}[thm]{Definition}
\theoremstyle{remark}
\newtheorem{rmk}[thm]{Remark}
\newcommand{\dd}{\mathrm{d}}

\numberwithin{equation}{section}

\newcommand{\supp}{{\mathrm{supp}}\,}
\begin{document}
	
\title[Threshold and geometry of gSQG Sadovskii patches]
{Sharp existence threshold and geometry of graph-type
Sadovskii patches for the generalized SQG equation}

\author[Chen Bai]{Chen Bai}
\address[Chen Bai]{\newline School of Mathematical Sciences, Laboratory of Mathematics and Complex Systems (MOE), Beijing Normal University, Beijing 100875, P.R. China}
\email{202631130023@mail.bnu.edu.cn} 

\author[Liutang Xue]{Liutang Xue}
\address[Liutang Xue]{\newline School of Mathematical Sciences, Laboratory of Mathematics and Complex Systems (MOE), Beijing Normal University, Beijing 100875, P.R. China}
\email{xuelt@bnu.edu.cn}

\author[Zhilong Xue]{Zhilong Xue}
\address[Zhilong Xue]{\newline Academy of Mathematics and Systems Science, Chinese Academy of Sciences, Beijing 100190, P.R. China}
\email{zhilongxue@amss.ac.cn}


\begin{abstract}
For the planar generalized surface quasi-geostrophic equation
with $0<\alpha<2$, we prove that weak traveling Sadovskii patch
pairs of graph type exist if and only if $\alpha<1$.
The patches have opposite unit strengths and are mirror images
across a horizontal axis. The upper patch is bounded by their common boundary segment
and the graph of a continuous function of bounded variation
that is positive in the interior of the segment and vanishes
at its endpoints.

For $0<\alpha<1$, we construct weak traveling pairs by maximizing
the energy at fixed impulse, with a unit amplitude bound and no
mass constraint. Every maximizer is a convex patch whose free arc
is real analytic and has strictly positive curvature away from
the contact endpoints. A scalar equation uniquely determines
the contact angle in terms of $\alpha$. As $\alpha\uparrow1$
with the impulse fixed at one, the maximizing patches flatten
and spread horizontally, and both the maximal energy and the
propagation speed tend to $2\log 2/\pi$.

For $1\le\alpha<2$, no weak traveling pair exists in this graph
class. The weak traveling-wave condition and contact with the
axis would force the first variation of the energy under an
impulse-preserving horizontal stretch to vanish, whereas the
Fourier representation gives a strictly positive derivative.
\end{abstract}
\maketitle
 
\begingroup
\setcounter{tocdepth}{1}
\tableofcontents
\endgroup
\clearpage

\section{Introduction}

In this paper, we consider the generalized surface quasi-geostrophic
(gSQG) equation in the plane
\begin{equation}\label{eq:gSQG}
 \begin{cases}
 \partial_t\theta+u\cdot\nabla\theta=0,\\
 u=\nabla^\perp\psi,\qquad \psi=(-\Delta)^{-1+\alpha/2}\theta,\\
 \theta|_{t=0}=\theta_0,
 \end{cases}
 \qquad (t,x)\in[0,\infty)\times\mathbb R^2.
\end{equation}
Here $\nabla^\perp=(\partial_{x_2},-\partial_{x_1})$, and the
scalar $\theta$ is transported by the divergence-free velocity
field $u$ that it induces.
This family of active scalar equations, also known as the
$\alpha$-SQG equations, was introduced by Pierrehumbert, Held and Swanson~\cite{PHS1994}
in their study of two-dimensional turbulence.

When $\alpha=0$, \eqref{eq:gSQG} reduces to the two-dimensional
incompressible Euler equations in vorticity form.
When $\alpha=1$, it becomes the inviscid surface quasi-geostrophic
(SQG) equation, which describes the evolution of potential
temperature on the horizontal boundary of a rapidly rotating,
uniformly stratified fluid with constant interior potential
vorticity~\cite{CMT,HeldEtAl1995}.
For $0<\alpha<1$, the gSQG equation interpolates between these
two models. This intermediate regime was studied by
C\'ordoba, Fontelos, Mancho and Rodrigo~\cite{CFMR2005}
in connection with finite-time singularity formation for patches.
The more singular regime $1<\alpha<2$ was investigated by
Chae, Constantin, C\'ordoba, Gancedo and Wu~\cite{CCCGW}.
More recently, Choi and Jung~\cite{ChoiJung} rigorously derived
the gSQG equation as the strong magnetic field limit of a
Vlasov--Fokker--Planck equation with Riesz interactions.

Throughout this paper, we consider $0<\alpha<2$. In this range,
the stream function and the velocity are given by
\begin{equation}\label{eq:BS}
 \psi=c_\alpha|\cdot|^{-\alpha}*\theta,\qquad
 u=c_\alpha\bigl(\nabla^\perp|\cdot|^{-\alpha}\bigr)*\theta,\qquad
 c_\alpha=\frac{\Gamma(\alpha/2)}
 {2^{2-\alpha}\pi\Gamma(1-\alpha/2)}.
\end{equation}
The parameter $\alpha$ measures the singularity of the velocity
law. Indeed, the operator mapping $\theta$ to $u$ has order
$\alpha-1$, and the velocity kernel is homogeneous of degree
$-1-\alpha$. In particular, the kernel is locally integrable
precisely when $\alpha<1$. For $\alpha\ge1$, we interpret the
derivative in \eqref{eq:BS} in the sense of distributions.

Our aim is to construct a class of traveling-wave solutions
to \eqref{eq:gSQG} and to understand how the singularity of
the velocity kernel affects their existence and geometry.
As we shall see, the loss of local integrability at $\alpha=1$
coincides with the sharp existence threshold for traveling
Sadovskii patches in the graph class considered below.

\subsection{Background}

For the two-dimensional Euler equations, smooth, compactly
supported initial vorticity gives rise to a unique global
classical solution~\cite{Holder,Wolibner}, and Yudovich's theory
yields global well-posedness for bounded and integrable initial
vorticity~\cite{Yudovich}. For the local theory of classical solutions to gSQG,
see~\cite{CMT,CCCGW,ChoiJungKim}.
Silvestre~\cite{Silvestre2026} recently showed that smooth
solutions of the SQG equation on \(\mathbb T^2\)
can develop singularities in finite time.
For the existence of global weak solutions to gSQG,
see~\cite{Resnick,CCCGW,LX2019,DLP2026,DRY2026}.

We call a weak solution of \eqref{eq:gSQG} a \emph{patch solution}
if it has the form
\[
 \theta(t,x)=\sum_{j=1}^{N}\kappa_j\,\mathbf 1_{\Omega_j(t)}(x)
 \qquad\text{for a.e. }(t,x),
\]
where the strengths \(\kappa_j\ne0\) are constant and \(\mathbf 1_A\)
denotes the indicator of \(A\). The open sets \(\Omega_j(t)\) are
pairwise disjoint, but their boundaries may meet.
Along a smooth interface across which \(\theta\) jumps,
the normal velocity equals the normal component of \(u\)
wherever \(u\) has a continuous trace.
For the two-dimensional Euler equations,
Chemin~\cite{Chemin} and Bertozzi and Constantin~\cite{BC93}
proved that vortex patch boundaries retain their \(C^{k,\gamma}\)
regularity for all time, for every integer \(k\ge1\) and \(0<\gamma<1\).
For gSQG patches, the local regularity theory relies on contour
dynamics. Following Rodrigo's work on smooth SQG fronts~\cite{JL},
Gancedo~\cite{G2008}
and Chae et al.~\cite{CCCGW} developed the theory for
\(H^k\) boundaries, with \(k\ge3\) for \(0<\alpha\le1\)
and \(k\ge4\) for \(1<\alpha<2\), respectively.
Subsequent work relaxed the regularity assumptions on
patch boundaries~\cite{G2021,GNP2022,ChenSun2026}.
For local regularity and finite-time singularity formation
in the half-plane patch problem,
see~\cite{KYZ,KRYZ,G2021,Zlatos2025}. On the plane,
Jeon and Zlato\v{s}~\cite[Theorems~1.6 and~1.7]{JeonZlatos}
established local well-posedness for a class of patches with
\(H^2\) boundaries and constructed examples of finite-time
singularity formation for \(0<\alpha\le1/3\).
Their framework allows exterior contact, including the case
of two patches of opposite sign sharing a boundary segment.
By Theorem~\ref{thm:geometry}, the traveling patches
constructed here have corners at both endpoints of the
contact segment and hence lie outside this \(H^2\) class.
For the effect of the opening angle on the initial bending
of a single corner-like gSQG patch, see~\cite{JJcorners}.

We now turn to patches that move by rigid rotation or
translation. Uniformly rotating patches are also known
as \emph{\(V\)-states}.
For the two-dimensional Euler equations, the classical
Kirchhoff ellipses form the \(m=2\) branch of \(V\)-states
bifurcating from the unit disk. Following the numerical work
of Deem and Zabusky~\cite{DZ1978}, Burbea~\cite{Burbea}
constructed local branches with \(m\)-fold symmetry for
every \(m\ge3\). Hmidi, Mateu and Verdera~\cite{HMV2013} revisited the bifurcation
argument and proved that the boundaries are smooth. 
Castro, C\'ordoba and G\'omez-Serrano~\cite{CCG}
further established their real analyticity. Hassainia,
Masmoudi and Wheeler~\cite{HMW2020} continued these branches globally.
Further branches bifurcate from ellipses~\cite{CCG,HM2016}
and annuli~\cite{dHHMV2016,HMdeg2016,HR2017,WXZ2026}.
For corner singularities of rotating vortex patches,
see~\cite{WZZ2026,HTZ2026}.
For gSQG, local branches of \(V\)-states bifurcate from
the unit disk for \(0<\alpha<1\)~\cite{HH2015} and
\(1\le\alpha<2\)~\cite{ADJ2014}. Their boundaries are
real analytic~\cite{CCG}. Doubly connected \(V\)-states
bifurcate from annuli for \(0<\alpha\le1\)
\cite{FZT2016,Renault2017}.
Hmidi, L. Xue and Z. Xue constructed rotating gSQG
patches in the unit disk~\cite{HXX2023} and developed
a unified approach to bifurcation from disks and annuli
for a class of active scalar equations~\cite{HXX2026,HXXAnn2026}.
For broader accounts, see the survey by
Garc\'ia~\cite{Garcia2026} and the monograph by
Hmidi~\cite{Hmidi2026}.

\begin{figure}[htbp]
\centering
\begin{tikzpicture}[x=1cm,y=1cm,font=\small]
 \definecolor{upperphase}{RGB}{34,82,121}
 \definecolor{lowerphase}{RGB}{157,74,31}
 \foreach \s in {0,5,10}{
  \draw[black!50,thin] (\s-2.05,0)--(\s+2.05,0);
 }
 \foreach \sign/\tone/\value in {1/upperphase/{+1},-1/lowerphase/{-1}}{
  \begin{scope}[yscale=\sign]
   \draw[draw=\tone,fill=\tone!12,thick] (0,.72) ellipse (1.39 and .51);
   \node[text=\tone] at (0,.72) {\(\value\)};
   \draw[draw=\tone,fill=\tone!9,thick] (3.76,0)
     arc[start angle=180,end angle=0,radius=1.24] -- cycle;
   \draw[draw=\tone,fill=\tone!12,thick] (8.25,0)
     .. controls (9.28,1.59) and (10.93,1.59) .. (11.75,0) -- cycle;
   \node[text=\tone] at (10,.56) {\(\value\)};
  \end{scope}
 }
 \draw[black!60,thin] (3.76,0)--(6.24,0);
 \draw[black,very thick] (8.25,0)--(11.75,0);
 \node[text=upperphase] at (5,.57) {\(\theta_0>0\)};
 \node[text=lowerphase] at (5,-.57) {\(\theta_0<0\)};
 \node at (0,-1.62) {(a) Separated patches};
 \node at (5,-1.62) {(b) Dipole with zero trace};
 \node at (10,-1.62) {(c) Sadovskii patches};
\end{tikzpicture}
\caption{Three translating dipoles, shown schematically. In (b) the
scalar tends to zero from both sides of the common diameter. In (c)
its one-sided limits differ by two along the bold segment.}
\label{fig:intro-dipoles}
\end{figure}
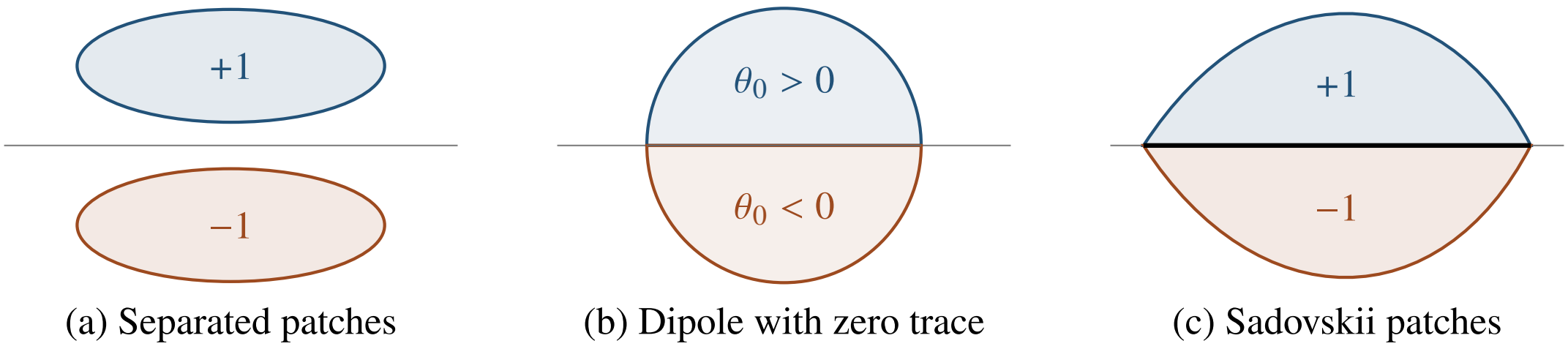

We are primarily interested in \emph{traveling patch solutions}
of the form
\[
 \theta(t,x)=\theta_0(x-ct e_1),\qquad e_1=(1,0),
\]
where \(\theta_0\) is the patch profile and \(c\) is the speed of
propagation. In the moving frame, stationarity gives
\((u-ce_1)\cdot n=0\) on smooth portions of the patch boundary
where the scalar jumps and the velocity has a continuous trace.
We focus on dipoles satisfying the odd symmetry
\(\theta_0(x_1,-x_2)=-\theta_0(x_1,x_2)\). The positive and negative
regions are therefore mirror images across the axis of travel.
In Figure~\ref{fig:intro-dipoles}, panels (a) and (c) depict
traveling patch pairs, while (b) shows a dipole with a continuous
scalar profile.

\noindent

For~patches of unit strength, the scalar takes the values \(1\)
and \(-1\) on the upper and lower patches, respectively, and
vanishes elsewhere.
Traveling pairs of separated patches, as in
Figure~\ref{fig:intro-dipoles}(a), exist for every
\(0\le\alpha<2\).
For the Euler equations, Turkington~\cite{Turkington1983}
and Burton~\cite{Burton88} constructed symmetric vortex
pairs by variational methods. For further results on
vortex pairs with prescribed impulse,
see~\cite{Burton2021,Wang2024}.
For \(0\le\alpha<1\), Hmidi and Mateu~\cite{MR3607460}
obtained a local branch of traveling patch pairs by
desingularizing a translating pair of point vortices.
In the Euler case, Garc\'ia and Haziot~\cite[Theorem~6.2]{GaHa}
continued this branch globally.
Cao, Qin, Zhan and Zou obtained separated patches by rearrangement
for \(0<\alpha\le1\) \cite[Theorem~1.5]{CQZZ.2023} and by perturbing
point vortices for \(1\le\alpha<2\)
\cite[Theorem~1.2]{CQZZ.2021.JDE}.
For further results on Euler vortex pairs,
see~\cite{FHMpairs}.

Beyond the patch setting, traveling dipoles with continuous
scalar profiles may have positive and negative regions sharing
a common boundary segment, as in Figure~\ref{fig:intro-dipoles}(b).
The classical example for the two-dimensional Euler equations
is the Lamb--Chaplygin dipole~\cite{Lamb}, whose vorticity
changes sign continuously across the common diameter of
two half-disks.
For the variational characterization and stability of
this dipole, see~\cite{AbeChoi2022,ACJ2025,AJQZ2026,ACJQ2026}.
Cao, Qin, Zhan and Zou~\cite[Theorem~1.1]{MR4565676}
constructed analogous circular dipoles for gSQG throughout
\(0<\alpha<2\). For other constructions of SQG dipoles,
see~\cite{MurakiSnyder2007,JohnsonCrowe2023}.

The Sadovskii dipole combines the constant strengths of
opposite sign in Figure~\ref{fig:intro-dipoles}(a) with the
contact along a segment in Figure~\ref{fig:intro-dipoles}(b).
Across the interior of this segment, the scalar passes
continuously through zero for the circular dipoles, whereas
for the Sadovskii dipole the one-sided traces satisfy
\(\theta_0(x_1,0^\pm)=\pm1\).

For early studies of the Sadovskii dipole in the
two-dimensional Euler equations,
see~\cite{SADOVSKII.1971,Saffman.Tanveer.1982,MR0734586,Overman1986}.
In their work on singular vortex patches, Elgindi and
Jeong~\cite{ElgindiJeong2023} raised the question of
the existence of traveling vortex patches with odd symmetry
and right-angle corners.
Huang and Tong~\cite{HuangTong} constructed a Sadovskii
dipole by a fixed point argument for a free boundary problem
and proved that the free arc meets the axis orthogonally.
Independently, Choi, Jeong and Sim~\cite{Choi.In-Jee.Sim.2025}
proved existence by maximizing the energy at fixed impulse
under an upper bound on the circulation.

Numerical studies~\cite{Pierrehumbert1980,MR0734586}
suggest that a Sadovskii dipole may arise as the gap
between two traveling vortex patches closes.
Whether the global branch of traveling patch pairs
constructed by Garc\'ia and Haziot~\cite{GaHa} approaches
such a dipole remains open
(see also~\cite[Section~1.1.2]{Choi.In-Jee.Sim.2025}).

The Sadovskii dipole also arises as a limiting profile
in three-dimensional Euler flows. Following a scenario proposed by Childress, Gilbert and
Valiant~\cite{CGV2016}, del Pino, Juneman, Musso and
Wei~\cite{DelPinoJunemanMussoWei2026} constructed a pair
of colliding vortex rings for the axisymmetric Euler
equations without swirl whose rescaled cores converge
to the two lobes of a Sadovskii dipole as \(t\to\infty\). 
Their construction relies on the linearized nondegeneracy
of a normalized Sadovskii patch modulo horizontal translation,
proved by del Pino, Musso and Wei~\cite{DelPinoMussoWei2026}.

For the planar Euler equations, Abe, Choi, Jeong, Sim and
Woo~\cite{ACJSW} placed the Lamb--Chaplygin and Sadovskii
dipoles in a common variational framework by prescribing
the impulse and the \(L^p\) norm of the vorticity without
imposing a mass constraint. The two dipoles correspond to
\(p=2\) and \(p=\infty\), respectively.
Huang and Tong~\cite[Theorems~1.5 and~1.6]{HuangTongDuality}
established a dual formulation in terms of the stream
function and proved real analyticity of the free boundary
of every maximizer away from the contact endpoints.
In the patch case, Qin, Sim and
Woo~\cite[Theorem~1.5]{QSWrigidity} proved that every
maximizing patch is convex and that its free arc has
strictly positive curvature away from the endpoints.

These results naturally lead us to ask for which
\(\alpha\in(0,2)\) the gSQG equation admits traveling Sadovskii
patch pairs of the form shown in Figure~\ref{fig:intro-dipoles}(c).
When such pairs exist, is every maximizing patch convex,
with a real analytic free arc of strictly positive curvature
away from the endpoints? How does the contact angle depend
on \(\alpha\)? In this paper, we answer all these questions.

\subsection{Main results}

We address these questions for Sadovskii pairs whose upper patch
is bounded by the \(x_1\)-axis and a graph. Write
\(\mathbb R^2_+=\{x_2>0\}\) and \(x^*=(x_1,-x_2)\).
For \(c\in\mathbb R\), we seek solutions to \eqref{eq:gSQG} of the form
\begin{equation}\label{eq:TW}
 \theta(t,x)=\theta_0(x-ct e_1),\qquad
 \theta_0=\mathbf 1_\Omega-\mathbf 1_{\Omega^-},\qquad
 \Omega^-=\{x^*:x\in\Omega\}.
\end{equation}
We say that a patch pair of the form \eqref{eq:TW} belongs to
the \emph{graph class} if, after a horizontal translation,
its upper patch admits the representation
\begin{equation}\label{eq:graph-class}
 \begin{gathered}
  \Omega=\{(x_1,x_2): |x_1|<a,\ 0<x_2<f(x_1)\},\qquad a>0,\\
  f\in C([-a,a])\cap BV((-a,a)),\qquad
  f>0\ \text{on }(-a,a),\qquad f(\pm a)=0.
 \end{gathered}
\end{equation}
The graph of \(f\) over \((-a,a)\) is the \emph{free arc},
and the two patches share the \emph{contact segment}
\[
 \overline{\Omega}\cap\overline{\Omega^-}=[-a,a]\times\{0\}.
\]
We impose no symmetry or monotonicity on \(f\).

Let \(u\) be the velocity induced by \(\theta_0\) through
\eqref{eq:BS}. In the moving frame, the usual weak formulation
of \eqref{eq:gSQG} reduces to a stationary condition on the
profile \(\theta_0\). Accordingly, we call \eqref{eq:TW} a
\emph{weak traveling pair} of speed \(c\) if
\begin{equation}\label{nonexist:eq:weak-travel}
 \int_{\mathbb R^2}\theta_0(x)(u(x)-ce_1)\cdot\nabla\eta(x)\,\dd x=0
 \qquad\text{for every }\eta\in C_c^\infty(\mathbb R^2).
\end{equation}
The weak formulation \eqref{nonexist:eq:weak-travel} remains
meaningful even for \(1\le\alpha<2\), where the velocity kernel
in \eqref{eq:BS} is no longer locally integrable. For the graph
profiles considered here, the induced velocity still belongs to
\(L^1_{\mathrm{loc}}(\mathbb R^2)\)
(see Section~\ref{sec:nonexistence}).

To construct traveling pairs, we maximize the energy on the upper
half-plane. Recall from \eqref{eq:BS} that the stream function is
obtained by applying the Riesz potential
\((-\Delta)^{-1+\alpha/2}\) of order \(2-\alpha\) to the scalar.
For scalars odd in \(x_2\), this relation can be expressed entirely
on the upper half-plane through the~Green~kernel
\begin{equation}\label{eq_G}
 G(x,y)=c_\alpha\bigl(|x-y|^{-\alpha}-|x-y^*|^{-\alpha}\bigr)>0,
 \qquad x,y\in\mathbb R^2_+,\quad x\ne y.
\end{equation}
For a nonnegative measurable density \(\omega\) on \(\mathbb R^2_+\),
define its impulse and energy by
\[
 P(\omega)=\int_{\mathbb R^2_+}x_2\omega(x)\,\dd x,\qquad
 E(\omega)=\frac12\iint_{\mathbb R^2_+\times\mathbb R^2_+}
 G(x,y)\omega(x)\omega(y)\,\dd x\,\dd y.
\]
We allow the value \(+\infty\) and use the same energy for signed
densities whenever the integral converges absolutely. Set
\[
 \widehat K_1=\left\{\omega:\mathbb R^2_+\to[0,1]\text{ measurable}:
 \int_{\mathbb R^2_+}x_2\omega(x)\,\dd x\le1\right\},\qquad
 I_\alpha=\sup_{\omega\in\widehat K_1}E(\omega).
\]
\Needspace{10\baselineskip}
Our first main result establishes a sharp existence criterion
for weak traveling Sadovskii patch pairs.

\begin{thm}\label{thm:main}
Let \(0<\alpha<2\). A weak traveling pair in the graph
class~\eqref{eq:graph-class} exists if and only if \(\alpha<1\).

For \(0<\alpha<1\), the supremum \(I_\alpha\) is finite and attained.
Every maximizer has unit impulse and, up to horizontal translation,
agrees almost everywhere with \(\mathbf 1_\Omega\) for some
\(\Omega\) of the form \eqref{eq:graph-class}.
The centered profile \(f\) is even and satisfies
\(f'<0\) on \((0,a)\).
For each such \(\Omega\), the pair \eqref{eq:TW} is a weak
solution of \eqref{eq:gSQG} with propagation speed
\[
 W_\alpha=\frac{4-\alpha}{3}I_\alpha>0.
\]
\end{thm}

\begin{figure}[htbp]
\centering
\begin{tikzpicture}[x=1cm,y=1cm,font=\small,>=Stealth]
 \definecolor{upperphase}{RGB}{34,82,121}
 \definecolor{lowerphase}{RGB}{157,74,31}
 \draw[->,black!55,thin] (-4,0)--(4,0) node[right] {\(x_1\)};
 \foreach \sign/\tone in {1/upperphase,-1/lowerphase}{
  \begin{scope}[yscale=\sign]
   \draw[draw=\tone,fill=\tone!12,thick] (-2.8,0)
     .. controls (-1.55,1.5) and (1.55,1.5) .. (2.8,0) -- cycle;
   \draw[dashed,\tone] (2.8,0)--(1.75,1.26);
   \draw (2.25,0) arc[start angle=180,end angle=129.806,radius=.55];
   \node at (1.94,.34) {\(\phi_\alpha\)};
  \end{scope}
 }
 \draw[black,very thick] (-2.8,0)--(2.8,0);
 \fill (-2.8,0) circle (1.3pt) (2.8,0) circle (1.3pt);
 \node[above left] at (-2.8,0) {\((-a,0)\)};
 \node[above right] at (2.8,0) {\((a,0)\)};
 \node[upperphase] at (-.25,.55) {\(\Omega,\quad\theta_0=+1\)};
 \node[lowerphase] at (-.25,-.55) {\(\Omega^-,\quad\theta_0=-1\)};
\end{tikzpicture}
\caption{Contact angles of a maximizing pair, shown schematically.
At \((a,0)\) the contact segment bisects the angle \(2\phi_\alpha\)
between the two dashed tangents.}
\label{fig:contact-domains}
\end{figure}
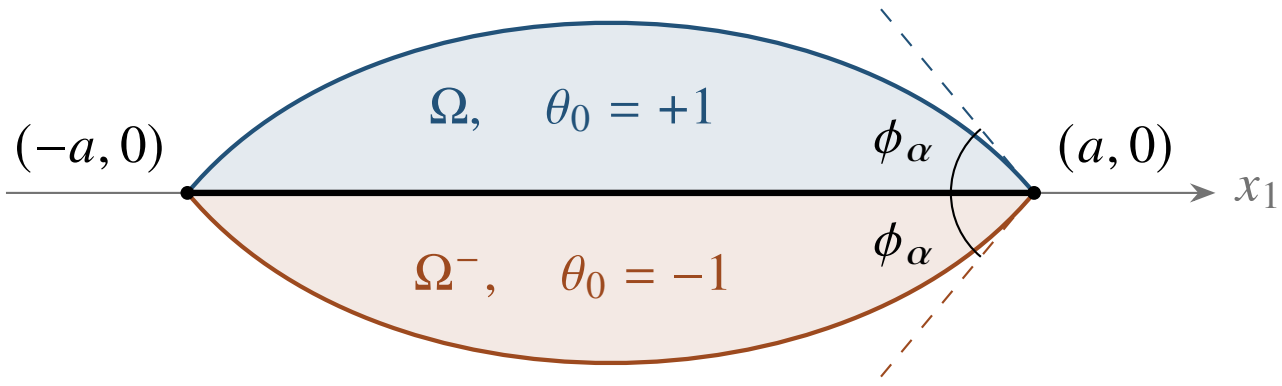

\Needspace{5\baselineskip}
We next describe the regularity, convexity and contact angle of
maximizing patches (Figure~\ref{fig:contact-domains}).

\begin{thm}\label{thm:geometry}
Let \(0<\alpha<1\) and let \(f\) be the centered profile of any
maximizer in Theorem~\ref{thm:main}.
\begin{enumerate}[label=\textnormal{(\roman*)}]
\item The profile \(f\) belongs to \(C^1([-a,a])\) and is real
analytic on \((-a,a)\), with \(f''<0\) throughout this interval.
In particular, the upper patch \(\Omega\) is convex.

\item At both endpoints, the free arc meets the \(x_1\)-axis at
an angle \(\phi_\alpha\) measured inside \(\Omega\).
This angle \(\phi_\alpha\) is the unique solution in \((0,\pi/2)\) of
\[
 J_\alpha(\phi)=\cos\phi\,J_\alpha(2\phi),
\]
where
\[
 J_\alpha(v)=\int_0^\infty
 \left[(1+t^2-2t\cos v)^{-\alpha/2}-t^{-\alpha}\right]\,\dd t.
\]

\item Let \(\kappa_f(x_1)\) denote the curvature of the free arc
at \((x_1,f(x_1))\). As \(|x_1|\uparrow a\),
\[
 \kappa_f(x_1)\longrightarrow+\infty,\qquad
 \bigl|u(x_1,f(x_1))-W_\alpha e_1\bigr|
 \sim C_\alpha(a-|x_1|)^{1-\alpha},
\]
where \(C_\alpha>0\) depends only on \(\alpha\).
\end{enumerate}
\end{thm}

For positive quantities \(A\) and \(B\), we write \(A\sim B\)
if \(A/B\to1\) and \(A\asymp B\) if \(A/B\) stays bounded above
and away from zero in the indicated limit. For a more detailed
description of the endpoint behavior, see
Theorem~\ref{ep:main} and \eqref{mx:curvature-endpoint}.

\Needspace{5\baselineskip}
We now turn to the behavior of the contact angle in the Euler
and SQG limits. In view of the nonexistence result at \(\alpha=1\)
in Theorem~\ref{thm:main}, it is natural to ask what happens to
the maximizing patches, their energy and their propagation speed
as \(\alpha\uparrow1\).

\begin{thm}\label{thm:intro-critical}
For each \(0<\alpha<1\), let \(f_\alpha\) be the centered
profile of any maximizing patch in Theorem~\ref{thm:main}.
Denote its contact half-length by \(a_\alpha\) and its height
by \(H_\alpha=f_\alpha(0)\).
\begin{enumerate}[label=\textnormal{(\roman*)}]
\item The contact angle satisfies
\[
 \frac{\pi}{2}-\phi_\alpha\sim\frac{\pi\alpha}{4}
 \quad(\alpha\downarrow0),\qquad
 \phi_\alpha\sim2\sqrt{(1-\alpha)\log 2}
 \quad(\alpha\uparrow1).
\]
Moreover, as \(\alpha\uparrow1\),
\[
 a_\alpha\asymp
 \left(\frac{|\log(1-\alpha)|}{1-\alpha}\right)^{1/3},
 \qquad
 H_\alpha\asymp
 \left(\frac{1-\alpha}{|\log(1-\alpha)|}\right)^{1/6},
\]
with comparison constants independent of the choice of maximizer.

\item At \(\alpha=1\), the supremum \(I_1=2\log 2/\pi\) is not
attained. As \(\alpha\uparrow1\), the maximal energy satisfies
\[
 I_1-I_\alpha
 =\frac{\log 2}{3\pi}(1-\alpha)
  \bigl[|\log(1-\alpha)|+\log|\log(1-\alpha)|\bigr]
  +O(1-\alpha).
\]
The same expansion holds for \(I_1-W_\alpha\).
\end{enumerate}
\end{thm}

\subsection{Ideas of the proofs}

Our analysis brings together two approaches to Sadovskii patches
developed for the two-dimensional Euler equations, namely the
variational approach of Choi, Jeong and Sim~\cite{Choi.In-Jee.Sim.2025}
and the free boundary approach of Huang and Tong~\cite{HuangTong}.
For every maximizing patch, the variational characterization
yields a free boundary equation. Differentiating along the free
arc gives a contour equation and expresses the slope of the arc
in terms of the relative velocity. We use this relation to
recover the endpoint slopes. A single
impulse-preserving deformation underlies both the sharp existence
threshold in the graph class and the flattening of maximizing
patches as \(\alpha\uparrow1\).

\begin{enumerate}[label=\textnormal{(\roman*)},leftmargin=*,widest=iii,
                  itemsep=5pt plus 1pt minus 1pt,parsep=2pt]
\item As in the Euler problem studied in~\cite{ACJSW}, we impose
no mass constraint. Densities in \(\widehat K_1\) may have infinite
mass near the axis. For \(0<\alpha<1\), a uniform energy tail
estimate after horizontal Steiner rearrangement allows us to
pass to a maximizer. Positivity of the quadratic energy of
impulse-preserving perturbations forces every maximizer to be a
patch. To prove contact for every maximizer, we combine the
four-dimensional representation of \(\psi/x_2\)
in~\cite{MR4565676} with a partial Schwarz rearrangement
of the lifted density (see also~\cite{QSWrigidity}
for the Euler case).

The variational inequality and the strict decrease of \(\psi/x_2\)
with height give
\[
 \psi(s,f(s))=W_\alpha f(s)\qquad (|s|<a).
\]
This is the gSQG analogue of the free boundary equation used by
Huang and Tong~\cite{HuangTong} in their fixed point argument.
The inequality \(u_1-W_\alpha<0\) on the open arc gives
\(f\in C^1((-a,a))\) by the implicit function theorem.
Differentiating along the arc and writing the velocity as a
boundary integral, we obtain the traveling-wave contour
equation~\eqref{reg:contour}. For interior analyticity we apply
the analytic implicit function theorem to the free boundary
equation under localized translations~\cite{EPSparameter}.

\item At the contact endpoints the relative velocity vanishes,
and even the existence of a tangent requires a separate argument.
A Weiss monotonicity formula for the Caffarelli--Silvestre
extension~\cite{CSextension} of \(\psi-W_\alpha x_2\) gives
homogeneous blow-up limits (cf.~\cite{AllenSmitVegaGarcia2020}).
As a point on the free arc approaches a contact endpoint, we
rescale the patch about the endpoint by the distance between
the two points. By monotonicity of the profile, each limiting
secant angle determines a cone. We rule out the empty cone by
adding a small exterior disk and invoking maximality. The boundary
condition on the free ray excludes a vertical ray and selects the
unique angle in Theorem~\ref{thm:geometry}. Since the limiting
rescaled relative velocity has a nonzero horizontal component
on this ray, \eqref{reg:quotient} gives convergence of \(f'\).

The same angle equation also plays a crucial role in proving
convexity. A cone comparison using the sign of
\(J_\alpha(\phi)-\cos\phi\,J_\alpha(2\phi)\) on either side of
\(\phi_\alpha\) yields the global slope bound
\[
 0<-f'(x_1)<\tan\phi_\alpha\qquad (0<x_1<a).
\]
This estimate controls an extra term arising from vertical
differentiation of the power kernel and allows us to adapt the
second variation argument of Qin, Sim and Woo~\cite{QSWrigidity}
for Euler patches.

\item For nonexistence, consider any weak traveling pair of speed
\(c\) in the graph class~\eqref{eq:graph-class}.
As in the symmetry argument for stationary and rotating
patches~\cite{MR4312192}, we compute the first variation of
the energy in two ways. The weak formulation implies that the
relative stream function \(\psi-cx_2\) is constant on the free arc.
Since \(\psi-cx_2\) vanishes on the axis, continuity at either
contact endpoint forces it to vanish on the entire patch boundary.
At fixed impulse, the vanishing boundary value eliminates the
area term in the first variation. We may therefore use the
anisotropic stretch
\(A_\tau(x_1,x_2)=(e^\tau x_1,e^{-\tau/2}x_2)\),
which preserves impulse but changes the patch area. Since the
density changes only in a thin boundary layer, the first variation
vanishes even without maximality. In Fourier variables this gives
\begin{equation}\label{eq:intro-balance}
 3(2-\alpha)\int_{\mathbb R^2}
 \xi_1^2|\xi|^{\alpha-4}|\widehat{\theta_0}(\xi)|^2\,\dd \xi
 =(1-\alpha)\int_{\mathbb R^2}
 |\xi|^{\alpha-2}|\widehat{\theta_0}(\xi)|^2\,\dd \xi.
\end{equation}
The left-hand side is strictly positive, ruling out
\(1\le\alpha<2\). For maximizers, \eqref{eq:intro-balance} also
quantifies the degeneration as \(\alpha\uparrow1\).
On the low-frequency rectangle in~\eqref{eq:critical-central-rectangle},
symmetry and unit impulse give
\(|\widehat{\theta_0}(\xi)|\ge c_0|\xi_2|\).
Restricting the integral on the left of \eqref{eq:intro-balance}
to this rectangle and integrating in the vertical frequency yields
\[
 a_\alpha^{-3}\log(2a_\alpha)\le C(1-\alpha).
\]
Concavity and unit impulse then imply
\(H_\alpha\le C((1-\alpha)/|\log(1-\alpha)|)^{1/6}\).
The factor \(H_\alpha^{1-\alpha}\) in the energy upper bound
produces both logarithmic terms in the energy deficit, each
with coefficient \(I_1/6\). Stretching a fixed smooth profile
to this height scale gives a matching energy lower bound and
hence the reverse bounds on height and width.
\end{enumerate}


\smallskip
\noindent\textbf{Organization of the paper.}
Section~\ref{sec:prelim} establishes the estimates for the Green
potential and its quotient by \(x_2\) needed in the variational
construction. In Section~\ref{sec:direct-graph}, we prove the
existence part of Theorem~\ref{thm:main} and characterize all
energy maximizers. Section~\ref{sec:nonexistence} completes the
proof of Theorem~\ref{thm:main} by establishing nonexistence in
the entire graph class for \(1\le\alpha<2\). This section can be
read independently of the variational construction.

Sections~\ref{sec:smooth} and~\ref{sec:endpoint} are devoted to
the proof of Theorem~\ref{thm:geometry}. We first derive the
contour equation and establish interior analyticity. We then
analyze the contact endpoints, determine the contact angle and
prove convexity. Finally, Section~\ref{sec:parameter-limits}
studies the Euler and SQG limits and proves
Theorem~\ref{thm:intro-critical}, making further use of the
Fourier identity derived in Section~\ref{sec:nonexistence}.

\smallskip
\noindent\textbf{Notation.}
We write \(\|g\|_p\) for the \(L^p\) norm of \(g\), with the
domain understood from the context. For a function \(g\) on
\(\mathbb R^2_+\), we denote by \(\widetilde g\) its odd extension
across the \(x_1\)-axis and write
\[
 \|x_2g\|_1:=\int_{\mathbb R^2_+}x_2|g(x)|\,\dd x=P(|g|).
\]
For functions defined almost everywhere, \(\operatorname{supp}\)
denotes the closed essential support. We use the unitary Fourier
transform
\[
 \widehat g(\xi)=(2\pi)^{-d/2}\int_{\mathbb R^d}
 e^{-ix\cdot\xi}g(x)\,\dd x,\qquad g\in L^1(\mathbb R^d),\quad d=1,2,
\]
and write \(\Lambda=(-\Delta)^{1/2}\).

When \(0<\alpha<1\) is fixed, we often suppress the dependence
on \(\alpha\) and write \(W\) for \(W_\alpha\).
In the variational problem of Section~\ref{sec:direct-graph},
the subscript \(M\) in \(\widehat I_M\) denotes the upper bound
on the impulse. In particular, \(\widehat I_1=I_\alpha\).
Throughout the paper, \(C\) denotes a positive constant that may
change from line to line and may depend on \(\alpha\), unless
otherwise specified.

\section{Green function and potential estimates}\label{sec:prelim}

We establish impulse bounds, regularity of the odd extension, and
decay of the potential quotient for the variational construction and
boundary analysis. We work with \(0<\alpha<1\), except for the
pointwise kernel bound \eqref{eq:direct-kernel}, which holds for
\(0<\alpha<2\).

For a measurable function $\omega:\mathbb R^2_+\to\mathbb R$,
we denote its Green potential by
\[
 \mathcal G[\omega](x):=\int_{\mathbb R^2_+}G(x,y)\omega(y)\,\dd y
\]
whenever the integral converges absolutely.

For $R>0$ and $x\in\mathbb R^2$, write $B_R(x):=\{y\in\mathbb R^2:|y-x|<R\}$.
We first use the impulse to control the potential of a bounded density.
These bounds also give absolute convergence for signed, bounded
densities of finite absolute impulse by applying the estimates to
$|\omega|/\|\omega\|_\infty$ when $\omega\ne0$.

\begin{lem}\label{lem:direct-kernel}
For \(0<\alpha<2\), $x=(x_1,x_2),y=(y_1,y_2)\in\mathbb R^2_+$, $x\ne y$, and
$r=|x-y|$,
\begin{equation}\label{eq:direct-kernel}
 0<G(x,y)\le C_\alpha
 \min\{r^{-\alpha},\ x_2y_2r^{-2-\alpha},\
              \min(x_2,y_2)r^{-1-\alpha}\}.
\end{equation}
If \(0<\alpha<1\), $0\le\omega\le1$, and $\|x_2\omega\|_1<\infty$, then
\begin{equation}\label{eq:direct-potential}
 \left\|\frac{\mathcal G[\omega]}{x_2}\right\|_\infty
 \le C_\alpha \|x_2\omega\|_1^{(1-\alpha)/3},\quad
 \|\mathcal G[\omega]\|_\infty
 \le C_\alpha \|x_2\omega\|_1^{(2-\alpha)/3},\quad
 E(\omega)\le C_\alpha \|x_2\omega\|_1^{(4-\alpha)/3}.
\end{equation}
\end{lem}
\begin{proof}
From \eqref{eq_G},
\[
 0<G(x,y)=c_\alpha\left(r^{-\alpha}
  -(r^2+4x_2y_2)^{-\alpha/2}\right)
  \le c_\alpha r^{-\alpha}.
\]
By the fundamental theorem of calculus,
\[
 G(x,y)=\frac{\alpha c_\alpha}{2}
 \int_{r^2}^{r^2+4x_2y_2}t^{-1-\alpha/2}\,\dd t
 \le 2\alpha c_\alpha x_2y_2r^{-2-\alpha}.
\]
Using $y_2\le x_2+|y_2-x_2|\le x_2+r$,
\begin{align*}
 r\le x_2 &:\quad G(x,y)\le c_\alpha r^{-\alpha}
                       \le c_\alpha x_2r^{-1-\alpha},\\
 r>x_2 &:\quad y_2<2r,\qquad
 G(x,y)\le 2\alpha c_\alpha x_2y_2r^{-2-\alpha}
          \le 4\alpha c_\alpha x_2r^{-1-\alpha}.
\end{align*}
Interchanging $x$ and $y$ and using $G(x,y)=G(y,x)$ gives
\[
 G(x,y)\le C_\alpha\min(x_2,y_2)r^{-1-\alpha}.
\]

For \(0<\alpha<1\), split the half-plane integrals at $r=R>0$.
Since $0\le\omega\le1$,
\begin{align*}
 \frac{\mathcal G[\omega](x)}{x_2}
 &\le C_\alpha\left(\int_{|x-y|<R}r^{-1-\alpha}\,\dd y
     +\int_{|x-y|\ge R}y_2 r^{-2-\alpha}\omega(y)\,\dd y\right)\\
 &\le C_\alpha\left(2\pi\int_0^R t^{-\alpha}\,\dd t
                      +\|x_2\omega\|_1 R^{-2-\alpha}\right)
 \le C_\alpha\bigl(R^{1-\alpha}+\|x_2\omega\|_1 R^{-2-\alpha}\bigr),
\end{align*}
and
\begin{align*}
 \mathcal G[\omega](x)
 &\le C_\alpha\left(\int_{|x-y|<R}r^{-\alpha}\,\dd y
     +\int_{|x-y|\ge R}y_2 r^{-1-\alpha}\omega(y)\,\dd y\right)\\
 &\le C_\alpha\left(2\pi\int_0^R t^{1-\alpha}\,\dd t
                      +\|x_2\omega\|_1 R^{-1-\alpha}\right)
 \le C_\alpha\bigl(R^{2-\alpha}+\|x_2\omega\|_1 R^{-1-\alpha}\bigr).
\end{align*}
Here the polar integrals are over the full disk $B_R(x)$ and are finite
for $0<\alpha<1$. If $\|x_2\omega\|_1=0$, then $\omega=0$ a.e.
Otherwise, take $R=\|x_2\omega\|_1^{1/3}$. Then
\[
 R^{1-\alpha}=\|x_2\omega\|_1^{(1-\alpha)/3}
 =\|x_2\omega\|_1 R^{-2-\alpha},\quad
 R^{2-\alpha}=\|x_2\omega\|_1^{(2-\alpha)/3}
 =\|x_2\omega\|_1 R^{-1-\alpha}.
\]
Taking the supremum in $x$ gives the two potential bounds.
By Tonelli's theorem,
\[
 2E(\omega)=\int_{\mathbb R^2_+}x_2\omega(x)
       \frac{\mathcal G[\omega](x)}{x_2}\,\dd x
 \le \|x_2\omega\|_1\left\|\frac{\mathcal G[\omega]}{x_2}\right\|_\infty
 \le C_\alpha\|x_2\omega\|_1^{1+(1-\alpha)/3}
 =C_\alpha\|x_2\omega\|_1^{(4-\alpha)/3}.
\]
\end{proof}

For $0\le f,g\le1$ with finite impulse, symmetry of $G$ and
\eqref{eq:direct-potential} imply
\begin{equation}\label{eq:direct-bilinear}
 \begin{aligned}
 0\le\iint_{\mathbb R^2_+\times\mathbb R^2_+}
 G(x,y)f(y)g(x)\,\dd y\,\dd x
 &=\int_{\mathbb R^2_+}
   \frac{\mathcal G[f](x)}{x_2}\,x_2g(x)\,\dd x \le C_\alpha\|x_2f\|_1^{(1-\alpha)/3}
              \|x_2g\|_1.
 \end{aligned}
\end{equation}
Normalizing by the $L^\infty$ norms extends this bound to bounded
nonnegative $f,g$ of finite impulse, with a constant depending also on
those norms. This gives absolute integrability for the first variations in
Section~\ref{sec:direct-graph}.

For a measurable function $f:\mathbb R^2_+\to\mathbb R$, define its odd
extension $\widetilde f:\mathbb R^2\to\mathbb R$ by
\[
\widetilde f(x_1,x_2)=
\begin{cases}
f(x_1,x_2),&x_2>0,\\
-f(x_1,-x_2),&x_2<0,\\
0,&x_2=0.
\end{cases}
\]
Regularity of the odd extension lets us take the vertical derivative
on the axis, which will determine the contact interval.

\begin{lem}\label{lem_gw:C1}
Let $0<\alpha<1$. If
$\omega\in L^1(\mathbb R^2_+)\cap L^\infty(\mathbb R^2_+)$,
then
\[
 \widetilde{\mathcal G[\omega]}
 \in C^{1,1-\alpha}(\mathbb R^2).
\]
\end{lem}

\begin{proof}
Let $F=\widetilde\omega\in L^1(\mathbb R^2)\cap L^\infty(\mathbb R^2)$,
$K_\alpha(z)=c_\alpha|z|^{-\alpha}$, and
$\Psi=\widetilde{\mathcal G[\omega]}$. Reflection and oddness give
\begin{equation}\label{eq:odd-potential-convolution}
 \Psi=K_\alpha*F .
\end{equation}
Both $K_\alpha$ and its classical gradient are locally integrable and
bounded outside the unit disk. Splitting each kernel with a smooth
cutoff into a compactly supported $L^1$ part and a bounded uniformly
continuous part shows that their convolutions with $F$ are bounded and
continuous. Integration by parts outside $B_\varepsilon$ shows that
$\nabla K_\alpha$ is also its distributional gradient: the boundary
flux is $O(\varepsilon^{1-\alpha})$ and tends to zero. Thus
$\nabla\Psi=(\nabla K_\alpha)*F$ distributionally. The right-hand side
is continuous, so $\Psi\in C^1$.

By scaling and rotation, for $h\ne0$,
\[
 \|\nabla K_\alpha(\cdot+h)-\nabla K_\alpha\|_1
 =|h|^{1-\alpha}
   \|\nabla K_\alpha(\cdot+e_1)-\nabla K_\alpha\|_1 .
\]
The fixed norm is finite. The two singularities are locally integrable
because $\alpha<1$, and the difference is $O(|z|^{-2-\alpha})$ at
infinity. Therefore
\begin{equation}\label{eq:odd-potential-gradient-holder}
 |\nabla\Psi(x+h)-\nabla\Psi(x)|
 \le C_\alpha\|F\|_\infty|h|^{1-\alpha}.
\end{equation}
Together with~\eqref{eq:odd-potential-convolution}, this proves the
claim.
\end{proof}

For bounded nonnegative densities of finite impulse, the potential
quotient decays at infinity. This decay will be used to bound
the support of a maximizer.

\begin{lem}
\label{lem:direct-quotient-decay}
Let \(0<\alpha<1\). If $0\le\omega\le1$ and $\|x_2\omega\|_1<\infty$, then the quotient
$\mathcal G[\omega](x)/x_2$ tends to zero as $|x|\to\infty$, uniformly
in the direction of $x$.
\end{lem}
\begin{proof}
For $R>0$, write $\omega_R=\omega\mathbf1_{B_R(0)}$. By linearity, the
potential quotient is the sum of the quotients for $\omega_R$ and
$\omega-\omega_R$. Since
$y_2\omega(y)$ is integrable, dominated convergence gives
\[
 \|x_2(\omega-\omega_R)\|_1
 =\int_{\mathbb R^2_+\cap\{|y|\ge R\}}y_2\omega(y)\,\dd y
 \longrightarrow0\qquad(R\to\infty).
\]
As $0\le\omega-\omega_R\le1$, the pointwise estimate underlying
\eqref{eq:direct-potential} yields
\[
 0\le \frac{\mathcal G[\omega-\omega_R](x)}{x_2}
 \le C_\alpha\|x_2(\omega-\omega_R)\|_1^{(1-\alpha)/3}
 \qquad(x\in\mathbb R^2_+).
\]
For the part inside the ball, if $|x|\ge2R$ and $y\in B_R(0)$, then
$|x-y|\ge |x|-|y|\ge |x|/2$. By \eqref{eq:direct-kernel}, the factor
$x_2$ in the kernel bound cancels the denominator of the quotient, so
\[
 0\le\frac{\mathcal G[\omega_R](x)}{x_2}
 \le C_\alpha
 \int_{\mathbb R^2_+\cap B_R(0)}
       \frac{y_2\omega(y)}{|x-y|^{2+\alpha}}\,\dd y
 \le C_\alpha |x|^{-2-\alpha}\|x_2\omega\|_1.
\]
For fixed $R$, the bound for $\omega_R$ tends to zero as $|x|\to\infty$.
Adding the two estimates gives
\[
 0\le\limsup_{\substack{|x|\to\infty\\ x\in\mathbb R^2_+}}
 \frac{\mathcal G[\omega](x)}{x_2}
 \le C_\alpha\|x_2(\omega-\omega_R)\|_1^{(1-\alpha)/3}.
\]
The right-hand side tends to zero as $R\to\infty$. The upper limit is
taken over the entire half-plane, so the decay is uniform in direction.
\end{proof}

\section{Direct variational construction and graph structure}
\label{sec:direct-graph}

Throughout this section \(0<\alpha<1\). To prove the existence part of
Theorem~\ref{thm:main}, we first find a
maximizer under an impulse bound. Rearrangement and monotonicity of the potential then
determine the shape of a maximizing patch and allow us to verify its
traveling-wave equation.

For $M>0$, define the relaxed class, its energy supremum, and its
maximizing set by
\begin{equation}\label{eq:direct-class}
 \begin{gathered}
  \widehat K_M:=\{\omega:\mathbb R^2_+\to[0,1]\text{ measurable}:
                         \|x_2\omega\|_1\le M\},\\
  \widehat I_M:=\sup_{\omega\in\widehat K_M}E(\omega),\qquad
  \widehat S_M:=\{\omega\in\widehat K_M:E(\omega)=\widehat I_M\}.
 \end{gathered}
\end{equation}
The class $\widehat K_M$ allows infinite mass. The bound
\eqref{eq:direct-potential} implies that $E(\omega)$ is finite
throughout this class.

\subsection{Existence and characterization of maximizers}

After rescaling to unit impulse, we use horizontal Steiner
rearrangement to control the energy outside large boxes and pass
to a maximizer.

Dilation relates the energy suprema at different impulses and reduces
the existence problem to unit impulse.

\begin{lem}\label{lem:direct-scaling}
For $M>0$,
\begin{equation}\label{eq:direct-scaling}
 0<\widehat I_M=M^{(4-\alpha)/3}\widehat I_1<\infty.
\end{equation}
Every maximizer in $\widehat K_M$ has impulse $M$.
\end{lem}
\begin{proof}
For $\omega_b(x)=\omega(x/b)$,
$\|x_2\omega_b\|_1=b^3\|x_2\omega\|_1$ and
$E(\omega_b)=b^{4-\alpha}E(\omega)$. The energy bound gives finiteness.
A nonzero, bounded, compactly supported competitor gives positivity.
Taking $b=M^{1/3}$ proves the scaling law. Every maximizer has positive
energy and hence positive impulse. If a maximizer
had impulse $\|x_2\omega\|_1<M$, then dilation by
$b=(M/\|x_2\omega\|_1)^{1/3}>1$ would give a competitor
$\omega_b\in\widehat K_M$ of impulse $M$ with
$E(\omega_b)=b^{4-\alpha}E(\omega)>E(\omega)$.
\end{proof}

\begin{defn}\label{def_Steiner sym}
A nonnegative measurable function $f$ on $\mathbb R^2_+$ is
called \emph{horizontally Steiner symmetric} if, for almost every
$x_2>0$, the function $f(\cdot,x_2)$ admits an even representative
that is nonincreasing on $(0,\infty)$.
\end{defn}

For $f\in\widehat K_M$, let $f^*$ be the symmetric decreasing
rearrangement in $x_1$ of each horizontal slice, centered at $x_1=0$.
Tonelli's theorem gives
$\int_0^\infty s\|f(\cdot,s)\|_{L^1(\mathbb R)}\,\dd s=\|x_2f\|_1<\infty$,
so $f(\cdot,s)\in L^1(\mathbb R)$ for a.e. $s>0$. Equimeasurability and
the one-dimensional Riesz rearrangement inequality \cite{BLL} give
\begin{equation}\label{eq:horizontal-rearrange}
 \|x_2f^*\|_1=\|x_2f\|_1,\qquad 0\le f^*\le1,\qquad E(f^*)\ge E(f).
\end{equation}
For fixed $s,t>0$, the horizontal kernel
\[
 K_{s,t}(r)=c_\alpha\bigl((r^2+(s-t)^2)^{-\alpha/2}
                   -(r^2+(s+t)^2)^{-\alpha/2}\bigr)
\]
is even and decreasing in $|r|$. Integrate the rearrangement inequalities
for pairs of slices over $s,t$. Truncation and monotone convergence cover
slices with infinite support.

Centering the horizontal slices gives a uniform estimate for both the
potential quotient far from the origin and the energy lost by truncation.
For the parameter limit later, we include the Euler kernel as the endpoint
$\alpha=0$. Write $G_\alpha$, $\mathcal G_\alpha$, and
$E_{\mathrm{hp},\alpha}$ for the Green kernel, its potential, and the
corresponding energy at exponent $\alpha$; for $0<\alpha<1$ these are
$G$, $\mathcal G$, and $E$:
\begin{equation}\label{eq:euler-green}
 G_0(x,y)=\frac1{2\pi}\log\frac{|x-y^*|}{|x-y|},
 \qquad
 E_{\mathrm{hp},0}(\omega)=\frac12\iint_{\mathbb R^2_+\times\mathbb R^2_+}
 G_0(x,y)\omega(x)\omega(y)\,\dd x\,\dd y.
\end{equation}

\begin{lem}\label{lem:direct-tail}
For each $0<\beta<1$, there is $C_\beta>0$ such that, whenever
$0\le\alpha\le\beta$ and $\omega\in\widehat K_1$ is even in $x_1$
and nonincreasing in $|x_1|$ for almost every $x_2$,
\begin{equation}\label{eq:direct-tail}
 \sup_{x\in\mathbb R^2_+\setminus Q_R}
 \frac{\mathcal G_\alpha[\omega](x)}{x_2}
 +E_{\mathrm{hp},\alpha}(\omega)
  -E_{\mathrm{hp},\alpha}(\omega\mathbf1_{Q_R})
 \le C_\beta R^{-(1-\alpha)/2},\qquad R\ge4,
 \quad Q_R=(-R,R)\times(0,R).
\end{equation}
At $\alpha=0$, $G_0$ and $E_{\mathrm{hp},0}$ are given by
\eqref{eq:euler-green}.
\end{lem}
\begin{proof}
Write $r=|x-y|$. The identity
\[
 G_\alpha(x,y)=\alpha c_\alpha\int_r^{|x-y^*|}t^{-1-\alpha}\,\dd t
\]
extends to $\alpha=0$ with $\alpha c_\alpha=1/(2\pi)$ and gives
\[
 0\le\frac{G_\alpha(x,y)}{x_2}
 \le C_\beta\min\{r^{-1-\alpha},\,y_2r^{-2-\alpha}\}.
\]
Indeed, $|x-y^*|-r\le2x_2$ gives the first bound, while
$|x-y^*|^2-r^2=4x_2y_2$ gives the second.
Integrating these bounds over $r<1$ and $r\ge1$ shows that
$E_{\mathrm{hp},0}(\omega)$ is finite for every $\omega\in\widehat K_1$.

Define
\[
 m(y_1)=\int_0^\infty y_2\omega(y_1,y_2)\,\dd y_2.
\]
Then $m$ is even and nonincreasing on $(0,\infty)$, and
$\int_{\mathbb R}m\le1$. Hence $m(y_1)\le(2|y_1|)^{-1}$ for almost
every $y_1\ne0$.

First take $x=(x_1,x_2)$ with $L=|x_1|\ge4$ and set $d=L^{-1/2}$.
The contribution to $\mathcal G_\alpha[\omega](x)/x_2$ from
$|x-y|<d$ is at most
\[
 C_\beta\int_0^d r^{-\alpha}\,\dd r
 \le C_\beta d^{1-\alpha}.
\]
On $|x-y|\ge d$ and $|y_1-x_1|<L/2$, we have
$|y_1|\ge L/2$ and
$|x-y|\ge\tfrac12(d+|y_1-x_1|)$. The second kernel bound therefore
gives
\[
 C_\beta\int_{|y_1-x_1|<L/2}
 m(y_1)(d+|y_1-x_1|)^{-2-\alpha}\,\dd y_1
 \le C_\beta L^{-1}d^{-1-\alpha}.
\]
On the remaining set $|y_1-x_1|\ge L/2$, the same kernel bound and
the impulse constraint give at most $C_\beta L^{-2-\alpha}$. With
$d=L^{-1/2}$, all three terms are bounded by
$C_\beta L^{-(1-\alpha)/2}$.

Next take $x_2\ge4$ and set $d=x_2^{-1/2}$. The region
$|x-y|<d$ contributes at most $C_\beta d^{1-\alpha}$. On
$d\le|x-y|<x_2/2$, one has $y_2\ge x_2/2$, so the total mass there
is at most $2/x_2$. The first kernel bound gives a contribution at most
$C_\beta x_2^{-1}d^{-1-\alpha}$. On $|x-y|\ge x_2/2$, the second
kernel bound gives at most $C_\beta x_2^{-2-\alpha}$. These estimates
are again bounded by $C_\beta x_2^{-(1-\alpha)/2}$. Combining the
horizontal and vertical estimates, and using evenness in $x_1$, proves
the quotient bound in \eqref{eq:direct-tail}.

By symmetry and nonnegativity of $G_\alpha$,
\[
 0\le E_{\mathrm{hp},\alpha}(\omega)
       -E_{\mathrm{hp},\alpha}(\omega\mathbf1_{Q_R})
 \le\int_{\mathbb R^2_+\setminus Q_R}
       \omega(x)\mathcal G_\alpha[\omega](x)\,\dd x
 \le\|x_2\omega\|_1
       \sup_{\mathbb R^2_+\setminus Q_R}
       \frac{\mathcal G_\alpha[\omega]}{x_2}.
\]
This proves the energy estimate as well.
\end{proof}

With the tail controlled uniformly, convergence of the energy on each
fixed box suffices to pass to a maximizer.

\begin{prop}
\label{prop:direct-existence}
For every $M>0$, $\widehat I_M$ is attained by a horizontally Steiner
symmetric maximizer $\omega_M\in\widehat K_M$. Every maximizer has impulse
$M$, is a characteristic function, and has bounded essential support.
\end{prop}

In particular, Proposition~\ref{prop:direct-existence} shows
that restricting the maximization problem \eqref{eq:direct-class}
to patches of finite area and prescribed impulse $M$ leaves
both the maximal energy and the set of maximizers unchanged.

\begin{proof}
The dilation $v(x)\mapsto v(x/M^{1/3})$ maps $\widehat K_1$ onto
$\widehat K_M$, preserves horizontal Steiner symmetry, and multiplies
the energy by $M^{(4-\alpha)/3}$. It suffices to construct a maximizer
for $M=1$.

\textit{A symmetric maximizing sequence and its weak-star limit.}
Choose $v_n\in\widehat K_1$ with $E(v_n)\to\widehat I_1$ and let
$\omega_n=v_n^*$ be the horizontal Steiner rearrangement of $v_n$.
By \eqref{eq:horizontal-rearrange}, the rearranged functions remain
in $\widehat K_1$ and satisfy
\[
 E(v_n)\le E(\omega_n)\le\widehat I_1 .
\]
Thus $E(\omega_n)\to\widehat I_1$. The unit ball of
$L^\infty(\mathbb R^2_+)$ is weak-star compact by Banach--Alaoglu and
metrizable in this topology because $L^1(\mathbb R^2_+)$ is separable.
After passing to a subsequence, we have
$\omega_n\overset{*}{\rightharpoonup}\omega$ in $L^\infty$.

For every nonnegative $g\in L^1(\mathbb R^2_+)$, the bounds on $\omega_n$
pass to the limit:
\[
 0\le\int_{\mathbb R^2_+}\omega g\,\dd x
 =\lim_{n\to\infty}\int_{\mathbb R^2_+}\omega_ng\,\dd x
 \le\int_{\mathbb R^2_+}g\,\dd x.
\]
For a bounded measurable set $A\subset\mathbb R^2_+$, the test
$g=\mathbf1_A$ gives $0\le\int_A\omega\,\dd x\le |A|$. If
$\{\omega<0\}$ had positive measure, a bounded subset $A$ of positive
measure would give $\int_A\omega\,\dd x<0$. A bounded subset of
$\{\omega>1\}$ of positive measure would give $\int_A\omega\,\dd x>|A|$.
Hence $0\le\omega\le1$ a.e. Testing on the box $Q_R$ with the integrable
function $x_2\mathbf1_{Q_R}$ gives
\[
 \int_{Q_R}x_2\omega\,\dd x
 =\lim_{n\to\infty}\int_{Q_R}x_2\omega_n\,\dd x
 \le1.
\]
Since the boxes $Q_R$ increase to $\mathbb R^2_+$, monotone convergence
gives $\|x_2\omega\|_1\le1$. Thus $\omega\in\widehat K_1$.

Evenness and slice monotonicity pass to the weak-star limit. Evenness
follows by testing against $\varphi(-x_1,x_2)$. For a nonnegative test
$\varphi\in C_c^\infty((0,\infty)^2)$, the distributional inequalities
\[
 -\int_{(0,\infty)^2}\omega_n\,\partial_{x_1}\varphi\,\dd x\le0
\]
pass to the limit. A countable dense family of one-dimensional tests and
Fubini's theorem then give a nonincreasing representative of almost every
positive horizontal slice. Thus $\omega$ is horizontally Steiner symmetric.

\textit{Convergence of the energy.}
Fix $R\ge4$. On $Q_R\times Q_R$, the kernel operator is compact on
$L^2(Q_R)$ because $G\in L^2(Q_R\times Q_R)$ for $\alpha<1$.
Weak-star convergence in $L^\infty$ implies weak convergence in
$L^2(Q_R)$, so
\[
 E(\omega_n\mathbf1_{Q_R})\longrightarrow
 E(\omega\mathbf1_{Q_R}).
\]
Applying the uniform tail estimate to the maximizing sequence gives
\[
 \widehat I_1
 \le E(\omega\mathbf1_{Q_R})+C_\alpha R^{-(1-\alpha)/2}
 \le E(\omega)+C_\alpha R^{-(1-\alpha)/2},
\]
where the last inequality follows from $G\ge0$ and $\omega\ge0$.
Letting $R\to\infty$ and recalling that $\omega\in\widehat K_1$,
we obtain $E(\omega)=\widehat I_1$. This proves the existence
of a horizontally Steiner symmetric maximizer for $M=1$.

Finally, Lemma~\ref{lem:direct-scaling} gives impulse $M$ for
every maximizer in $\widehat K_M$, and
Lemma~\ref{lem:direct-bangbang} gives the characteristic-function
property. Bounded essential support follows from
Lemma~\ref{lem:direct-bathtub} and scaling.
\end{proof}

An intermediate value of the density leaves room for opposite
impulse-preserving perturbations. We use these perturbations to show
that a maximizer is a patch.

\begin{lem}\label{lem:direct-bangbang}
Every maximizer of $\widehat I_M$ is $\{0,1\}$-valued a.e.
\end{lem}
\begin{proof}
If $\{0<\omega<1\}$ has positive measure, then so does
$\{\delta<\omega<1-\delta\}$ for some $\delta>0$. Choose two disjoint
subsets $A_1,A_2$ of positive measure in a bounded portion of this set
at positive distance from the axis, and define
\[
 h=\mathbf1_{A_1}-c\mathbf1_{A_2},\qquad
 c=\frac{\int_{A_1}x_2\,\dd x}{\int_{A_2}x_2\,\dd x}.
\]
Then $h\ne0$ and $\int_{\mathbb R^2_+}x_2h(x)\,\dd x=0$, so
$\omega\pm th\in\widehat K_M$ for all sufficiently small $t>0$.

Let $\widetilde h$ be the odd extension of $h$ and let
$K_\alpha=c_\alpha|\cdot|^{-\alpha}$ as in \eqref{eq:BS}.
Reflecting the lower-half-plane source in the convolution gives
$K_\alpha*\widetilde h=\mathcal G[h]$ on $\mathbb R^2_+$. The convolution
is odd in $x_2$, so its product with $\widetilde h$ is even. Thus
\[
 \int_{\mathbb R^2}\widetilde h(K_\alpha*\widetilde h)\,\dd x
 =2\int_{\mathbb R^2_+}h\mathcal G[h]\,\dd x=4E(h).
\]
The convolution operator $K_\alpha*$ has Fourier multiplier
$|\xi|^{\alpha-2}$ by the normalization in \eqref{eq:BS}. Since
$\widetilde h$ is compactly supported and has integral zero,
$\widehat{\widetilde h}(\xi)=O(|\xi|)$ at the origin. The multiplier
times $\widehat{\widetilde h}$ is therefore square integrable near
the origin for $\alpha>0$, and is square integrable for $|\xi|\ge1$
because the multiplier is bounded there. Plancherel's theorem gives
\[
 E(h)=\frac14\int_{\mathbb R^2}
       |\xi|^{\alpha-2}|\widehat{\widetilde h}(\xi)|^2\,\dd \xi>0.
\]
Strict positivity follows from $h\ne0$ and the positivity of the
multiplier for $\xi\ne0$.
The mixed terms are absolutely integrable by
\eqref{eq:direct-bilinear}, applied to the positive and negative parts
of $h$. Expanding the two quadratic energies and using the symmetry
$G(x,y)=G(y,x)$, the mixed terms cancel, giving
\[
 E(\omega+th)+E(\omega-th)=2E(\omega)+2t^2E(h)>2E(\omega),
\]
contradicting maximality.
\end{proof}

By Lemma~\ref{lem:direct-quotient-decay}, the set where the potential
quotient reaches any positive threshold is bounded. A segment variation
of the scaling bound identifies the phase threshold and confines the
support of a maximizer.

\begin{lem}
\label{lem:direct-bathtub}
Every maximizer $\omega\in\widehat K_1$ has bounded essential support.
There is $W>0$ such that
\begin{equation}\label{eq:direct-EL}
 \mathbf1_{\{\mathcal G[\omega]-Wx_2>0\}}
 \le\omega\le
 \mathbf1_{\{\mathcal G[\omega]-Wx_2\ge0\}}
 \quad\text{a.e.}
\end{equation}
\end{lem}
\begin{proof}
By Lemma~\ref{lem:direct-scaling}, $\|x_2\omega\|_1=1$. For a density
$v$ with $0\le v\le1$ and positive finite impulse, scaling and
\eqref{eq:direct-scaling} give
\[
 E(v)\le\widehat I_1\|x_2v\|_1^{(4-\alpha)/3}.
\]
If the impulse is zero, then $v=0$ almost everywhere and the same bound
is immediate.
Let $g$ be any density with $0\le g\le1$ and finite impulse,
and set $\omega_t=(1-t)\omega+tg$ for $0\le t\le1$. Then
\[
 0\le\omega_t\le1,\qquad
 \|x_2\omega_t\|_1=1+t(\|x_2g\|_1-1).
\]
The mixed pairings and $E(g-\omega)$ are finite by
\eqref{eq:direct-bilinear}. By symmetry of $G$,
\[
 E(\omega_t)=E(\omega)
 +t\int_{\mathbb R^2_+}\mathcal G[\omega](g-\omega)\,\dd x
 +t^2E(g-\omega).
\]
Since $E(\omega)=\widehat I_1$ and $\|x_2\omega\|_1=1$, the scaling
bound is an equality at $t=0$. Applying it to
$\omega_t$ and taking the right derivative at zero gives, with
$W:=\frac{4-\alpha}{3}\widehat I_1>0$,
\begin{equation}\label{eq:direct-first-variation}
 \int_{\mathbb R^2_+}(\mathcal G[\omega]-Wx_2)(g-\omega)\,\dd x\le0.
\end{equation}

By Lemma~\ref{lem:direct-quotient-decay}, the set
$\{\mathcal G[\omega]>Wx_2\}$ is bounded. We may therefore take
$g=\mathbf1_{\{\mathcal G[\omega]>Wx_2\}}$, which has finite impulse.
The integrand in~\eqref{eq:direct-first-variation} is nonnegative
pointwise. It follows that it vanishes almost everywhere, giving
\eqref{eq:direct-EL}. Since the quotient tends uniformly to zero at
infinity and $W>0$, the set $\{\mathcal G[\omega]\ge Wx_2\}$ is also
bounded. The upper bound in~\eqref{eq:direct-EL} now gives bounded
essential support for $\omega$.
\end{proof}

By \eqref{eq:horizontal-rearrange}, every maximizer $\omega$
satisfies $E(\omega)=E(\omega^*)$.
The following lemma shows that this equality forces $\omega$
to be horizontally Steiner symmetric up to a unique horizontal
translation.

\begin{lem}
\label{lem:Steiner-equality}
Let $0\le f\not\equiv0$ belong to
$L^1(\mathbb R^2_+)\cap L^2(\mathbb R^2_+)$ and satisfy
$x_2f\in L^1(\mathbb R^2_+)$. Let $f^*$ be its slice-wise symmetric
decreasing rearrangement in $x_1$. Then $E(f)\le E(f^*)$. Equality
holds if and only if there is a unique $c\in\mathbb R$ such that
\begin{equation}\label{eq:Steiner-equality-characterization}
 f(x_1,x_2)=f^*(x_1-c,x_2)\quad\text{for a.e. }(x_1,x_2)\in\mathbb R^2_+.
\end{equation}
\end{lem}
\begin{proof}
To prove finiteness of the energy, extend $f$ by zero to $\mathbb R^2$ and
use $G(x,y)\le C|x-y|^{-\alpha}$. On $|x-y|<1$, Young's inequality gives
the bound $C\||\cdot|^{-\alpha}\mathbf1_{B_1}\|_1\|f\|_2^2$. On the
complement, the bound is $C\|f\|_1^2$.

For $a\in\mathbb R$, define the horizontal polarization by
\begin{align*}
 (P_af)(a+u,s)&=\max\{f(a+u,s),f(a-u,s)\},\\
 (P_af)(a-u,s)&=\min\{f(a+u,s),f(a-u,s)\},\qquad u,s>0.
\end{align*}
By Fubini's theorem, $f(\cdot,s)\in L^1(\mathbb R)$ for a.e. $s>0$.
On each such slice, $P_a$ reorders the values of $f$ at $a+u$ and $a-u$.
Thus for a.e. $u>0$ and every $\lambda>0$,
\[
 \mathbf1_{\{(P_af)(a+u,s)>\lambda\}}
 +\mathbf1_{\{(P_af)(a-u,s)>\lambda\}}
 =\mathbf1_{\{f(a+u,s)>\lambda\}}
 +\mathbf1_{\{f(a-u,s)>\lambda\}}.
\]
Integrate in $u>0$ and use $x_1=a+u$ and $x_1=a-u$ on the respective
half-lines to obtain
\begin{align*}
 \bigl|\{x_1\in\mathbb R:(P_af)(x_1,s)>\lambda\}\bigr|
 &=\int_0^\infty
 \left(\mathbf1_{\{(P_af)(a+u,s)>\lambda\}}
 +\mathbf1_{\{(P_af)(a-u,s)>\lambda\}}\right)du\\
 &=\int_0^\infty
 \left(\mathbf1_{\{f(a+u,s)>\lambda\}}
 +\mathbf1_{\{f(a-u,s)>\lambda\}}\right)du\\
 &=\bigl|\{x_1\in\mathbb R:f(x_1,s)>\lambda\}\bigr|.
\end{align*}
These lengths are finite because $f(\cdot,s)\in L^1(\mathbb R)$ and
$\lambda>0$. Thus the slices are equimeasurable for a.e. $s>0$. Their
symmetric decreasing rearrangements agree, and Fubini gives
$(P_af)^*=f^*$ a.e. in $\mathbb R^2_+$. Set $D_a(u,s)=f(a+u,s)-f(a-u,s)$ and
\[
 K_{s,t}(r)=c_\alpha\bigl[(r^2+(s-t)^2)^{-\alpha/2}
                         -(r^2+(s+t)^2)^{-\alpha/2}\bigr].
\]
Write $p=f(a+u,s)$, $q=f(a-u,s)$, $r=f(a+v,t)$, and $w=f(a-v,t)$.
The product sums are
\[
 pr+qw=\frac{(p+q)(r+w)+(p-q)(r-w)}2,\quad
 pw+qr=\frac{(p+q)(r+w)-(p-q)(r-w)}2
\]
Polarization replaces $(p-q)(r-w)$ by $|p-q||r-w|$ in these
expressions. Hence
\begin{align}
 E(P_af)-E(f)
 ={}&\frac14\int_{(0,\infty)^4}
 [K_{s,t}(|u-v|)-K_{s,t}(u+v)]\notag\\
 &\qquad\times[|D_a(u,s)||D_a(v,t)|-D_a(u,s)D_a(v,t)]
 \,\dd u\,\dd s\,\dd v\,\dd t .\label{eq:polarization-defect}
\end{align}
To see that this integral is finite, set
$g(u,s)=f(a+u,s)+f(a-u,s)$. Then $|D_a|\le g$,
$\|g\|_1=\|f\|_1$, $\|g\|_2^2\le2\|f\|_2^2$, and
\[
 0\le K_{s,t}(|u-v|)-K_{s,t}(u+v)
 \le C\bigl((u-v)^2+(s-t)^2\bigr)^{-\alpha/2}.
\]
The last kernel is locally integrable in two dimensions. Since
$g\in L^1\cap L^2$, the same split at unit distance bounds its integral
against $g(u,s)g(v,t)$.

For $r>0$,
\[
 K'_{s,t}(r)=-\alpha c_\alpha r\left[(r^2+(s-t)^2)^{-(\alpha+2)/2}
                             -(r^2+(s+t)^2)^{-(\alpha+2)/2}\right]<0.
\]
The first factor in \eqref{eq:polarization-defect} is strictly positive
a.e., and the second is nonnegative. Thus $E(f)\le E(P_af)$. Applying
one-dimensional Riesz rearrangement \cite{BLL} to each pair of
horizontal slices gives $E(P_af)\le E(f^*)$, hence $E(f)\le E(f^*)$.

Suppose $E(f)=E(f^*)$. For every $a$, the defect vanishes. If both the
positive and negative sets of $D_a$ had positive measure, their product
would contribute strictly to the defect. Thus $D_a$ has one sign a.e.
Define
\[
 m(x)=\int_0^\infty f(x,s)\,\dd s,\qquad M=\|f\|_1>0,
 \qquad F(a)=\int_{-\infty}^a m(x)\,\dd x.
\]
Since $m\ge0$ and $m\in L^1$, $F$ is continuous with limits $0$ and $M$
at the two ends of the line. Choose $c$ with $F(c)=M/2$. A change of
variables gives
\[
 \int_0^\infty\!\int_0^\infty D_c(u,s)\,\dd s\,\dd u=M-2F(c)=0.
\]
Thus $D_c=0$ a.e. and $f$ is symmetric about $x_1=c$. A second center
would make the nonzero $L^1$ function $m$ periodic, so $c$ is unique.
For $a>c$, $F(a)>M/2$ (equality would give another center), and hence
\[
 \int_0^\infty\!\int_0^\infty D_a(u,s)\,\dd s\,du=M-2F(a)<0,
 \qquad D_a\le0\quad\text{a.e.}
\]
By Tonelli's theorem, $D_a(u,s)\le0$ for a.e. triple with
$a>c$ and $u,s>0$. The invertible change of variables
$x=a+u$, $y=a-u$ carries this inequality to a.e. $x>y$ with
$(x+y)/2>c$. In particular, $f(x,s)\le f(y,s)$ for a.e.
$c<y<x$ and $s>0$.
For a.e. $s$, put $h(t)=f(c+t,s)$. Average the pairwise inequality over
disjoint intervals about Lebesgue points $r<t$ and let their lengths go
to zero to obtain $h(t)\le h(r)$. If $S$ is the set of Lebesgue points,
then $H(t):=\sup_{q\in S,\ q>t}h(q)$ is nonincreasing and is bounded
above by the value of $h$ at any
Lebesgue point to the left of $t$. Right Lebesgue differentiation
gives $H=h$ on $S$. Thus for a.e. height the slice has a nonincreasing
representative to the right of $c$. By symmetry about $c$ and uniqueness
of rearrangement, this gives \eqref{eq:Steiner-equality-characterization}.

Conversely, simultaneous horizontal translation of both variables
preserves $G$. A common translate also preserves the impulse and $E$,
so \eqref{eq:Steiner-equality-characterization} implies equality.
\end{proof}

\begin{rmk}\label{rmk:direct-all-maximizers}
By Proposition~\ref{prop:direct-existence} and Lemma~\ref{lem:Steiner-equality},
every maximizer is a bounded patch with a unique horizontally Steiner
symmetric translate. We work with an arbitrary member of the centered
class.
\end{rmk}

\subsection{Four-dimensional lift and partial Schwarz rearrangement}

Horizontal Steiner symmetry gives interval sections parallel to the
axis. The four-dimensional representation of the potential quotient
follows from the angular integration in
\cite[proof of Lemma~3.4, leading to Eq.~(3.7)]{MR4565676}, with
$s=1-\alpha/2$ in their notation. The partial Schwarz rearrangement
and slice-recovery argument have an Euler analogue in
\cite[Section~3, especially Lemma~3.6, Case~II]{QSWrigidity}.
Here we verify the fractional-kernel normalization, the lifted density
constraint, and the strict derivative estimates needed for the graph
identification.

Fix an arbitrary horizontally Steiner symmetric maximizer $\omega\in\widehat K_1$.
By the preceding lemmas, $\omega$ is a patch with bounded essential
support and $\|x_2\omega\|_1=1$. In the lift, the vertical coordinate
$x_2>0$ corresponds to the radial coordinate $|z|$ for $z\in\mathbb R^3$,
while $x_1\in\mathbb R$ is unchanged. Set
\begin{equation}\label{eq:direct-lift}
 \widetilde c_\alpha:=\frac{\alpha c_\alpha}{2\pi},
 \qquad \rho_{x_1}(z):=\frac{\omega(x_1,|z|)}{|z|}.
\end{equation}
Define the lifted density arbitrarily on the null set $z=0$. Integrating
in polar coordinates in $\mathbb R^3$ gives
\begin{equation}\label{eq:direct-lift-mass}
 \int_{\mathbb R}\int_{\mathbb R^3}\rho_{x_1}(z)\,\dd z\,\dd x_1
 =4\pi\|x_2\omega\|_1=4\pi,
 \qquad 0\le\rho_{x_1}(z)\le\frac1{|z|}.
\end{equation}

The lifted mass above records the impulse. The identities below
express the potential quotient and energy in terms of the same
lifted density.

\begin{lem}\label{lem:direct-lift}
Let $0\le\omega\le1$ be any measurable density with $\|x_2\omega\|_1<\infty$.
For $x_2>0$ and $e\in\mathbb S^2$,
\begin{equation}\label{eq:direct-lift-potential}
 \frac{\mathcal G[\omega](x_1,x_2)}{x_2}
 =\widetilde c_\alpha\int_{\mathbb R}\int_{\mathbb R^3}
       \bigl((x_1-x_1')^2+|x_2 e-z|^2\bigr)^{-(\alpha+2)/2}
        \frac{\omega(x_1',|z|)}{|z|}\,\dd z\,\dd x_1'.
\end{equation}
Moreover,
\begin{equation}\label{eq:direct-lift-energy}
 \frac{\widetilde c_\alpha}{2}
 \int_{\mathbb R}\int_{\mathbb R}
 \int_{\mathbb R^3}\int_{\mathbb R^3}
 \frac{\omega(x_1,|z|)\omega(x_1',|z'|)}
 {|z||z'|\bigl((x_1-x_1')^2+|z-z'|^2\bigr)^{(\alpha+2)/2}}
 \,\dd z'\,\dd z\,\dd x_1'\,\dd x_1
 =4\pi E(\omega).
\end{equation}
\end{lem}
\begin{proof}
For $x_1,x_1'\in\mathbb R$, $x_2,s>0$, and $e\in\mathbb S^2$, away from
$(x_1,x_2)=(x_1',s)$, set $t=e\cdot\sigma$. The surface measure
for functions of $t$ is $2\pi\,\dd t$ on $[-1,1]$. Substituting
$u=(x_1-x_1')^2+x_2^2+s^2-2x_2st$ reverses the endpoints and gives
\begin{align*}
 &\int_{\mathbb S^2}
 \bigl((x_1-x_1')^2+|x_2 e-s\sigma|^2\bigr)^{-(\alpha+2)/2}\,d\sigma\\
 &\quad=\frac{\pi}{x_2s}
 \int_{(x_1-x_1')^2+(x_2-s)^2}^{(x_1-x_1')^2+(x_2+s)^2}
 u^{-(\alpha+2)/2}\,du\\
 &\quad=\frac{2\pi}{\alpha x_2s}
 \bigl[\bigl((x_1-x_1')^2+(x_2-s)^2\bigr)^{-\alpha/2}
       -\bigl((x_1-x_1')^2+(x_2+s)^2\bigr)^{-\alpha/2}\bigr].
\end{align*}
Using spherical coordinates $z=s\sigma$, so that
$\dd z=s^2\,\dd s\,d\sigma$, and then applying the angular integral above, we
obtain
\begin{align*}
&\widetilde c_\alpha
\int_{\mathbb R}\int_{\mathbb R^3}
\bigl((x_1-x_1')^2+|x_2e-z|^2\bigr)^{-(\alpha+2)/2}
\frac{\omega(x_1',|z|)}{|z|}\,\dd z\,\dd x_1'
\\
&\quad=\widetilde c_\alpha
\int_{\mathbb R}\int_0^\infty
\omega(x_1',s)s
\left[\int_{\mathbb S^2}
\bigl((x_1-x_1')^2+|x_2e-s\sigma|^2\bigr)^{-(\alpha+2)/2}
\,d\sigma\right]\dd s\,\dd x_1'
\\
&\quad=\widetilde c_\alpha
\int_{\mathbb R}\int_0^\infty
\omega(x_1',s)s\,\frac{2\pi}{\alpha x_2s}
\Bigl[
\bigl((x_1-x_1')^2+(x_2-s)^2\bigr)^{-\alpha/2}
 -
\bigl((x_1-x_1')^2+(x_2+s)^2\bigr)^{-\alpha/2}
\Bigr]\dd s\,\dd x_1'
\\
&\quad=\frac{c_\alpha}{x_2}
\int_{\mathbb R}\int_0^\infty
\omega(x_1',s)
\Bigl[
\bigl((x_1-x_1')^2+(x_2-s)^2\bigr)^{-\alpha/2}
-
\bigl((x_1-x_1')^2+(x_2+s)^2\bigr)^{-\alpha/2}
\Bigr]\dd s\,\dd x_1'
\\
&\quad=\frac{\mathcal G[\omega](x_1,x_2)}{x_2},
\qquad \widetilde c_\alpha=\frac{\alpha c_\alpha}{2\pi},
\end{align*}
where the last equality follows from the angular integral above and
the definition of $G$ in~\eqref{eq_G}. All integrands are nonnegative,
so Tonelli's theorem applies, and finiteness follows from
\eqref{eq:direct-potential}.

In \eqref{eq:direct-lift-potential}, rename the integration
variable $z$ as $z'$ and take $x_2=|z|$ and $e=z/|z|$ for
$z\ne0$. Multiplying both sides by
$\omega(x_1,|z|)/(2|z|)$ and integrating over
$\mathbb R\times\mathbb R^3$, we obtain
\begin{align*}
&\frac12\int_{\mathbb R}\int_{\mathbb R^3}
\frac{\omega(x_1,|z|)\mathcal G[\omega](x_1,|z|)}{|z|^2}
\,\dd z\,\dd x_1
\\
&\quad=\frac12\int_{\mathbb R}\int_0^\infty\int_{\mathbb S^2}
\omega(x_1,s)\mathcal G[\omega](x_1,s)
\,d\sigma\,\dd s\,\dd x_1
\\
&\quad=2\pi\int_{\mathbb R}\int_0^\infty
\omega(x_1,s)\mathcal G[\omega](x_1,s)\,\dd s\,\dd x_1
\\
&\quad=4\pi E(\omega)
\\
&\quad=\frac{\widetilde c_\alpha}{2}
\int_{\mathbb R}\int_{\mathbb R}
\int_{\mathbb R^3}\int_{\mathbb R^3}
\frac{\omega(x_1,|z|)\omega(x_1',|z'|)}
{|z||z'|\bigl((x_1-x_1')^2+|z-z'|^2\bigr)^{(\alpha+2)/2}}
\,\dd z'\,\dd z\,\dd x_1'\,\dd x_1,
\end{align*}
which proves \eqref{eq:direct-lift-energy}. Tonelli's theorem justifies
the exchange of integrals because the integrand is nonnegative.
\end{proof}

For a.e. $x_1$, let $\rho_{x_1}^{\#}$ denote the Schwarz rearrangement of
$\rho_{x_1}$ in $\mathbb R^3$. Set
$V(x_1,t)=|\{z\in\mathbb R^3:\rho_{x_1}(z)>t\}|$ and
$R(x_1,t)=(3V(x_1,t)/(4\pi))^{1/3}$. Tonelli's theorem gives
measurability of $V$. The following representation is jointly measurable
and nonincreasing in $|z|$:
\[
 \rho_{x_1}^{\#}(z)=\int_0^\infty\mathbf1_{|z|<R(x_1,t)}\,\dd t,
 \qquad \omega^\#(x_1,x_2):=x_2\rho_{x_1}^{\#}(x_2e)
 \quad(x_2>0,\ e\in\mathbb S^2).
\]
This definition is independent of the choice of $e$.
For a.e. $x_1$, $R(x_1,\cdot)$ is nonincreasing and right-continuous
on $(0,\infty)$, by continuity of measure as the superlevel sets
increase when $t$ decreases to a fixed positive level. If $|z|<R(x_1,t)$,
then $|z|<R(x_1,t')$ for some $t'>t$, so the defining integral
for $\rho_{x_1}^\#$ exceeds $t$. If $|z|\ge R(x_1,t)$, the integrand
vanishes at all levels above $t$. Thus
$|\{\rho_{x_1}^\#>t\}|=4\pi R(x_1,t)^3/3=V(x_1,t)$.

To use the rearranged density in the original variational problem,
we check that it preserves the impulse and respects the unit
amplitude bound.

\begin{lem}
\label{lem:direct-partial}
The function $\omega^\#$ is horizontally Steiner symmetric, has bounded
support, and satisfies
\begin{equation}\label{eq:direct-partial}
 0\le\omega^\#\le1,\qquad \|x_2\omega^\#\|_1=1,\qquad
 E(\omega^\#)\ge E(\omega).
\end{equation}
In particular, $\omega^\#$ is again a maximizer in $\widehat K_1$.
\end{lem}
\begin{proof}
Since $0\le\omega\le1$, for a.e. $x_1$ and every $t>0$ the set
$\{\rho_{x_1}>t\}$ lies in $\{|z|<1/t\}$ up to a null set. Therefore
$R(x_1,t)\le1/t$, and for $x_2>0$,
\begin{equation}\label{eq:direct-obstacle}
 \frac{\omega^\#(x_1,x_2)}{x_2}
 =\int_0^\infty\mathbf1_{\{x_2<R(x_1,t)\}}\,\dd t
 \le\int_0^{1/x_2}\dd t=\frac{1}{x_2},
\end{equation}
which proves $\omega^\#\le1$. Equimeasurability in each $x_1$-slice
gives
\[
 \int_{\mathbb R^3}\rho_{x_1}^{\#}(z)\,\dd z
 =\int_{\mathbb R^3}\rho_{x_1}(z)\,\dd z
 \quad\text{for a.e. }x_1,
\]
so \eqref{eq:direct-lift-mass} implies that the impulse is preserved.
Since $\omega$ has bounded support, the radii $R(x_1,t)$ are uniformly
bounded and vanish for $x_1$ outside a bounded interval. Hence
$\omega^\#$ has bounded support. For a.e. pair $0\le x_1<x_1'$,
horizontal Steiner symmetry gives $\rho_{x_1'}\le\rho_{x_1}$ a.e.
Therefore $V(x_1',t)\le V(x_1,t)$ and the rearranged quotients have
the same order. Reflection symmetry in $x_1$ is preserved as well.

By \eqref{eq:direct-lift-mass} and Tonelli's theorem, the lifted density
lies in $L^1(\mathbb R^3)$ for a.e. $x_1$.
By equimeasurability, the rearranged density has the same property.
For a.e. pair $x_1,x_1'$, set $b=x_1-x_1'$. The kernel
\[
 k_b(z):=\bigl(b^2+|z|^2\bigr)^{-(\alpha+2)/2},
 \qquad k_{b,N}(z):=\min\{k_b(z),N\}\mathbf1_{\{|z|<N\}}
\]
is radially nonincreasing, as is its truncation $k_{b,N}$ for
$N\in\mathbb N$. The latter is bounded and compactly supported. Write
$\rho_{x_1,N}:=\min\{\rho_{x_1},N\}$ and
$\rho^\#_{x_1,N}:=\min\{\rho^\#_{x_1},N\}$. These truncations are
equimeasurable because their superlevel sets for $0<t<N$ coincide with
those of their respective untruncated densities and are empty for
$t\ge N$. Since $\rho^\#_{x_1,N}$ is radially nonincreasing, it is the
Schwarz rearrangement of $\rho_{x_1,N}$.

Applying the three-dimensional Riesz rearrangement inequality to the
truncated slices and kernel gives, with both variables in $\mathbb R^3$,
\[
 \iint
 k_{b,N}(z-z')\rho_{x_1,N}(z)\rho_{x_1',N}(z')\,\dd z\,\dd z'
 \le \iint
 k_{b,N}(z-z')\rho^\#_{x_1,N}(z)\rho^\#_{x_1',N}(z')\,\dd z\,\dd z'.
\]
As $N\to\infty$, all the truncated factors increase pointwise a.e. to
their untruncated values. The monotone convergence theorem therefore gives
\[
 \iint
 k_b(z-z')\rho_{x_1}(z)\rho_{x_1'}(z')\,\dd z\,\dd z'
 \le \iint
 k_b(z-z')\rho^\#_{x_1}(z)\rho^\#_{x_1'}(z')\,\dd z\,\dd z'.
\]
The diagonal $\{(x_1,x_1'):x_1=x_1'\}$ has two-dimensional measure zero.
Even on the diagonal, the kernel is locally integrable since
\[
 \int_{|z|<1}|z|^{-\alpha-2}\,\dd z
 =4\pi\int_0^1x_2^{-\alpha}\,\dd x_2
 =\frac{4\pi}{1-\alpha}<\infty.
\]
Integrate the slice inequality in $x_1,x_1'$ using Tonelli's theorem.
Applying \eqref{eq:direct-lift-energy} to $\omega$ and $\omega^\#$ yields
$E(\omega)\le E(\omega^\#)$. Both energies are finite by
\eqref{eq:direct-potential}. Since
$\omega^\#\in\widehat K_1$ and $\omega$ is a maximizer,
\[
 \widehat I_1=E(\omega)\le E(\omega^\#)\le\widehat I_1.
\]
Hence $E(\omega^\#)=\widehat I_1$, so $\omega^\#$ is also a maximizer.
\end{proof}

Radial monotonicity makes the positive set of the lifted density a
ball in each nonempty slice, up to null sets. The characteristic-function
property then turns these slices into vertical sections of a patch.

\begin{lem}
\label{lem:direct-subgraph}
The maximizer $\omega^\#$ has the subgraph representation
\begin{equation}\label{eq:direct-subgraph}
 \omega^\#(x_1,x_2)=\mathbf1_{0<x_2<f(x_1)}\quad\text{a.e.},
\end{equation}
where $f$ is measurable, bounded, compactly supported, even, and
nonincreasing on $(0,\infty)$.
\end{lem}
\begin{proof}
By Lemma~\ref{lem:direct-bangbang}, $\omega^\#$ takes values in $\{0,1\}$
a.e.
For a.e. $x_1$, the function $x_2\mapsto\omega^\#(x_1,x_2)/x_2$ is nonincreasing,
so its positive set is an initial interval $(0,f(x_1))$, up to a null set.
On this interval, $\omega^\#(x_1,x_2)>0$ and thus
$\omega^\#(x_1,x_2)=1$ a.e. The identity
$f(x_1)^2/2=\int_0^\infty x_2\omega^\#(x_1,x_2)\,\dd x_2$ gives measurability.
Bounded support, evenness, and monotonicity in $x_1>0$ follow from
Lemma~\ref{lem:direct-partial}.
\end{proof}

\begin{lem}\label{lem:all-maximizers-graph}
Every horizontally centered maximizer agrees almost everywhere with
its partial Schwarz rearrangement \(\omega^\#\).
\end{lem}

\begin{proof}
For almost every $x_1$, the lifted density
\[
 |z|^{-1}\omega(x_1,|z|)
\]
and the lifted density
\(|z|^{-1}\mathbf1_{(0,f(x_1))}(|z|)\) are equimeasurable on
\(\mathbb R^3\). In a lifted slice of a patch, the density exceeds
\(1/R\) exactly on the occupied radii with \(0<|z|<R\), up to null
sets. The two superlevel measures therefore record the occupied
volumes inside the ball of radius \(R\). In polar coordinates,
their equality gives
\[
  4\pi\int_0^R\omega(x_1,r)r^2\,\dd r
 =4\pi\int_0^{\min\{R,f(x_1)\}}r^2\,\dd r
 =\frac{4\pi}{3}\min\{R,f(x_1)\}^3 .
\]
Take the intersection of the full-measure sets of slices for positive
rational \(R\). Both integrals as functions of \(R\) are locally
absolutely continuous. Thus the identity extends to all \(R>0\)
and can be differentiated for a.e. \(R\). Dividing by \(4\pi R^2\) gives
\[
 \omega(x_1,R)=\mathbf1_{(0,f(x_1))}(R)
 \quad\text{for a.e. }(x_1,R).
\]
Fubini's theorem gives \(\omega=\omega^\#\) almost everywhere.
\end{proof}

\subsection{Strict monotonicity of the potential quotient}

The rearranged maximizer has a subgraph representation almost
everywhere. Strict monotonicity of its potential quotient and of its
trace on the axis will identify the boundary pointwise.

\begin{lem}\label{lem:direct-vertical}
For any centered maximizer $\omega=\omega^\#$,
\begin{equation}\label{eq:direct-vertical}
 \partial_{x_2}\left(\frac{\mathcal G[\omega](x_1,x_2)}{x_2}\right)<0
 \qquad (x_1\in\mathbb R,\ x_2>0).
\end{equation}
\end{lem}
\begin{proof}
Use \eqref{eq:direct-lift-potential} with $\omega=\omega^\#$.
Fix a target $(x_1,x_2 e)\in\mathbb R\times\mathbb R^3$ with $x_2>0$.
For source points $(x_1',z)$ sufficiently close to the target,
$|z|\ge x_2/2$, so $\omega(x_1',|z|)/|z|\le 2/x_2$.
The gradient of the four-dimensional kernel is bounded by
\[
 C_\alpha\bigl((x_1-x_1')^2+|x_2 e-z|^2\bigr)^{-(\alpha+3)/2},
\]
which is locally integrable in four dimensions because $\alpha<1$.
Away from the target, the gradient kernel is bounded, and
\eqref{eq:direct-lift-mass} gives an integrable source.
To justify differentiation under the integral sign, fix
$0<\rho<x_2/4$. For $|h|<\rho/2$ and
$(x_1',z)\in B_\rho((x_1,x_2e))$, the triangle inequality gives
\[
 \begin{aligned}
 &\bigl((x_1-x_1')^2+|(x_2+h)e-z|^2\bigr)^{1/2}
 \le
 \bigl((x_1-x_1')^2+|x_2e-z|^2\bigr)^{1/2}+|h|
 <\rho+\frac{\rho}{2}<2\rho.
 \end{aligned}
\]
Thus $B_\rho((x_1,x_2e))\subset
B_{2\rho}((x_1,(x_2+h)e))$. Since $|z|\ge x_2-\rho>x_2/2$,
integration in four-dimensional polar coordinates gives
\[
 \begin{aligned}
 &\int_{B_\rho((x_1,x_2e))}
 \frac{\omega(x_1',|z|)}{|z|}
 \frac{\dd x_1'\,\dd z}
 {\bigl((x_1-x_1')^2+|(x_2+h)e-z|^2\bigr)^{(\alpha+3)/2}}\\
 &\quad\le \frac{2}{x_2}
 \int_{B_{2\rho}((x_1,(x_2+h)e))}
 \frac{\dd x_1'\,\dd z}
 {\bigl((x_1-x_1')^2+|(x_2+h)e-z|^2\bigr)^{(\alpha+3)/2}}\\
 &\quad= \frac{4\pi^2}{x_2}
 \int_0^{2\rho}r^{-\alpha}\,\dd r
 \le \frac{C_\alpha}{x_2}\rho^{1-\alpha}.
 \end{aligned}
\]
Thus the contribution of this ball to the integral of the
differentiated kernel tends to zero uniformly in $|h|<\rho/2$
as $\rho\downarrow0$. On the other hand, if $(x_1',z)\notin B_\rho((x_1,x_2e))$
and $|h|<\rho/2$, the reverse triangle inequality gives
\[
 \bigl((x_1-x_1')^2+|(x_2+h)e-z|^2\bigr)^{1/2}
 \ge \bigl((x_1-x_1')^2+|x_2e-z|^2\bigr)^{1/2}-|h|
 \ge \rho-|h|>\frac{\rho}{2}.
\]
Consequently,
\[
 \begin{aligned}
 &\left|\partial_{x_2}
 \bigl((x_1-x_1')^2+|(x_2+h)e-z|^2\bigr)^{-(\alpha+2)/2}\right|\\
 &\qquad\le
 \frac{\alpha+2}
 {\bigl((x_1-x_1')^2+|(x_2+h)e-z|^2\bigr)^{(\alpha+3)/2}}
 \le (\alpha+2)\left(\frac{2}{\rho}\right)^{\alpha+3}
 \le C_\alpha\rho^{-\alpha-3}.
 \end{aligned}
\]
Thus, for each fixed $\rho>0$, the differentiated integrand
on the complement of $B_\rho((x_1,x_2e))$ is dominated by
$C_\alpha\rho^{-\alpha-3}\omega(x_1',|z|)/|z|$,
which is independent of $h$ and integrable by
\eqref{eq:direct-lift-mass}. Let $D(x_2)$ denote the integral obtained by differentiating
the kernel in \eqref{eq:direct-lift-potential} with respect
to $x_2$. Combining dominated convergence on this complement
with the preceding local estimate, we obtain
\[
 \limsup_{h\to0}|D(x_2+h)-D(x_2)|
 \le \frac{C_\alpha}{x_2}\rho^{1-\alpha}.
\]
Letting $\rho\downarrow0$ and using $\alpha<1$, we conclude
that $D$ is continuous on $(0,\infty)$. The fundamental
theorem of calculus and Fubini's theorem therefore justify
differentiation under the integral sign.

Use the kernel $k_b$ defined in the proof of Lemma~\ref{lem:direct-partial}. For $b>0$ and $R>0$,
define $B_{b,R}$ by the first formula below, and set $B_{b,0}\equiv0$.
The divergence theorem gives the derivative in the second formula.
\[
 B_{b,R}(x_2)=\int_{|z|<R}k_b(x_2e-z)\,\dd z,
 \quad B'_{b,R}(x_2)=-\int_{|z|=R} k_b(x_2e-z)\frac{z\cdot e}{R}\,\dd S_z.
\]
Pairing $z$ with $\bar z=z-2(z\cdot e)e$ on the hemisphere $z\cdot e>0$
yields
\[
 B'_{b,R}(x_2)
 =-\int_{\{|z|=R,\ z\cdot e>0\}}\frac{z\cdot e}{R}
   \bigl[k_b(x_2e-z)-k_b(x_2e-\bar z)\bigr]\,\dd S_z<0,
\]
since $|x_2 e-z|<|x_2 e-\bar z|$ and $\alpha+2>0$.
By the layer-cake representation above, the lifted density for
$\omega=\omega^\#$ is $\int_0^\infty\mathbf1_{|z|<R(x_1',t)}\,\dd t$
for a.e. $(x_1',z)$.
For $x_1'\ne x_1$, the preceding inequality applies with
$b=|x_1-x_1'|$. The local and far-field bounds above give absolute
integrability of the derivative. Fubini's theorem then gives
\[
 \partial_{x_2}\left(\frac{\mathcal G[\omega](x_1,x_2)}{x_2}\right)
 =\widetilde c_\alpha\int_{\mathbb R}\int_0^\infty
 B'_{|x_1-x_1'|,R(x_1',t)}(x_2)\,\dd t\,\dd x_1'<0.
\]
The set of pairs $(x_1',t)$ for which $R(x_1',t)>0$ has positive measure
because $\|x_2\omega\|_1=1$. The integral is therefore strictly negative.
\end{proof}

Vertical monotonicity controls the height of each column. Locating
the contact interval also requires control of the quotient's trace
along the axis.

\begin{lem}\label{lem:direct-horizontal}
For $x_1,x_2>0$, $\partial_{x_1}\mathcal G[\omega](x_1,x_2)<0$.
Moreover, the function given by
\begin{equation}\label{eq:direct-axis}
 \partial_{x_2}\widetilde{\mathcal G[\omega]}(x_1,0)
 =2\alpha c_\alpha\iint_{\mathbb R^2_+}
 \frac{y_2\omega(y_1,y_2)}
      {\bigl((x_1-y_1)^2+y_2^2\bigr)^{1+\alpha/2}}\,\dd y_1\,\dd y_2
\end{equation}
is continuous and even, strictly decreases for $x_1>0$, and tends to
zero as $|x_1|\to\infty$.
\end{lem}
\begin{proof}
For a.e. $s>0$, define
\[
 l(s):=\frac12\int_{\mathbb R}\omega(y_1,s)\,\dd y_1.
\]
Since $\omega$ is a horizontally Steiner symmetric patch
with bounded essential support, $l$ is bounded and measurable,
and
\[
 \omega(y_1,s)=\mathbf1_{(-l(s),l(s))}(y_1)
 \qquad\text{for a.e. }(y_1,s)\in\mathbb R^2_+.
\]
By Fubini's theorem,
\[
 1=\|x_2\omega\|_1
 =2\int_0^\infty sl(s)\,\dd s,
\]
so the set $\{s>0:l(s)>0\}$ has positive measure.
For $x_2,s>0$ and $s\ne x_2$, the expression
\[
 (t^2+(x_2-s)^2)^{-\alpha/2}-(t^2+(x_2+s)^2)^{-\alpha/2}
\]
is even in $t$. For $t>0$, its derivative is
\[
 -\alpha t\left[(t^2+(x_2-s)^2)^{-1-\alpha/2}
 -(t^2+(x_2+s)^2)^{-1-\alpha/2}\right]<0.
\]
Integrating over the horizontal slices gives
\[
 \mathcal G[\omega](x_1,x_2)
 =c_\alpha\int_0^\infty\!\int_{-l(s)}^{l(s)}
 \bigl[((x_1-y)^2+(x_2-s)^2)^{-\alpha/2}
 -((x_1-y)^2+(x_2+s)^2)^{-\alpha/2}\bigr]\,\dd y\,\dd s.
\]
For $x_1>0$, differentiation with respect to $x_1$ gives
\begin{equation}\label{eq:direct-horizontal-derivative}
\begin{aligned}
 \partial_{x_1}\mathcal G[\omega](x_1,x_2)
 &=c_\alpha\int_0^\infty
 \bigl[((x_1+l(s))^2+(x_2-s)^2)^{-\alpha/2}
 -((x_1+l(s))^2+(x_2+s)^2)^{-\alpha/2}\\
 &\quad-((x_1-l(s))^2+(x_2-s)^2)^{-\alpha/2}
 +((x_1-l(s))^2+(x_2+s)^2)^{-\alpha/2}\bigr]\,\dd s<0.
\end{aligned}
\end{equation}
For $s\ne x_2$, set
\[
 K_s(t):=(t^2+(x_2-s)^2)^{-\alpha/2}
 -(t^2+(x_2+s)^2)^{-\alpha/2}.
\]
Then
\[
 0<K_s(t)\le (t^2+(x_2-s)^2)^{-\alpha/2}
 \le |x_2-s|^{-\alpha}.
\]
Writing
\[
 I_s(x_1):=\int_{-l(s)}^{l(s)}K_s(x_1-y)\,\dd y
 =\int_{x_1-l(s)}^{x_1+l(s)}K_s(t)\,\dd t,
\]
the fundamental theorem of calculus gives
\[
 I_s'(x_1)=K_s(x_1+l(s))-K_s(x_1-l(s)).
\]
Consequently, for $h\ne0$,
\[
 \begin{aligned}
 \left|\frac{I_s(x_1+h)-I_s(x_1)}{h}\right|
 &=\left|\int_0^1 I_s'(x_1+th)\,\dd t\right| \le 2|x_2-s|^{-\alpha}
 \mathbf1_{\{l(s)>0\}}.
 \end{aligned}
\]
Since $\alpha<1$ and $l$ has bounded support,
\[
 \int_0^\infty |x_2-s|^{-\alpha}
 \mathbf1_{\{l(s)>0\}}\,\dd s<\infty.
\]
Hence, by the dominated convergence theorem,
\[
 \begin{aligned}
 \partial_{x_1}\mathcal G[\omega](x_1,x_2)
 &=c_\alpha\lim_{h\to0}\int_0^\infty
 \frac{I_s(x_1+h)-I_s(x_1)}{h}\,\dd s =c_\alpha\int_0^\infty
 \bigl[K_s(x_1+l(s))-K_s(x_1-l(s))\bigr]\,\dd s.
 \end{aligned}
\]
For $x_1>0$ and $l(s)>0$, we have
\[
 (x_1+l(s))^2-(x_1-l(s))^2=4x_1l(s)>0.
\]
Since $K_s$ is even and strictly decreasing on $(0,\infty)$,
\[
 K_s(x_1+l(s))-K_s(x_1-l(s))
 \begin{cases}
 <0,& l(s)>0,\\
 =0,& l(s)=0.
 \end{cases}
\]
As $|\{s>0:l(s)>0\}|>0$, we conclude that
\[
 \partial_{x_1}\mathcal G[\omega](x_1,x_2)<0.
\]

Differentiating the odd potential at the axis gives \eqref{eq:direct-axis}.
Writing $s=y_2$ and integrating over the horizontal slices gives
\[
 \partial_{x_2}\widetilde{\mathcal G[\omega]}(x_1,0)
 =2\alpha c_\alpha\int_0^\infty\int_{-l(s)}^{l(s)}
 \frac{s}{\bigl((x_1-y_1)^2+s^2\bigr)^{1+\alpha/2}}\,\dd y_1\,\dd s.
\]
The slice integral is even in $x_1$, and continuity follows from
Lemma~\ref{lem_gw:C1}. For $s>0$ and $x_1>0$, differentiating the inner
integral gives
\begin{align*}
 \frac{\dd}{\dd x_1}\int_{-l(s)}^{l(s)}
 \frac{s\,\dd y_1}{\bigl((x_1-y_1)^2+s^2\bigr)^{1+\alpha/2}}
 &=\frac{s}{((x_1+l(s))^2+s^2)^{1+\alpha/2}}
 -\frac{s}{((x_1-l(s))^2+s^2)^{1+\alpha/2}}\le0,
\end{align*}
with strict inequality if $l(s)>0$. Thus, for $0<a<b$, the
difference between the inner integrals at $a$ and $b$ is nonnegative
for a.e. $s$ and positive on $\{s>0:l(s)>0\}$. Integrating in $s$ yields
$\partial_{x_2}\widetilde{\mathcal G[\omega]}(a,0)>
\partial_{x_2}\widetilde{\mathcal G[\omega]}(b,0)$.
Finally, choose $L>0$ such that $l(s)\le L$ a.e. For $|x_1|\ge2L$,
$|x_1-y_1|\ge |x_1|/2$ on the support of $\omega$, and hence
\[
 0\le\partial_{x_2}\widetilde{\mathcal G[\omega]}(x_1,0)
 \le 2^{\alpha+3}\alpha c_\alpha |x_1|^{-2-\alpha}
 \|x_2\omega\|_1\longrightarrow0
 \qquad\text{as }|x_1|\to\infty.
\]
\end{proof}

\subsection{Graph structure, contact, and traveling speed}

The variational threshold and the monotonicity estimates determine
the open patch and its contact interval. We then verify the weak
traveling-wave equation; the threshold variation also gives its speed.

\begin{proof}[Proof of the existence part of Theorem~\ref{thm:main}]
Let $\omega$ be any centered maximizer. By
Lemma~\ref{lem:all-maximizers-graph}, it agrees with $\omega^\#$.
It is a patch with bounded support
and unit impulse. Let $W>0$ be the threshold from
Lemma~\ref{lem:direct-bathtub}. Since $E(\omega)=\widehat I_1$,
its definition gives $W=(4-\alpha)E(\omega)/3$.
Lemma~\ref{lem_gw:C1} gives
\[
 \lim_{x_2\downarrow0}\frac{\mathcal G[\omega](x_1,x_2)}{x_2}
 =\partial_{x_2}\widetilde{\mathcal G[\omega]}(x_1,0).
\]
By Lemma~\ref{lem:direct-vertical}, $\mathcal G[\omega](x_1,x_2)/x_2$ is
strictly decreasing in $x_2>0$. The boundedness of $\mathcal G[\omega]$
implies that the quotient tends to zero as $x_2\to\infty$. For each
$x_1\in\mathbb R$, the quotient equals $W$ at most once. The level set
$\{\mathcal G[\omega]=Wx_2\}\cap\mathbb R^2_+$ therefore has measure
zero by Fubini's theorem:
\[
 \left|\left\{(x_1,x_2):x_2>0,\ \mathcal G[\omega](x_1,x_2)=Wx_2\right\}\right|
 =\int_{\mathbb R}
 \left|\left\{x_2>0:\frac{\mathcal G[\omega](x_1,x_2)}{x_2}=W\right\}\right|\,\dd x_1
 =0.
\]
The bounding indicators in \eqref{eq:direct-EL} agree outside this
null set. Hence
\begin{equation}\label{eq:direct-level-set}
 \omega=\mathbf1_{\{\mathcal G[\omega](x_1,x_2)>Wx_2\}}\quad\text{a.e. on }\mathbb R^2_+.
\end{equation}

Since $\omega\ne0$, \eqref{eq:direct-level-set} gives a point $(x_1^*,x_2^*)$
with $\mathcal G[\omega](x_1^*,x_2^*)/x_2^*>W$. Strict vertical monotonicity implies
$\partial_{x_2}\widetilde{\mathcal G[\omega]}(x_1^*,0)>W$.
By Lemma~\ref{lem:direct-horizontal}, the trace on the axis is continuous
and even. It decreases strictly on $(0,\infty)$ and tends to zero at
infinity. Thus there is a unique $a>0$ such that
\begin{equation}\label{eq:direct-a}
 \partial_{x_2}\widetilde{\mathcal G[\omega]}(a,0)=W,\qquad
 \{x_1:\partial_{x_2}\widetilde{\mathcal G[\omega]}(x_1,0)>W\}=(-a,a).
\end{equation}
For $|x_1|<a$, the quotient decreases continuously from a value above $W$
at the axis to zero as $x_2\to\infty$. Hence there is a unique
$f(x_1)>0$ with
\begin{equation}\label{eq:direct-implicit}
 \mathcal G[\omega](x_1,f(x_1))=Wf(x_1).
\end{equation}
On the other hand, Lemma~\ref{lem:direct-vertical} and
\eqref{eq:direct-a} give
\begin{equation}\label{eq:direct-exterior}
 \frac{\mathcal G[\omega](x_1,x_2)}{x_2}<W
 \qquad (|x_1|\ge a,\ x_2>0).
\end{equation} 
Consequently
\[
 \{(x_1,x_2):x_2>0,\ \mathcal G[\omega](x_1,x_2)>Wx_2\}
 =\{(x_1,x_2):|x_1|<a,\ 0<x_2<f(x_1)\}.
\]
The set is open, and its indicator equals $\omega$ a.e. by
\eqref{eq:direct-level-set}. Set
\[
 \Omega:=\{(x_1,x_2)\in\mathbb R^2_+:
 \mathcal G[\omega](x_1,x_2)>Wx_2\}.
\]
Since $\omega$ has bounded essential support, there exists
$R>0$ such that $\omega=0$ a.e. on
$\mathbb R^2_+\setminus\overline{B_R(0)}$.
By \eqref{eq:direct-level-set},
\[
 |\Omega\setminus\overline{B_R(0)}|
 =\int_{\mathbb R^2_+\setminus\overline{B_R(0)}}
 \mathbf1_\Omega(x)\,\dd x
 =\int_{\mathbb R^2_+\setminus\overline{B_R(0)}}
 \omega(x)\,\dd x=0.
\]
If $x^*\in\Omega\setminus\overline{B_R(0)}$, then by openness
there exists $\delta>0$ such that
$B_\delta(x^*)\subset\Omega\setminus\overline{B_R(0)}$.
Consequently,
\[
 0=|\Omega\setminus\overline{B_R(0)}|
 \ge |B_\delta(x^*)|=\pi\delta^2>0,
\]
a contradiction. Hence $\Omega\subseteq\overline{B_R(0)}$.

At $x_2=f(x_1)$, \eqref{eq:direct-implicit} and
Lemma~\ref{lem:direct-vertical} imply
\[
 \partial_{x_2}\mathcal G[\omega](x_1,f(x_1))-W
 =f(x_1)\left.\partial_{x_2}\left(\frac{\mathcal G[\omega](x_1,x_2)}{x_2}\right)
 \right|_{x_2=f(x_1)}<0.
\]
The implicit function theorem therefore applies to
$\mathcal G[\omega](x_1,x_2)-Wx_2=0$. Lemma~\ref{lem_gw:C1} then gives
$f\in C^{1,1-\alpha}_{\rm loc}((-a,a))$. Evenness of $\mathcal G[\omega]$
in $x_1$ gives $f(-x_1)=f(x_1)$. For $0<x_1<a$,
\[
 f'(x_1)=-\frac{\partial_{x_1}\mathcal G[\omega](x_1,f(x_1))}
 {\partial_{x_2}\mathcal G[\omega](x_1,f(x_1))-W}<0
\]
by Lemmas~\ref{lem:direct-vertical} and~\ref{lem:direct-horizontal}.
In particular, $f'(0)=0$.

By monotonicity and evenness, $f$ extends continuously to
$[-a,a]$. If $f(a)>0$, letting $x_1\uparrow a$ in
\eqref{eq:direct-implicit} gives
$\mathcal G[\omega](a,f(a))=Wf(a)$, contradicting
\eqref{eq:direct-exterior}.
Thus $f(\pm a)=0$ by evenness. 

By evenness and monotonicity,
\[
 \int_{-a}^a|f'(x_1)|\,\dd x_1
 =2\lim_{r\uparrow a}\int_0^r -f'(x_1)\,\dd x_1
 =2f(0)<\infty.
\]
In particular, $f\in BV((-a,a))$. Since $f(\pm a)=0$,
the boundary terms in integration by parts on $(-r,r)$
vanish as $r\uparrow a$. Hence the zero extension of $f$
belongs to $W^{1,1}(\mathbb R)$ with weak derivative
$f'\mathbf1_{(-a,a)}$.

Let $l$ be the inverse of $f|_{[0,a]}$ and extend it by
zero for $s>f(0)$. Then $l$ is continuous on $[0,\infty)$,
with $l(0)=a$, and the horizontal section of $\Omega$ at
height $s>0$ is $\{(x_1,s):|x_1|<l(s)\}$.

By \eqref{eq:graph-class}, \(\Omega\) is connected and
\(\overline{\Omega}\cap\overline{\Omega^-}=[-a,a]\times\{0\}\).
Since \(f\) is continuous and \(f(0)>0\), we have
\(B_R(0)\cap\mathbb R^2_+\subset\Omega\) for some \(R>0\).
The interior analyticity and \(C^1\) regularity up to the
endpoints in Theorem~\ref{thm:geometry} follow from
Theorems~\ref{reg:analytic} and~\ref{ep:main}, respectively.

It remains to verify \eqref{nonexist:eq:weak-travel} with
$c=W$. Let $\theta_0$ be the odd extension of $\omega$ in
$x_2$, and set
\[
 \Psi=\widetilde{\mathcal G[\omega]}-Wx_2,\qquad
 u_0=\nabla^\perp\widetilde{\mathcal G[\omega]}.
\]
By \eqref{eq:direct-level-set} and odd reflection,
$\theta_0(x)=\operatorname{sgn}(x_2)
 \mathbf1_{\{\operatorname{sgn}(x_2)\Psi(x)>0\}}$
a.e. in $\mathbb R^2$.
Since $\Psi$ is odd in $x_2$, we have
\[
 (\operatorname{sgn}(x_2)\Psi(x))_+
 =\Psi_+(x_1,|x_2|).
\]
The right-hand side is locally Lipschitz on $\mathbb R^2$
by Lemma~\ref{lem_gw:C1} and has bounded support by
\eqref{eq:direct-level-set} and reflection. In particular,
its distributional gradient has no singular part on the axis.
Applying the chain rule on each half-plane and using
$\nabla^\perp\Psi=u_0-We_1$, we obtain
\[
 \begin{aligned}
 \nabla^\perp\bigl[(\operatorname{sgn}(x_2)\Psi)_+\bigr]
 =\operatorname{sgn}(x_2)
   \mathbf1_{\{\operatorname{sgn}(x_2)\Psi>0\}}
   \nabla^\perp\Psi =\theta_0(u_0-We_1)
 \qquad\text{a.e. in }\mathbb R^2.
 \end{aligned}
\]
Since the divergence of a rotated gradient vanishes in the
sense of distributions, this proves \eqref{nonexist:eq:weak-travel}.

Now set $\theta(t,x)=\theta_0(x-Wte_1)$. By translation
invariance of the convolution, the corresponding velocity
is $u(t,x)=u_0(x-Wte_1)$.
For $\varphi\in C_c^\infty([0,\infty)\times\mathbb R^2)$,
put $\eta(t,y)=\varphi(t,y+Wte_1)$. Then
\[
 \partial_t\eta(t,y)
 =(\partial_t\varphi+W\partial_{x_1}\varphi)(t,y+Wte_1).
\]
Changing variables $x=y+Wte_1$ and applying
\eqref{nonexist:eq:weak-travel} to $\eta(t,\cdot)$
for each fixed $t$, we obtain
\[
 \begin{aligned}
 &\int_{\mathbb R^2}\theta(t,x)
   (\partial_t\varphi+u\cdot\nabla\varphi)\,\dd x=\int_{\mathbb R^2}\theta_0(y)
   \bigl[\partial_t\eta+(u_0-We_1)\cdot\nabla\eta\bigr]\,\dd y=\frac{\dd}{\dd t}\int_{\mathbb R^2}
   \theta_0(y)\eta(t,y)\,\dd y .
 \end{aligned}
\]
Since $\eta(0,y)=\varphi(0,y)$ and $\eta$ vanishes for all
sufficiently large $t$, integration in time gives
\[
 \int_0^\infty\!\!\int_{\mathbb R^2}
 \theta(\partial_t\varphi+u\cdot\nabla\varphi)\,\dd x\,\dd t
 +\int_{\mathbb R^2}\theta_0(x)\varphi(0,x)\,\dd x=0.
\]
Thus $\theta$ is a weak solution of \eqref{eq:gSQG}
with initial datum $\theta_0$.
\end{proof}




\section{Nonexistence of graph-type Sadovskii patches}\label{sec:nonexistence}

We prove the nonexistence part of Theorem~\ref{thm:main} by
computing the first variation of the energy under a horizontal
stretch that preserves the impulse. We do not assume that the
traveling patch maximizes the energy.

The weak traveling-wave equation \eqref{nonexist:eq:weak-travel}
implies that $\psi-cx_2$ vanishes on the free boundary
(Lemma~\ref{nonexist:lem:boundary}). In physical space, this
forces the first variation to vanish
(Lemma~\ref{nonexist:lem:stationarity}). In Fourier space, the
same variation is strictly positive for $1\le\alpha<2$
(Lemma~\ref{nonexist:lem:fourier}).

Recall from \eqref{eq:graph-class} that, after a horizontal
translation, the upper patch is
\[
 \Omega=\{x=(x_1,x_2): |x_1|<a,\ 0<x_2<f(x_1)\}.
\]
Here $f\in C([-a,a])\cap BV((-a,a))$, $f>0$ on $(-a,a)$,
and $f(\pm a)=0$. We assume neither symmetry nor monotonicity.
Let $\Omega^-$ be the reflection of $\Omega$ across the $x_1$-axis.
Set $\theta=\mathbf1_\Omega-\mathbf1_{\Omega^-}$ and
denote the corresponding stream function and velocity
by $\psi$ and $u$, respectively.

For $0<\alpha<2$, let $K_\alpha(x)=c_\alpha|x|^{-\alpha}$
be the Riesz kernel in \eqref{eq:BS}, so that
$\Lambda^{\alpha-2}v=K_\alpha*v$.
For a bounded, compactly supported real function $v$ on
$\mathbb R^2$, the Hamiltonian is given by
\begin{equation}\label{nonexist:eq:hamiltonian}
 E_\alpha(v)
 =\frac12\int_{\mathbb R^2}v\Lambda^{\alpha-2}v\,\dd x
 =\frac12\int_{\mathbb R^2}
 |\xi|^{\alpha-2}|\widehat v(\xi)|^2\,\dd\xi .
\end{equation}
The Fourier representation is justified in
Lemma~\ref{nonexist:lem:potential} below.

As in Section~\ref{sec:direct-graph}, we denote by
$\mathcal G_\alpha$ and $E_{\mathrm{hp},\alpha}$ the
half-plane potential and energy associated with the Green kernel
\eqref{eq_G}, now for $0<\alpha<2$.
Let $\omega\in L^\infty(\mathbb R^2_+)$ have bounded support
and let $\widetilde\omega$ be its odd extension.
By reflection, for $x\in\mathbb R^2_+$,
\[
 (K_\alpha*\widetilde\omega)(x)
 =\int_{\mathbb R^2_+}
 [K_\alpha(x-y)-K_\alpha(x-y^*)]\omega(y)\,\dd y
 =\mathcal G_\alpha[\omega](x).
\]
Since both $\widetilde\omega$ and its potential are odd
in $x_2$, \eqref{nonexist:eq:hamiltonian} gives
\begin{equation}\label{nonexist:eq:reflection}
 E_\alpha(\widetilde\omega)
 =\int_{\mathbb R^2_+}\omega\,
   \mathcal G_\alpha[\omega]\,\dd x
 =2E_{\mathrm{hp},\alpha}(\omega).
\end{equation}

For a graph patch, the impulse of the pair is
\[
 \int_{\mathbb R^2}x_2\theta(x)\,\dd x
 =2P(\mathbf1_\Omega)
 =2\int_{-a}^a\int_0^{f(x_1)}x_2\,\dd x_2\,\dd x_1
 =\int_{-a}^a f(x_1)^2\,\dd x_1.
\]
Scaling the width by $\lambda>0$ and the height by $\mu>0$
therefore multiplies the impulse by $\lambda\mu^2$. Taking
$\lambda=e^\tau$ gives $\mu=e^{-\tau/2}$ for fixed impulse.
Let $\bar f$ be the zero extension of $f$. For $\tau\in\mathbb R$,
define
\begin{equation}\label{nonexist:eq:anisotropic-intro}
 A_\tau=\operatorname{diag}(e^\tau,e^{-\tau/2}),\qquad
 \theta_\tau=\theta\circ A_\tau^{-1},\qquad
 \bar f_\tau(x_1)=e^{-\tau/2}\bar f(e^{-\tau}x_1).
\end{equation}
For $\tau>0$ the patch becomes wider and lower. Its area grows
by a factor of $\det A_\tau=e^{\tau/2}$, which cancels the
vertical scaling in the impulse. Indeed, setting $x=A_\tau y$ gives
\[
 \int_{\mathbb R^2}x_2\theta_\tau(x)\,\dd x
 =e^{-\tau/2}\det A_\tau
   \int_{\mathbb R^2}y_2\theta(y)\,\dd y
 =\int_{\mathbb R^2}y_2\theta(y)\,\dd y.
\]

\subsection{Graph geometry and the boundary value of the potential}

For $0<\alpha<2$, we need two facts about the flow. Local
integrability of $u$ makes the weak equation meaningful, while
continuity of $\psi$ allows us to evaluate it on the graph.
To obtain the first property even when $\alpha\ge1$, we start
by showing that the patch has finite perimeter.
The total variation of the continuous profile $f$ on $(-a,a)$ is
\[
 \operatorname{Var}_{(-a,a)}f
 :=\sup_{\substack{n\ge1\\-a<x_0<\cdots<x_n<a}}
 \sum_{j=1}^{n}|f(x_j)-f(x_{j-1})|.
\]
The assumption $f\in BV((-a,a))$ means that this quantity is finite.
For a function of bounded variation, $Dv$ denotes its distributional
gradient, a finite vector-valued Radon measure, and $|Dv|$ its total
variation. The perimeter of a measurable set $\Omega$ is
$\operatorname{Per}(\Omega)=|D\mathbf 1_\Omega|(\mathbb R^2)$ when this quantity is finite.

\begin{lem}\label{nonexist:lem:extension}
The zero extension $\bar f$ of the graph profile satisfies
\begin{equation}\label{nonexist:eq:zero-extension-derivative}
 \bar f\in C_c(\mathbb R)\cap BV(\mathbb R),\qquad
 D\bar f\big|_{(-a,a)}=Df,\qquad |D\bar f|(\mathbb R\setminus(-a,a))=0.
\end{equation}
Moreover,
\begin{equation}\label{nonexist:eq:perimeter}
 \operatorname{Per}(\Omega)\le 4a+|Df|((-a,a)),
 \qquad |D\theta|(\mathbb R^2)\le 2\operatorname{Per}(\Omega).
\end{equation}
In particular, $\theta\in BV(\mathbb R^2)\cap L^\infty(\mathbb R^2)$ is
compactly supported.
\end{lem}

\begin{proof}
Since $f(\pm a)=0$, continuity at the endpoints gives
$\operatorname{Var}_{\mathbb R}\bar f=\operatorname{Var}_{(-a,a)}f$.
The derivative agrees with $Df$ on $(-a,a)$, vanishes on the open
intervals outside $[-a,a]$, and has no endpoint atoms by continuity.

For a smooth profile, integrating first in $x_2$ and using
the Leibniz rule gives a boundary term involving $f'(x_1)\,\dd x_1$.
For our continuous $BV$ profile, the measure $Df$ plays this role.
More precisely, for $\Phi=(\Phi_1,\Phi_2)\in C_c^1(\mathbb R^2;\mathbb R^2)$,
we claim that
\begin{equation}\label{nonexist:eq:graph-divergence}
 \begin{split}
 \int_{\Omega}\operatorname{div}\Phi\,\dd x
 =-\int_{(-a,a)}\Phi_1(x_1,f(x_1))\,\dd(Df)(x_1) +\int_{-a}^a
 \bigl[\Phi_2(x_1,f(x_1))-\Phi_2(x_1,0)\bigr]\,\dd x_1.
 \end{split}
\end{equation}
For the horizontal term, let $\bar f_j$ be smooth mollifications of
$\bar f$ with a common compact support. Then $\bar f_j\to\bar f$
uniformly, $\int|\bar f_j'|\le |D\bar f|(\mathbb R)$, and
$\bar f_j'\,\dd x_1\rightharpoonup^*D\bar f$ as finite measures.
Integrating the derivative of the compactly supported function
$x_1\mapsto\int_0^{\bar f_j(x_1)}
\Phi_1(x_1,x_2)\,\dd x_2$ gives
\[
 \int_{\mathbb R}\int_0^{\bar f_j(x_1)}
 \partial_{x_1}\Phi_1(x_1,x_2)\,\dd x_2\,\dd x_1
 =-\int_{\mathbb R}
 \Phi_1(x_1,\bar f_j(x_1))\bar f_j'(x_1)\,\dd x_1.
\]
For the left-hand side, we have
\[
 \left|\int_{\mathbb R}
 \int_{\bar f(x_1)}^{\bar f_j(x_1)}
 \partial_{x_1}\Phi_1(x_1,x_2)\,\dd x_2\,\dd x_1\right|
 \le \|\partial_{x_1}\Phi_1\|_\infty
 \|\bar f_j-\bar f\|_1\to0.
\]
For the right-hand side, we have
\[
 \left|\int_{\mathbb R}
 \bigl[\Phi_1(x_1,\bar f_j(x_1))
 -\Phi_1(x_1,\bar f(x_1))\bigr]
 \bar f_j'(x_1)\,\dd x_1\right|
 \le \|\partial_{x_2}\Phi_1\|_\infty
 \|\bar f_j-\bar f\|_\infty |D\bar f|(\mathbb R).
\]
The fixed trace $x_1\mapsto\Phi_1(x_1,\bar f(x_1))$
is continuous with compact support, so we can pass to
the weak-* limit of $\bar f_j'\,\dd x_1$.
Equation~\eqref{nonexist:eq:zero-extension-derivative} then gives the
first term of~\eqref{nonexist:eq:graph-divergence}. The vertical term
follows from the fundamental theorem of calculus.
For $\|\Phi\|_\infty\le1$, it follows that
\[
 \left|\int_\Omega\operatorname{div}\Phi\,\dd x\right|
 \le |Df|((-a,a))+2\int_{-a}^a\dd x_1
 =|Df|((-a,a))+4a.
\]
Taking the supremum over such $\Phi$ yields the perimeter bound.
Moreover, by reflection,
\[
 |D\theta|(\mathbb R^2)
 \le \operatorname{Per}(\Omega)+\operatorname{Per}(\Omega^-)
 =2\operatorname{Per}(\Omega).
\]
\end{proof}

Continuity of the Riesz potential gives a boundary value on the
graph. Its Fourier representation will also be used to compute the
energy variation.

\begin{lem}\label{nonexist:lem:potential}
Let $0<\alpha<2$ and let $v$ be a bounded, compactly supported real
function on $\mathbb R^2$. The convolution $K_\alpha*v$ converges
absolutely at every point and defines a bounded, uniformly continuous
function. In tempered distributions,
\begin{equation}\label{nonexist:eq:potential-fourier}
 \widehat{K_\alpha*v}(\xi)=|\xi|^{\alpha-2}\widehat v(\xi).
\end{equation}
The two expressions for $E_\alpha(v)$ in~\eqref{nonexist:eq:hamiltonian}
agree and are finite. Their common value is strictly positive if $v\ne0$
in $L^2$. If $v$ is odd in $x_2$, its potential is odd
in $x_2$ and vanishes on $\{x_2=0\}$.
\end{lem}

\begin{proof}
For a measurable set $S\subset\mathbb R^2$ of finite measure and $\rho>0$,
\begin{equation}\label{nonexist:eq:kernel-set-bound}
 \begin{split}
 \sup_x\int_S|x-y|^{-\alpha}\,\mathrm{d} y
 &\le\frac{2\pi}{2-\alpha}\rho^{2-\alpha}+|S|\rho^{-\alpha}\\
 &\le C_\alpha|S|^{1-\alpha/2}
       \quad\text{if }\rho=|S|^{1/2}>0.
 \end{split}
\end{equation}
The null-set case is immediate. Taking $S=\supp v$ proves
absolute convergence and boundedness of the potential.

For continuity, observe that the truncated kernel
$(\max\{|x-y|,\rho\})^{-\alpha}$ is globally Lipschitz
in $x$ with constant $\alpha\rho^{-\alpha-1}$, and
\[
 \begin{aligned}
 &\int_{\mathbb R^2}
 \left||x-y|^{-\alpha}
 -(\max\{|x-y|,\rho\})^{-\alpha}\right|\,\dd y\\
 &\quad\le \int_{B_\rho(x)}|x-y|^{-\alpha}\,\dd y
 =2\pi\int_0^\rho r^{1-\alpha}\,\dd r
 =\frac{2\pi}{2-\alpha}\rho^{2-\alpha}.
 \end{aligned}
\]
Consequently, 
\begin{equation}\label{nonexist:eq:potential-continuity}
 \begin{split}
 |(K_\alpha*v)(x)-(K_\alpha*v)(x')|
 \le C_\alpha\|v\|_\infty\rho^{2-\alpha}
      +C_\alpha\|v\|_1\rho^{-\alpha-1}|x-x'|.
 \end{split}
\end{equation}
Choosing $\rho$ first and then $|x-x'|$ proves uniform continuity.
Oddness follows by reflection in the absolutely convergent integral.

Set $s=(2-\alpha)/2>0$ and let
$H_t(x)=(4\pi t)^{-1}\exp(-|x|^2/(4t))$ be the two-dimensional
heat kernel. The substitution $r=|x|^2/(4t)$ gives, for $x\ne0$,
\begin{equation}\label{nonexist:eq:heat-kernel-representation}
 \frac1{\Gamma(s)}\int_0^\infty t^{s-1}H_t(x)\,\mathrm{d} t
 =\frac{\Gamma(1-s)}{4^s\pi\Gamma(s)}|x|^{2s-2}
 =K_\alpha(x).
\end{equation}
For $0<\varepsilon<T<\infty$, set
\[
 K_{\varepsilon,T}(x)
 :=\frac1{\Gamma(s)}\int_\varepsilon^T
 t^{s-1}H_t(x)\,\dd t.
\]
Then
\[
 \widehat{K_{\varepsilon,T}*v}(\xi)
 =m_{\varepsilon,T}(\xi)\widehat v(\xi),
\]
where, for $\xi\ne0$,
\[
 m_{\varepsilon,T}(\xi)
 :=\frac1{\Gamma(s)}\int_\varepsilon^T
 t^{s-1}e^{-t|\xi|^2}\,\dd t
 \uparrow |\xi|^{-2s}
\]
as $\varepsilon\downarrow0$ and $T\uparrow\infty$.
Since
\[
 K_{\varepsilon,T}*v\longrightarrow K_\alpha*v
 \quad\text{pointwise},\qquad
 |K_{\varepsilon,T}*v|
 \le K_\alpha*|v|\in L^\infty(\mathbb R^2),
\]
we obtain
\[
 K_{\varepsilon,T}*v\longrightarrow K_\alpha*v
 \quad\text{in }\mathcal S'(\mathbb R^2).
\]
On the Fourier side,
\[
 |m_{\varepsilon,T}(\xi)\widehat v(\xi)|
 \le \frac{\|v\|_1}{2\pi}|\xi|^{-2s}.
\]
Since $0<2s<2$, dominated convergence against Schwartz
test functions gives
\[
 m_{\varepsilon,T}\widehat v
 \longrightarrow |\xi|^{-2s}\widehat v
 \quad\text{in }\mathcal S'(\mathbb R^2).
\]
This proves~\eqref{nonexist:eq:potential-fourier}.

By Plancherel's theorem,
\[
 \int_{\mathbb R^2}v(K_{\varepsilon,T}*v)\,\dd x
 =\int_{\mathbb R^2}
 m_{\varepsilon,T}(\xi)|\widehat v(\xi)|^2\,\dd\xi.
\]
Since
\[
 |v(K_{\varepsilon,T}*v)|
 \le |v|(K_\alpha*|v|)\in L^1(\mathbb R^2),
\]
dominated convergence on the left and monotone convergence
on the right yield
\[
 \int_{\mathbb R^2}v(K_\alpha*v)\,\dd x
 =\int_{\mathbb R^2}
 |\xi|^{\alpha-2}|\widehat v(\xi)|^2\,\dd\xi<\infty.
\]
This proves~\eqref{nonexist:eq:hamiltonian}.
The strict positivity for $v\ne0$ follows from Plancherel's
theorem.
\end{proof}

For $\alpha\ge1$, the velocity kernel has magnitude
$\alpha c_\alpha|x|^{-1-\alpha}$, which is not locally integrable
at the origin. In contrast, $K_\alpha$ is locally integrable
for every $\alpha<2$ in our range. Since
Lemma~\ref{nonexist:lem:extension} gives $|D\theta|(\mathbb R^2)<\infty$,
we can put the derivative on the density and integrate $K_\alpha$
against a finite measure.

\begin{lem}\label{nonexist:lem:bv-potential}
Let $0<\alpha<2$ and let $v\in BV(\mathbb R^2)\cap L^\infty(\mathbb R^2)$
be compactly supported. For $\psi=K_\alpha*v$ we have
\begin{equation}\label{nonexist:eq:bv-gradient}
 \psi\in C(\mathbb R^2)\cap W^{1,1}_\mathrm{loc}(\mathbb R^2),\qquad
 \nabla\psi=K_\alpha*Dv
 \quad\text{in distributions and almost everywhere}.
\end{equation}
The convolution on the right converges absolutely almost everywhere.
For every bounded measurable set $B\subset\mathbb R^2$,
\begin{equation}\label{nonexist:eq:bv-gradient-bound}
 \|\nabla\psi\|_{L^1(B)}
 \le C_\alpha |B|^{1-\alpha/2}|Dv|(\mathbb R^2).
\end{equation}
\end{lem}

\begin{proof}
Tonelli's theorem and~\eqref{nonexist:eq:kernel-set-bound} give
\[
 \int_B\int_{\mathbb R^2}K_\alpha(x-y)\,\mathrm{d}|Dv|(y)\,\mathrm{d} x
 \le C_\alpha |B|^{1-\alpha/2}|Dv|(\mathbb R^2).
\]
Thus $K_\alpha*Dv$ converges absolutely almost everywhere and lies in
$L^1_\mathrm{loc}$. For $\eta\in C_c^\infty(\mathbb R^2)$, the local integrability
and evenness of $K_\alpha$ give
\[
 (K_\alpha*\eta)(y)
 =\int_{\mathbb R^2}K_\alpha(x-y)\eta(x)\,\dd x,
 \qquad
 \partial_j(K_\alpha*\eta)=K_\alpha*\partial_j\eta.
\]
Consequently, for $j=1,2$,
\begin{equation}\label{nonexist:eq:gradient-test}
 \begin{aligned}
 \int_{\mathbb R^2}\psi\,\partial_j\eta\,\dd x
 &=\int_{\mathbb R^2}
 v(y)\partial_j(K_\alpha*\eta)(y)\,\dd y\\
 &=-\int_{\mathbb R^2}
 (K_\alpha*\eta)(y)\,\dd(D_jv)(y) =-\int_{\mathbb R^2}
 (K_\alpha*D_jv)(x)\eta(x)\,\dd x.
 \end{aligned}
\end{equation}
The first and last equalities follow from Fubini's theorem
and the evenness of $K_\alpha$.
For the second, we apply the definition of $D_jv$ to
$\chi(K_\alpha*\eta)$, where
$\chi\in C_c^\infty(\mathbb R^2)$ satisfies
$\chi\equiv1$ near $\supp v\supset\supp D_jv$.
Thus $\nabla\psi=K_\alpha*Dv$ in distributions.
Together with the continuity of $\psi$ from
Lemma~\ref{nonexist:lem:potential}, this proves
\eqref{nonexist:eq:bv-gradient}.
\end{proof}

Applying these lemmas to the graph patch gives
\begin{equation}\label{nonexist:eq:patch-regularity}
 \begin{gathered}
 \psi\in C(\mathbb R^2)\cap W^{1,1}_\mathrm{loc}(\mathbb R^2),\qquad
 u\in L^1_\mathrm{loc}(\mathbb R^2),\qquad \psi(x_1,0)=0,\\
 E_\alpha(\theta)>0,\qquad \|\theta\|_2^2=2|\Omega|>0.
 \end{gathered}
\end{equation}
Since $\theta$ is bounded, the local integrability of $u$ makes
\eqref{nonexist:eq:weak-travel} well defined.

Testing the weak equation near the upper graph now gives the
boundary value of the relative stream function needed in the energy
variation.

\begin{lem}\label{nonexist:lem:boundary}
Let $0<\alpha<2$. If $c\in\mathbb R$ satisfies
\eqref{nonexist:eq:weak-travel}, then
\begin{equation}\label{nonexist:eq:zero-boundary}
 \psi(x_1,f(x_1))=cf(x_1)\qquad(-a<x_1<a).
\end{equation}
\end{lem}

\begin{proof}
Set $\Psi=\psi-cx_2$. By~\eqref{nonexist:eq:patch-regularity},
\[
 \Psi\in C(\mathbb R^2)\cap W^{1,1}_{\rm loc}(\mathbb R^2).
\]
By the Sobolev slicing theorem and continuity,
\[
 \begin{aligned}
 &\Psi(x_1,\cdot)\in AC_{\rm loc}(\mathbb R)
 &&\text{for a.e. }x_1\in\mathbb R,\\
 &\Psi(\cdot,x_2)\in AC_{\rm loc}(\mathbb R)
 &&\text{for a.e. }x_2\in\mathbb R.
 \end{aligned}
\]
Restricting~\eqref{nonexist:eq:weak-travel}
to tests in the upper half-plane gives
\begin{equation}\label{nonexist:eq:upper-weak}
 \int_{\Omega}
 (\partial_{x_2}\Psi\,\partial_{x_1}\eta
 -\partial_{x_1}\Psi\,\partial_{x_2}\eta)\,\dd x=0
 \qquad(\eta\in C_c^\infty(\mathbb R^2_+)).
\end{equation}
Fix a nonzero $\zeta\in C_c^\infty((-a,a))$ and choose
\[
 0<r<\min_{\supp\zeta}f.
\]
Let $\chi\in C_c^\infty((0,\infty))$ satisfy
\[
 \chi=1\quad\text{on a neighborhood of }[r,\|f\|_\infty].
\]
Taking $\eta(x_1,x_2)=\zeta(x_1)\chi(x_2)$ in
\eqref{nonexist:eq:upper-weak}, we obtain
\[
 \begin{aligned}
 0={}&\int_{-a}^a\zeta'(x_1)
 \int_0^{f(x_1)}
 \partial_{x_2}\Psi(x_1,x_2)\chi(x_2)
 \,\dd x_2\,\dd x_1 -\int_{-a}^a\zeta(x_1)
 \int_0^{f(x_1)}
 \partial_{x_1}\Psi(x_1,x_2)\chi'(x_2)
 \,\dd x_2\,\dd x_1.
 \end{aligned}
\]
Since $f(x_1)>r$ on $\supp\zeta$, integration by parts
in $x_2$ gives, for a.e. $x_1\in\supp\zeta$,
\[
 \begin{aligned}
 &\int_0^{f(x_1)}
 \partial_{x_2}\Psi(x_1,x_2)\chi(x_2)\,\dd x_2 =\Psi(x_1,f(x_1))
 -\int_0^r\Psi(x_1,x_2)\chi'(x_2)\,\dd x_2.
 \end{aligned}
\]
Consequently, by Fubini's theorem,
\[
 \begin{aligned}
 0={}&\int_{-a}^a\zeta'(x_1)
 \Psi(x_1,f(x_1))\,\dd x_1 -\int_0^r\chi'(x_2)
 \int_{\mathbb R}
 \partial_{x_1}\bigl(\zeta(x_1)\Psi(x_1,x_2)\bigr)
 \,\dd x_1\,\dd x_2\\
 ={}&\int_{-a}^a\zeta'(x_1)
 \Psi(x_1,f(x_1))\,\dd x_1,
 \end{aligned}
\]
where the last equality follows from
$\zeta\Psi(\cdot,x_2)\in W^{1,1}_c(\mathbb R)$
for a.e. $x_2\in(0,r)$.
Since $\zeta$ was arbitrary, the distributional derivative of
$x_1\mapsto\Psi(x_1,f(x_1))$ vanishes on $(-a,a)$.
Hence this trace is constant on $(-a,a)$ by continuity.
Moreover,
\[
 \Psi(x_1,f(x_1))
 =\lim_{t\to a^-}\Psi(t,f(t))
 =\Psi(a,0)=0,
\]
where we used $f(a)=0$ and the oddness of $\psi$.
This proves~\eqref{nonexist:eq:zero-boundary}.
\end{proof}

\subsection{Vanishing of the first variation in physical space}

The stretch \eqref{nonexist:eq:anisotropic-intro} changes
the density only in a thin layer near the free arcs.
Since it preserves the impulse, we may replace $\psi$ by
the relative stream function $\psi-cx_2$ in the linear term
of the energy expansion. By \eqref{nonexist:eq:zero-boundary}
and oddness, this function vanishes on both free arcs.

\begin{lem}\label{nonexist:lem:stationarity}
Suppose $0<\alpha<2$ and the graph patch satisfies
\eqref{nonexist:eq:weak-travel} with speed $c$. For the deformation
\eqref{nonexist:eq:anisotropic-intro},
\begin{equation}\label{nonexist:eq:vanishing-derivative}
 \lim_{\tau\to0}
 \frac{E_\alpha(\theta_\tau)-E_\alpha(\theta)}{\tau}=0.
\end{equation}
\end{lem}

\begin{proof}
Set $\Psi=\psi-cx_2$, $\delta_\tau=\theta_\tau-\theta$
and $S_\tau=\{\delta_\tau\ne0\}$.
Since the stretch preserves the impulse,
$\int_{\mathbb R^2}x_2\delta_\tau\,\dd x=0$.
Expanding the quadratic energy gives
\begin{equation}\label{nonexist:eq:energy-expansion}
 \begin{aligned}
 E_\alpha(\theta_\tau)-E_\alpha(\theta)
 ={}&\int_{\mathbb R^2}\Psi\delta_\tau\,\dd x +\frac12\int_{\mathbb R^2}
 \delta_\tau(K_\alpha*\delta_\tau)\,\dd x.
 \end{aligned}
\end{equation}
To show that both terms are $o(|\tau|)$, it suffices
by \eqref{nonexist:eq:kernel-set-bound} to prove
\[
 |S_\tau|=O(|\tau|),\qquad
 \sup_{S_\tau}|\Psi|=o(1).
\]
We first prove the one-dimensional $BV$ dilation estimate
\[
 \int_{\mathbb R}|\bar f(e^{-\tau}x_1)-\bar f(x_1)|\,\dd x_1
 \le |e^\tau-1|\int_{\mathbb R}|y|\,\dd|D\bar f|(y).
\]
Indeed, for $g\in C_c^\infty(\mathbb R)$, setting
$I_\tau=[\min\{0,\tau\},\max\{0,\tau\}]$, we have
\[
 \begin{aligned}
 \int_{\mathbb R}|g(e^{-\tau}x_1)-g(x_1)|\,\dd x_1
 &\le\int_{I_\tau}\int_{\mathbb R}
 e^{-s}|x_1||g'(e^{-s}x_1)|\,\dd x_1\,\dd s\\
 &=\int_{I_\tau}e^s\,\dd s
 \int_{\mathbb R}|y||g'(y)|\,\dd y =|e^\tau-1|
 \int_{\mathbb R}|y||g'(y)|\,\dd y.
 \end{aligned}
\]
For a standard mollification
$g_\varepsilon=\rho_\varepsilon*\bar f$, with
$\supp\rho_\varepsilon\subset[-\varepsilon,\varepsilon]$,
\[
 \begin{aligned}
 \int_{\mathbb R}|y||g_\varepsilon'(y)|\,\dd y
 &\le\int_{\mathbb R}\int_{\mathbb R}
 |y|\rho_\varepsilon(y-t)\,\dd y\,\dd|D\bar f|(t) \le\int_{\mathbb R}(|t|+\varepsilon)\,\dd|D\bar f|(t).
 \end{aligned}
\]
Since $g_\varepsilon\to\bar f$ in $L^1(\mathbb R)$ and
\[
 \|g_\varepsilon(e^{-\tau}\cdot)
 -\bar f(e^{-\tau}\cdot)\|_1
 =e^\tau\|g_\varepsilon-\bar f\|_1,
\]
letting $\varepsilon\downarrow0$ gives the dilation estimate.
Consequently,
\[
 \begin{aligned}
 \|\bar f_\tau-\bar f\|_1
 &\le e^{-\tau/2}
 \|\bar f(e^{-\tau}\cdot)-\bar f\|_1
 +|e^{-\tau/2}-1|\|\bar f\|_1\\
 &\le e^{-\tau/2}|e^\tau-1|
 \int_{\mathbb R}|y|\,\dd|D\bar f|(y)
 +|e^{-\tau/2}-1|\|\bar f\|_1 =O(|\tau|).
 \end{aligned}
\]
Uniform continuity of $\bar f$ also gives
$\|\bar f_\tau-\bar f\|_\infty\to0$, and the supports lie in
a common bounded interval for small $|\tau|$. 
Since the patches are reflected across the
axis,
\begin{equation}\label{nonexist:eq:strip-measure}
 |S_\tau|=\|\delta_\tau\|_1
 =2\|\bar f_\tau-\bar f\|_1=O(|\tau|).
\end{equation}
Let $\omega_\Psi$ denote the modulus of continuity of
$\Psi$ on a fixed compact rectangle containing the original
and deformed patches for small $|\tau|$.
For every $x=(x_1,x_2)\in S_\tau$,
\[
 \bigl||x_2|-\bar f(x_1)\bigr|
 \le\|\bar f_\tau-\bar f\|_\infty.
\]
Since $\Psi(x_1,\pm\bar f(x_1))=0$ by
\eqref{nonexist:eq:zero-boundary} and oddness, we obtain
\[
 \sup_{S_\tau}|\Psi|
 \le\omega_\Psi\bigl(\|\bar f_\tau-\bar f\|_\infty\bigr)
 \longrightarrow0.
\]

We now return to \eqref{nonexist:eq:energy-expansion}. By~\eqref{nonexist:eq:strip-measure},
\[
 \left|\int_{\mathbb R^2}\Psi\delta_\tau\,\dd x\right|
 \le |S_\tau|\sup_{S_\tau}|\Psi|
 =o(|\tau|).
\]
Moreover, since $|\delta_\tau|=\mathbf1_{S_\tau}$,
\eqref{nonexist:eq:kernel-set-bound} yields
\begin{equation}\label{nonexist:eq:quadratic-remainder}
 \begin{aligned}
 \left|\frac12\int_{\mathbb R^2}
 \delta_\tau(K_\alpha*\delta_\tau)\,\dd x\right|
 &\le \frac12\int_{S_\tau}\int_{S_\tau}
 K_\alpha(x-y)\,\dd y\,\dd x\\
 &\le C_\alpha|S_\tau|^{2-\alpha/2} =O(|\tau|^{2-\alpha/2})
 =o(|\tau|),
 \end{aligned}
\end{equation}
where we used $\alpha<2$.
Dividing~\eqref{nonexist:eq:energy-expansion}
by $\tau$ proves~\eqref{nonexist:eq:vanishing-derivative}.
\end{proof}

\subsection{Strict positivity of the first variation in Fourier space}

A change of variables in the Fourier representation gives a second
formula for the same derivative and determines its sign at and above
the critical exponent.

\begin{lem}\label{nonexist:lem:fourier}
Let $0<\alpha<2$ and let $\theta$ be a bounded, compactly supported
real function that is nonzero in $L^2$. For
$\theta_\tau=\theta\circ A_\tau^{-1}$,
\begin{equation}\label{nonexist:eq:positive-fourier}
 \left.\frac{\,\mathrm{d}}{\,\mathrm{d}\tau}E_\alpha(\theta_\tau)\right|_{\tau=0}
 =\frac14\int_{\mathbb R^2}|\xi|^{\alpha-2}|\widehat\theta(\xi)|^2
  \left(\alpha-1+3(2-\alpha)\frac{\xi_1^2}{|\xi|^2}\right)\,\mathrm{d}\xi.
\end{equation}
The derivative is strictly positive for $1\le\alpha<2$.
For $1<\alpha<2$, it is at least
$(\alpha-1)E_\alpha(\theta)/2$.
\end{lem}

\begin{proof}
Since $\det A_\tau=e^{\tau/2}$, changing variables in the Fourier transform gives
$\widehat{\theta_\tau}(\xi)=e^{\tau/2}\widehat\theta(A_\tau^T\xi)$.
Substituting $\eta=A_\tau^T\xi$ in~\eqref{nonexist:eq:hamiltonian} gives
\begin{equation}\label{nonexist:eq:deformed-energy}
 \begin{split}
 E_\alpha(\theta_\tau)
 &=\frac{e^{\tau/2}}{2}\int_{\mathbb R^2}
          |A_\tau^{-T}\eta|^{\alpha-2}|\widehat\theta(\eta)|^2\,\mathrm{d}\eta\\
 &=\frac12e^{(\alpha-1)\tau/2}\int_{\mathbb R^2}
       (e^{-3\tau}\eta_1^2+\eta_2^2)^{(\alpha-2)/2}
       |\widehat\theta(\eta)|^2\,\mathrm{d}\eta.
 \end{split}
\end{equation}
The second equality uses $|A_\tau^{-T}\eta|=e^{\tau/2}
\sqrt{e^{-3\tau}\eta_1^2+\eta_2^2}$.

For $\eta\ne0$, set
\[
 m_\tau(\eta)=\frac12e^{(\alpha-1)\tau/2}
              (e^{-3\tau}\eta_1^2+\eta_2^2)^{(\alpha-2)/2}.
\]
Differentiation gives
\begin{equation}\label{nonexist:eq:multiplier-derivative}
 \partial_\tau m_\tau(\eta)
 =\frac{m_\tau(\eta)}2
  \left(\alpha-1+3(2-\alpha)
                \frac{e^{-3\tau}\eta_1^2}{e^{-3\tau}\eta_1^2+\eta_2^2}\right).
\end{equation}
For $|\tau|\le\tau_0$,
\[
 e^{-3\tau_0}|\eta|^2
 \le e^{-3\tau}\eta_1^2+\eta_2^2
 \le e^{3\tau_0}|\eta|^2.
\]
Hence, for $0<|\tau|\le\tau_0$,
\[
 \left|\frac{m_\tau(\eta)-m_0(\eta)}{\tau}\right|
 \le\sup_{|s|\le\tau_0}|\partial_s m_s(\eta)|
 \le C_{\alpha,\tau_0}|\eta|^{\alpha-2}.
\]
Since
\[
 |\eta|^{\alpha-2}|\widehat\theta(\eta)|^2
 \in L^1(\mathbb R^2)
\]
by Lemma~\ref{nonexist:lem:potential}, dominated convergence
in~\eqref{nonexist:eq:deformed-energy} yields
\eqref{nonexist:eq:positive-fourier}.

For $1<\alpha<2$, the parentheses in~\eqref{nonexist:eq:positive-fourier}
are bounded below by $\alpha-1$, so
\begin{equation}\label{nonexist:eq:supercritical-positive}
 \left.\frac{\,\mathrm{d}}{\,\mathrm{d}\tau}E_\alpha(\theta_\tau)\right|_{\tau=0}
 \ge\frac{\alpha-1}{4}\int_{\mathbb R^2}
             |\xi|^{\alpha-2}|\widehat\theta(\xi)|^2\,\mathrm{d}\xi
 =\frac{\alpha-1}{2}E_\alpha(\theta)>0.
\end{equation}
At $\alpha=1$, the identity becomes
\begin{equation}\label{nonexist:eq:sqg-positive}
 \left.\frac{\,\mathrm{d}}{\,\mathrm{d}\tau}E_1(\theta_\tau)\right|_{\tau=0}
 =\frac34\int_{\mathbb R^2}\frac{\xi_1^2}{|\xi|^3}
                         |\widehat\theta(\xi)|^2\,\mathrm{d}\xi.
\end{equation}
The weight is positive except on the null set $\{\xi_1=0\}$. If the integral
vanished, then $\widehat\theta=0$ almost everywhere, and Plancherel's
theorem would give $\theta=0$, a contradiction.
\end{proof}

\begin{proof}[Proof of the nonexistence part of Theorem~\ref{thm:main}]
Let $1\le\alpha<2$ and suppose that a pair in the graph
class \eqref{eq:graph-class} satisfies
\eqref{nonexist:eq:weak-travel} for some $c\in\mathbb R$.
By Lemma~\ref{nonexist:lem:stationarity}, the first variation
of the energy vanishes at $\tau=0$. Since $\theta\ne0$,
this contradicts Lemma~\ref{nonexist:lem:fourier}.
\end{proof}

\begin{rmk}
For $0<\alpha<1$, the multiplier in
\eqref{nonexist:eq:positive-fourier} changes sign.
At a maximizer, the negative contribution from $\alpha-1$
must balance the positive contribution from the horizontal
frequency. We use this balance in
Section~\ref{sec:parameter-limits} to quantify the horizontal
spreading of the maximizing patches as $\alpha\uparrow1$.
\end{rmk}

\section{Contour equations and interior real analyticity}
\label{sec:smooth}

Fix \(0<\alpha<1\) and let \(\mathbf1_\Omega\) be any
centered maximizer in Theorem~\ref{thm:main}, with profile
\(f\) as in \eqref{eq:graph-class}. Write \(W=W_\alpha\)
and set
\[
 \theta=\mathbf1_\Omega-\mathbf1_{\Omega^-},\qquad
 K_\alpha(x)=c_\alpha|x|^{-\alpha},\qquad
 \psi=K_\alpha*\theta,\qquad u=\nabla^\perp\psi.
\]
By \eqref{eq:direct-implicit}, the free arc satisfies
\begin{equation}\label{eq:CDE-gSQG}
 \psi(s,f(s))=Wf(s)\qquad (|s|<a).
\end{equation}
This is the gSQG analogue of the free boundary condition
used by Huang and Tong~\cite[Section~2.2]{HuangTong}
in their fixed-point construction for the Euler equations.

Since \(u_1=\partial_{x_2}\psi\), the above identity and
Lemma~\ref{lem:direct-vertical} give
\begin{equation}\label{reg:nondegenerate}
 u_1(s,f(s))-W
 =f(s)\left.\partial_{x_2}\!\left(
 \frac{\psi(s,x_2)}{x_2}\right)\right|_{x_2=f(s)}
 <0 \qquad (|s|<a).
\end{equation}
Consequently, \(W-u_1(s,f(s))\) is bounded away from zero
on every compact subinterval of \((-a,a)\).

\subsection{The traveling-wave contour equation}
\label{sec:contour}

Differentiating the free boundary condition along the arc
and expressing the velocity as a boundary integral, we
obtain the following contour equation.

\begin{prop}\label{prop:contour}
Let $0<\alpha<1$ and let $f$ be the centered profile of
any maximizer in Theorem~\ref{thm:main}. Then $f$ satisfies
the contour equation
\begin{equation}\label{reg:contour}
 \begin{aligned}
 Wf'(s)=c_\alpha\int_{-a}^a\biggl[
 &\frac{f'(r)-f'(s)}
 {((s-r)^2+(f(s)-f(r))^2)^{\alpha/2}}
 -\frac{f'(r)+f'(s)}
 {((s-r)^2+(f(s)+f(r))^2)^{\alpha/2}}\\
 &+\frac{2f'(s)}{((s-r)^2+f(s)^2)^{\alpha/2}}
 \biggr]\,\dd r
 \end{aligned}
\end{equation}
for $|s|<a$, where $W=W_\alpha$.
In particular, the translating free arc
\[
 Z(t,s)=(s+Wt,f(s)),\qquad |s|<a,
\]
satisfies the contour dynamics equation up to a tangential
velocity.
\end{prop}

\begin{proof}
Differentiating \eqref{eq:CDE-gSQG} in $s$ and using
$u=(\partial_{x_2}\psi,-\partial_{x_1}\psi)$, we obtain
\[
 u_2(s,f(s))=(u_1(s,f(s))-W)f'(s).
\]
In view of \eqref{reg:nondegenerate}, this also gives
\begin{equation}\label{reg:quotient}
 f'(s)=\frac{u_2(s,f(s))}{u_1(s,f(s))-W}.
\end{equation}

To express the velocity in terms of $f$, we first compute
the distributional derivatives of $\theta$. We have
\begin{align}
 \partial_{x_1}\theta
 &=\int_{-a}^a f'(r)
   \bigl(\delta_{(r,f(r))}-\delta_{(r,-f(r))}\bigr)
   \,\dd r,\label{reg:dx-theta}\\
 \partial_{x_2}\theta
 &=\int_{-a}^a
   \bigl(2\delta_{(r,0)}-\delta_{(r,f(r))}
   -\delta_{(r,-f(r))}\bigr)
   \,\dd r.\label{reg:dz-theta}
\end{align}
Indeed, by Section~\ref{sec:direct-graph},
$f\in W^{1,1}(-a,a)$ and $f(\pm a)=0$.
Thus for every $\varphi\in C_c^\infty(\mathbb R^2)$,
the functions
$\int_0^{f(r)}\varphi(r,x_2)\,\dd x_2$ and $\int_{-f(r)}^0\varphi(r,x_2)\,\dd x_2$
are absolutely continuous and vanish at $r=\pm a$.
Integrating their derivatives gives \eqref{reg:dx-theta}.
Integrating $\partial_{x_2}\varphi$ over the two vertical
intervals gives \eqref{reg:dz-theta}. The factor two
accounts for the jump from $-1$ to $1$ across the common
axis segment.

Convolving \eqref{reg:dx-theta}--\eqref{reg:dz-theta}
with $K_\alpha$, we obtain, for $|s|<a$,
\begin{equation}\label{reg:u1-contour}
 \begin{aligned}
 u_1(s,f(s))=\int_{-a}^a\bigl[
 &2K_\alpha(s-r,f(s)) -K_\alpha(s-r,f(s)-f(r)) -K_\alpha(s-r,f(s)+f(r))\bigr]\,\dd r,
 \end{aligned}
\end{equation}
and
\begin{equation}\label{reg:u2-contour}
 \begin{aligned}
 u_2(s,f(s))=\int_{-a}^a f'(r)\bigl[
 K_\alpha(s-r,f(s)+f(r)) -K_\alpha(s-r,f(s)-f(r))\bigr]\,\dd r.
 \end{aligned}
\end{equation}

The convolution identities first hold in distributions.
To justify their pointwise evaluation on the free arc,
consider $x$ near a compact subarc away from the endpoints.
Since $f'$ is locally bounded, the contribution from
$|r-x_1|<\delta$ is bounded uniformly in $x$ by
$C\int_{|r-x_1|<\delta}|r-x_1|^{-\alpha}\,\dd r
 \le C\delta^{1-\alpha}$.
Away from this singularity, continuity follows by dominated
convergence since $f'\in L^1(-a,a)$.
Thus the convolution integrals represent the continuous
velocity pointwise on the open free arc.

Rewriting \eqref{reg:quotient} as
\[
 Wf'(s)=u_1(s,f(s))f'(s)-u_2(s,f(s)),
\]
substituting \eqref{reg:u1-contour} and
\eqref{reg:u2-contour}, and collecting terms with the
same kernel, we obtain \eqref{reg:contour}.

Finally, by translation invariance, the velocity induced by
the traveling pair at $Z(t,s)$ is $u(s,f(s))$.
The normal velocity relation therefore gives
\[
 \begin{aligned}
 Z_t(t,s)-u(s,f(s))
 &=(W-u_1(s,f(s)),-u_2(s,f(s)))\\
 &=(W-u_1(s,f(s)))Z_s(t,s).
 \end{aligned}
\]
The right-hand side is tangential to the free arc.
The lower arc follows by reflection, while
$u_2(x_1,0)=0$ on the common axis segment by oddness of
$\psi$.
\end{proof}
\subsection{Interior real analyticity}

The localized-translation and implicit-function approach is related to
the parameter-dependent method of Escher, Pr\"uss and Simonett
\cite[Section~2]{EPSparameter}. For Euler Sadovskii patches, interior
analyticity is also treated in~\cite[Theorem~5.2]{HuangTong} and
\cite[Proposition~3.2]{HuangTongDuality}.

\begin{thm}\label{reg:analytic}
Every centered maximizing profile is real analytic on $(-a,a)$.
\end{thm}

\begin{proof}
Fix $x_0\in(-a,a)$. For $x_1\in(-a,a)$, write $x=(x_1,f(x_1))$ and use
$y=(y_1,y_2)\in\mathbb R^2$ as the integration variable. Set
$w(x_1)=\partial_{x_2}\psi(x_1,f(x_1))-W$. By~\eqref{reg:nondegenerate}, $w(x_0)\ne0$.
Since $f$ is locally $C^1$, \eqref{eq:odd-potential-gradient-holder}
gives $w\in C^{0,1-\alpha}_{\rm loc}((-a,a))$.

Choose a fixed compact interval $J_*\Subset(-a,a)$
with $x_0$ in its interior.
For small $\delta>0$, set $J=[x_0-\delta,x_0+\delta]\Subset J_*$.
Take $\xi,\eta\in C_c^\infty(\operatorname{int}J)$
so that $\xi=1$ near $x_0$,
$\eta=1$ near $\supp\xi$, and $\|\eta'\|_\infty\le C/\delta$.
Choose a fixed odd $\zeta\in C_c^\infty(\mathbb R)$ that equals one
near $f(J_*)$.

The idea is to translate the free arc horizontally near $x_0$.
The vertical correction needed to keep the translated points
on the original arc is
\[
 h_t(x_1)=f(x_1+t\xi(x_1))-f(x_1).
\]
Since $\xi=1$ near $x_0$, it suffices to show that $h_t$ depends
analytically on $t$. We shall identify $h_t$ with the unique
local solution of an analytic implicit equation.

Extend $\eta h$ by zero for $h\in C^1(J)$ and define
\[
 T_{t,h}(y_1,y_2)=\bigl(y_1+t\xi(y_1),\ y_2+\zeta(y_2)(\eta h)(y_1)\bigr),
 \qquad \|h\|_\delta=\|h\|_\infty+\delta\|h'\|_\infty.
\]
For fixed $\delta$ and sufficiently small $|t|+\|h\|_\delta$,
this is a $C^1$ diffeomorphism preserving the
axis and commuting with reflection. Define the boundary residual by
\[
 \begin{aligned}
 \mathcal F(t,h)(x_1)={}&w(x_0)(1-\eta(x_1))h(x_1)
       -W\bigl(f(x_1)+(\eta h)(x_1)\bigr)\\
 &+\int_{\mathbb R^2}K_\alpha\bigl(T_{t,h}x-T_{t,h}y\bigr)
             \theta(y)\det DT_{t,h}(y)\,\dd y .
 \end{aligned}
\]
Then $\mathcal F(0,0)=0$ by \eqref{eq:CDE-gSQG}.
The first term compensates for the cutoff $\eta$ in the
linearization and vanishes for $h=h_t$, since $\eta=1$
near $\supp\xi$.

For fixed $\delta$, $\mathcal F$ is real analytic from a neighborhood
of $(0,0)$ in $\mathbb R\times C^1(J)$ into $C^1(J)$.
To verify this at the kernel singularity, set
\[
 B=T_{t,h}x-T_{t,h}y-(x-y).
\]
For $x\ne y$, the analytic continuation of the kernel
in the parameters is given by
\[
 K_\alpha(x-y+B)=c_\alpha|x-y|^{-\alpha}
 \left(1+\frac{2(x-y)\cdot B+B\cdot B}{|x-y|^2}\right)^{-\alpha/2},
\]
where the dot product in the fraction is bilinear and
the power is taken on the branch equal to one at $B=0$.
Since $|B|\le C_\delta(|t|+\|h\|_\delta)|x-y|$, the fraction
has modulus at most $1/2$ for sufficiently small complex parameters.
Also $|\partial_{x_1}B|\le C_\delta(|t|+\|h\|_\delta)$, where the
derivative is taken along the graph. Thus the binomial series
and its $x_1$-derivative are absolutely dominated by
$C|x-y|^{-\alpha}$ and $C|x-y|^{-1-\alpha}$, respectively.
Both are locally integrable in two dimensions because $\alpha<1$,
and their integrals over a small ball tend uniformly to zero.
Thus the series defines an analytic $C^1(J)$-valued integral.
The Jacobian is polynomial in the deformation parameters,
so it preserves analyticity.

We next show that $D_h\mathcal F(0,0)$ is a small perturbation of
$w(x_0)\mathrm{Id}$. For $v\in C^1(J)$, write
\[
 V(y)=\zeta(y_2)(\eta v)(y_1),
\]
where $\eta v$ is extended by zero outside $J$. Since
$V(x)=(\eta v)(x_1)$, differentiating in the direction $v$ gives
\[
 \begin{aligned}
 [D_h\mathcal F(0,0)v](x_1)
 ={}&w(x_0)(1-\eta(x_1))v(x_1)-WV(x)\\
 &+\int_{\mathbb R^2}
 \bigl[\partial_2K_\alpha(x-y)(V(x)-V(y))
       +K_\alpha(x-y)\partial_2V(y)\bigr]\theta(y)\,\dd y .
 \end{aligned}
\]
Using $(\partial_2 K_\alpha)*\theta=\partial_2\psi$, we obtain
\[
 \begin{aligned}
 &[(D_h\mathcal F(0,0)-w(x_0)\mathrm{Id})v](x_1)
 =(w(x_1)-w(x_0))V(x)\\
 &\qquad+\int_{\mathbb R^2}
 \bigl[-\partial_2K_\alpha(x-y)V(y)
       +K_\alpha(x-y)\partial_2V(y)\bigr]\theta(y)\,\dd y .
 \end{aligned}
\]
Here and below $C$ is independent of $\delta$ and $v$.
Since $V$ is supported in $J\times\supp\zeta$ and
$|V|+|\partial_2V|\le C\|v\|_\delta$, the first integral term is
bounded by
\[
 C\|v\|_\delta\int_J\int_{\mathbb R}
 |x-y|^{-1-\alpha}\,\dd y_2\,\dd y_1
 \le C\|v\|_\delta\int_J|x_1-y_1|^{-\alpha}\,\dd y_1
 \le C\delta^{1-\alpha}\|v\|_\delta .
\]
On the support of $\partial_2V$, the distance from $y_2$ to
$f(J_*)$ is bounded below by a fixed positive constant.
Thus the term containing $\partial_2V$ and its $x_1$-derivative
are both bounded by $C\delta\|v\|_\delta$.
Since $|w(x_1)-w(x_0)|\le C\delta^{1-\alpha}$ on $J$, it follows that
\[
 \|(D_h\mathcal F(0,0)-w(x_0)\mathrm{Id})v\|_\infty
 \le C\delta^{1-\alpha}\|v\|_\delta .
\]

To avoid differentiating $w$, we return to the original
linearization and keep the difference $V(x)-V(y)$ intact.
Differentiating along the graph and collecting the terms
containing $(\eta v)'(x_1)$ gives
\[
 \begin{aligned}
 &[(D_h\mathcal F(0,0)-w(x_0)\mathrm{Id})v]'(x_1)
 =(w(x_1)-w(x_0))(\eta v)'(x_1)\\
 &\quad+\int_{\mathbb R^2}
 \bigl[(1,f'(x_1))\cdot\nabla\partial_2K_\alpha(x-y)\bigr]
 (V(x)-V(y))\theta(y)\,\dd y\\
 &\quad+\int_{\mathbb R^2}
 \bigl[(1,f'(x_1))\cdot\nabla K_\alpha(x-y)\bigr]
 \partial_2V(y)\theta(y)\,\dd y .
 \end{aligned}
\]
The $C^1(J)$-valued expansion above justifies this step.
Since $\|\nabla V\|_\infty\le C\delta^{-1}\|v\|_\delta$,
\[
 |V(x)-V(y)|\le C\|v\|_\delta\min\{1,|x-y|/\delta\}.
\]
Using $|\nabla\partial_2K_\alpha(x-y)|\le C|x-y|^{-2-\alpha}$
and the boundedness of $f'$ on $J_*$, we bound the first integral by
\[
 C\|v\|_\delta\int_0^\infty
 r^{-1-\alpha}\min\{1,r/\delta\}\,\dd r
 \le C\delta^{-\alpha}\|v\|_\delta .
\]
The second integral is $O(\delta\|v\|_\delta)$ as shown above.
Since $\|(\eta v)'\|_\infty\le C\delta^{-1}\|v\|_\delta$, the
entire derivative is bounded by $C\delta^{-\alpha}\|v\|_\delta$.
Multiplying by $\delta$ and using the supremum norm estimate gives
\[
 \|(D_h\mathcal F(0,0)-w(x_0)\mathrm{Id})v\|_\delta
 \le C\delta^{1-\alpha}\|v\|_\delta .
\]
Since $w(x_0)\ne0$, a Neumann series gives invertibility for small
$\delta$. The analytic implicit function theorem then gives a unique
local solution $h=h(t)$ of $\mathcal F(t,h)=0$ with $h(0)=0$,
analytic in $t$.

For real $t$, the function $h_t$ defined above tends to zero
in $C^1(J)$ as $t\to0$. Since $\eta h_t=h_t$, we have
\[
 T_{t,h_t}(x_1,f(x_1))
 =\bigl(x_1+t\xi(x_1),f(x_1+t\xi(x_1))\bigr)\qquad(x_1\in J).
\]
Thus $T_{t,h_t}$ maps each vertical column onto the column at the
new horizontal coordinate and leaves the patch invariant.
By \eqref{eq:CDE-gSQG} and reflection, $\mathcal F(t,h_t)=0$.
Local uniqueness gives $h_t=h(t)$. Since $\xi=1$ near $x_0$,
$f(x_0+t)=f(x_0)+h(t)(x_0)$ is real analytic in $t$.
As $x_0$ was arbitrary, $f\in C^\omega((-a,a))$.
\end{proof}

\section{Endpoint geometry, contact angle, and convexity}\label{sec:endpoint}

Fix \(0<\alpha<1\) and let \(\omega=\mathbf1_\Omega\) be a centered
unit-impulse maximizer with profile \(f\) on \([-a,a]\). As in
Section~\ref{sec:smooth}, write
\[
 \theta=\mathbf1_\Omega-\mathbf1_{\Omega^-},\qquad
 \psi=\widetilde{\mathcal G[\omega]}=c_\alpha|\cdot|^{-\alpha}*\theta,
 \qquad u=\nabla^\perp\psi .
\]
By Lemma~\ref{lem_gw:C1}, \(\psi\in C^{1,1-\alpha}(\mathbb R^2)\).
For \(W=(4-\alpha)E(\omega)/3\), \eqref{eq:direct-level-set}
and \eqref{eq:direct-implicit} give, by odd reflection,
\begin{equation}\label{ep:phase}
 \theta(x)=\operatorname{sgn}(x_2)
 \mathbf1_{\{x_2(\psi(x)-Wx_2)>0\}}\quad\text{a.e.},\qquad
 \psi(s,f(s))=Wf(s)\quad (|s|<a).
\end{equation}
For any measurable \(A\subset\mathbb R^2_+\) of finite impulse,
\eqref{eq:direct-scaling} and \(E(\omega)=\widehat I_1\) give
\begin{equation}\label{ep:energy-scaling}
 E(\mathbf1_A)\le E(\omega)
 \left(\int_A x_2\,\dd x\right)^{(4-\alpha)/3}.
\end{equation}

On the open free arc, \eqref{reg:quotient} gives \(f'=u_2/(u_1-W)\).
At \((a,0)\) both numerator and denominator vanish, since
\(u_2(a,0)=0\) by oddness of \(\psi\) in \(x_2\) and \(u_1(a,0)=W\)
by \eqref{eq:direct-a}. We first determine the limiting secant angle
and then use the leading term of \(u-We_1\) to prove convergence of \(f'\).

\begin{thm}\label{ep:main}
The equation in Theorem~\ref{thm:geometry}\textup{(ii)} has a unique
solution \(\phi_\alpha\in(0,\pi/2)\). Set \(m_\alpha=\tan\phi_\alpha\).
Then \(f\in C^1([-a,a])\) and
\begin{equation}\label{ep:main-limits}
 \lim_{h\downarrow0}\frac{f(a-h)}h=m_\alpha,\qquad
 \lim_{h\downarrow0}f'(a-h)=-m_\alpha,\qquad
 \lim_{h\downarrow0}f'(-a+h)=m_\alpha .
\end{equation}
At the right endpoint \(p=(a,0)\), the signed density has the
unique tangent cone
\begin{equation}\label{ep:unique-cone}
 \theta(p+r\,\cdot)\longrightarrow
 \operatorname{sgn}(x_2)\mathbf1_{\{x_1<0,\ |x_2|<m_\alpha(-x_1)\}}
 \quad\text{in }L^1_{\mathrm{loc}}(\mathbb R^2)
 \quad(r\downarrow0).
\end{equation}
Reflection across the vertical axis gives the tangent cone at \((-a,0)\).
Along the upper free arc, as \(h\downarrow0\),
\begin{equation}\label{eq:geometry-velocity}
 \begin{aligned}
  u(a-h,f(a-h))-We_1
   &=B_\alpha h^{1-\alpha}(-1,m_\alpha)+o(h^{1-\alpha}),\\
  u(-a+h,f(-a+h))-We_1
   &=B_\alpha h^{1-\alpha}(-1,-m_\alpha)+o(h^{1-\alpha}),\\
  B_\alpha&=c_\alpha\cos^\alpha\!\phi_\alpha
      \bigl[J_\alpha(0)-J_\alpha(2\phi_\alpha)\bigr]>0.
 \end{aligned}
\end{equation}
In particular, the constant in Theorem~\ref{thm:geometry}\textup{(iii)}
is \(C_\alpha=B_\alpha\sqrt{1+m_\alpha^2}=B_\alpha/\cos\phi_\alpha\).
\end{thm}

The rest of this section is organized as follows.
In Sections~6.1 and~6.2, we use the weighted extension and a
Weiss monotonicity formula to establish the homogeneity of
blow-up limits at the contact point.
In Section~6.3, we compute the velocity induced by a cone and
show that the boundary condition selects a unique contact angle.
In Section~6.4, we identify the blow-up limits and complete
the proof of Theorem~\ref{ep:main}.
Finally, in Section~6.5, we use the contact angle to derive
a global bound on the slope of the free arc.
This bound plays a crucial role in the second variation
argument leading to strict convexity.

\subsection{The stagnation point and weighted extension}

Translate the right endpoint \(p=(a,0)\) to the origin and write
\[
 \vartheta(x)=\theta(p+x),\qquad
 w(x)=\psi(p+x)-Wx_2.
\]
Since \(\psi\) is odd in \(x_2\), we have
\(\psi(p)=\partial_1\psi(p)=0\), while
\(\partial_2\psi(p)=W\) by \eqref{eq:direct-a}. Thus
\begin{equation}\label{ep:stagnation}
 w(0)=0,\qquad \nabla w(0)=0,\qquad u(p)=We_1.
\end{equation}

To study the behavior of \(w\) near the origin, we use the
Caffarelli--Silvestre extension \cite{CSextension}
for \((-\Delta)^{1-\alpha/2}\) with weight \(t^{\alpha-1}\).
For \(X=(x,t)\in\mathbb R^3_+\), set
\begin{equation}\label{ep:extension}
 U(x,t)=c_\alpha\int_{\mathbb R^2}
 (|x-y|^2+t^2)^{-\alpha/2}\vartheta(y)\,\dd y-Wx_2.
\end{equation}
Direct differentiation gives
\[
 \operatorname{div}(t^{\alpha-1}\nabla U)=0
 \quad\text{in }\mathbb R^3_+,\qquad
 U(x,0)=w(x).
\]
Moreover, the weighted normal derivative satisfies
\begin{equation}\label{ep:flux}
 -t^{\alpha-1}U_t(x,t)=2\pi c_\alpha(K_t*\vartheta)(x),
 \qquad
 K_t(y)=\frac{\alpha}{2\pi}
 \frac{t^\alpha}{(|y|^2+t^2)^{1+\alpha/2}}.
\end{equation}
Polar integration gives \(\int_{\mathbb R^2}K_t=1\).
Since \(K_t=t^{-2}K_1(\cdot/t)\), these kernels form an
approximate identity. Hence the left-hand side of
\eqref{ep:flux} converges to \(2\pi c_\alpha\vartheta\)
almost everywhere and in \(L^1_{\mathrm{loc}}(\mathbb R^2)\)
as \(t\downarrow0\).

The same formula also gives the regularity of the extension
up to the boundary. Indeed, since
\(\|\vartheta\|_\infty\le1\) and
\(\|\nabla K_t\|_1=t^{-1}\|\nabla K_1\|_1\), we obtain
\[
 \|U_t(\cdot,t)\|_\infty\le Ct^{1-\alpha},
 \qquad
 \|\nabla_xU_t(\cdot,t)\|_\infty\le Ct^{-\alpha}.
\]
As \(\alpha<1\), we may differentiate the identity
\[
 U(x,t)-w(x)=\int_0^t U_\tau(x,\tau)\,d\tau
\]
with respect to \(x\), obtaining
\[
 \|\nabla_xU(\cdot,t)-\nabla w\|_\infty
 \le C\int_0^t\tau^{-\alpha}\,d\tau
 \le Ct^{1-\alpha}.
\]
In particular, \(\nabla U\) is locally bounded up to \(t=0\).

Integrating by parts on \(\{t>\varepsilon\}\) and letting
\(\varepsilon\downarrow0\), we deduce from \eqref{ep:flux}
that
\begin{equation}\label{ep:weak-extension}
 \int_{\mathbb R^3_+}t^{\alpha-1}\nabla U\cdot\nabla\eta\,\dd X
 =2\pi c_\alpha\int_{\mathbb R^2}\vartheta(x)\eta(x,0)\,\dd x
\end{equation}
for every \(\eta\in C_c^\infty(\overline{\mathbb R^3_+})\).
The passage to the limit in the volume integral is justified
by the local boundedness of \(\nabla U\) and the local
integrability of \(t^{\alpha-1}\).

Finally, by \eqref{ep:stagnation} and the
\(C^{1,1-\alpha}\) regularity of \(w\),
\[
 |\nabla w(x)|\le C|x|^{1-\alpha}.
\]
Combining this with the preceding estimates and integrating
along segments from the origin, we obtain
\begin{equation}\label{ep:growth}
 |\nabla U(X)|\le C|X|^{1-\alpha},\qquad
 |U(X)|\le C|X|^{2-\alpha}
 \qquad (X\text{ near }0).
\end{equation}
The constants may depend on \(\alpha\) and the maximizer.

\subsection{A Weiss monotonicity formula}

The growth estimate \eqref{ep:growth} suggests the rescaling
\[
 U_r(X)=r^{\alpha-2}U(rX),\qquad
 r\partial_r U_r=X\cdot\nabla U_r-(2-\alpha)U_r .
\]
Here \(\partial_r\) denotes differentiation in the scale with \(X\)
fixed. Our aim is to show that every blow-up limit is homogeneous
of degree \(2-\alpha\). We do so by measuring how \(U_r\) varies
with \(r\) on the unit hemisphere.

Write \(B_1^+=\{X:|X|<1,\ t>0\}\), \(S_1^+=\{X:|X|=1,\ t>0\}\)
and \(B'_1=\{x:|x|<1\}\). Since \(U_r(x,0)=r^{\alpha-2}w(rx)\),
the phase identity \eqref{ep:phase} and the chain rule give
\begin{equation}\label{ep:chain}
 \partial_r\bigl(\operatorname{sgn}(x_2)U_r(x,0)\bigr)_+
 =\vartheta(rx)\,\partial_r U_r(x,0)
 \qquad\text{for a.e. }(r,x).
\end{equation}
This identity will cancel the flux through the flat boundary.
A related Weiss formula for minimizers of the fractional unstable
obstacle problem appears in \cite[Proposition~2.12]{AllenSmitVegaGarcia2020}.
For an application of Weiss-type monotonicity formulas
to boundary singularities of rotating Euler patches,
see~\cite{WZZ2026}.

\begin{lem}\label{ep:weiss}
The function
\begin{equation}\label{ep:weiss-functional}
 \begin{aligned}
 \mathcal W(r)
 &=\int_{B_1^+}t^{\alpha-1}|\nabla U_r|^2\,\dd X
   -4\pi c_\alpha\int_{B'_1}
       \bigl(\operatorname{sgn}(x_2)U_r(x,0)\bigr)_+\,\dd x\\
 &\quad -(2-\alpha)\int_{S_1^+}t^{\alpha-1}U_r^2\,\dd S
 \end{aligned}
\end{equation}
is locally absolutely continuous on \((0,\infty)\), has a finite
limit as \(r\downarrow0\), and satisfies
\begin{equation}\label{ep:weiss-derivative}
 \mathcal W'(r)=2r\int_{S_1^+}t^{\alpha-1}|\partial_r U_r|^2\,\dd S
 \ge0\qquad\text{for a.e. }r>0.
\end{equation}
\end{lem}

\begin{proof}
The rescaling preserves the weighted equation, and \eqref{ep:flux}
gives
\[
 -t^{\alpha-1}\partial_t U_r(x,t)
 =2\pi c_\alpha\bigl(K_t*\vartheta(r\,\cdot)\bigr)(x).
\]
Consequently, for \(v\in C^1(\overline{B_1^+})\),
\begin{equation}\label{ep:scaled-green}
 \int_{B_1^+}t^{\alpha-1}\nabla U_r\cdot\nabla v\,\dd X
 =\int_{S_1^+}t^{\alpha-1}(X\cdot\nabla U_r)v\,\dd S
   +2\pi c_\alpha\int_{B'_1}\vartheta(rx)v(x,0)\,\dd x .
\end{equation}
Indeed, integrate by parts above \(t=\varepsilon\) and let
\(\varepsilon\downarrow0\). The flux converges in \(L^1(B'_1)\),
and the weight is integrable both in the half-ball and on the
hemisphere.

To differentiate the Dirichlet integral using only first derivatives
of \(U\), apply \eqref{ep:scaled-green} at both scales \(r+h\)
and \(r\) with the test function \((U_{r+h}-U_r)/h\).
Adding the two identities gives the desired difference quotient,
since
\[
 (\nabla U_{r+h}+\nabla U_r)\cdot
 \frac{\nabla U_{r+h}-\nabla U_r}{h}
 =\frac{|\nabla U_{r+h}|^2-|\nabla U_r|^2}{h}.
\]
Since \(U\) is \(C^1\) up to \(t=0\),
\[
 \frac{U_{r+h}-U_r}{h}\longrightarrow\partial_rU_r
 \quad\text{uniformly on }\overline{B_1^+},
 \qquad
 U_{r+h}\longrightarrow U_r
 \quad\text{in }C^1(\overline{B_1^+}).
\] Also,
\(\vartheta((r+h)\,\cdot)\to\vartheta(r\,\cdot)\) in \(L^1(B'_1)\)
by continuity of dilations in \(L^1\). Hence
\[
 \begin{aligned}
 \frac{\dd}{\dd r}\int_{B_1^+}t^{\alpha-1}|\nabla U_r|^2\,\dd X
 =2\int_{S_1^+}t^{\alpha-1}(X\cdot\nabla U_r)\partial_r U_r\,\dd S 
 +4\pi c_\alpha\int_{B'_1}\vartheta(rx)\partial_r U_r(x,0)\,\dd x .
 \end{aligned}
\]
The right-hand side is continuous in \(r>0\). The flat boundary
term in \eqref{ep:weiss-functional} is locally Lipschitz in \(r\).
By \eqref{ep:chain} its derivative cancels the last integral.
Including the derivative of the spherical term, we find
\[
 \mathcal W'(r)=2\int_{S_1^+}t^{\alpha-1}
 \bigl[X\cdot\nabla U_r-(2-\alpha)U_r\bigr]\partial_r U_r\,\dd S .
\]
The bracket equals \(r\partial_r U_r\), proving
\eqref{ep:weiss-derivative}. Finally, \eqref{ep:growth} bounds
\(U_r\) and \(\nabla U_r\) uniformly on \(B_1^+\) for small \(r\).
Thus \(\mathcal W\) is bounded near zero and the limit is finite.
\end{proof}

\begin{lem}\label{ep:homogeneous-limit}
Every sequence \(r_j\downarrow0\) has a subsequence along which
\[
 U_{r_j}\longrightarrow U_0
 \quad\text{locally uniformly in }\overline{\mathbb R^3_+},
 \qquad
 \vartheta(r_j\,\cdot)\rightharpoonup^*\vartheta_0
 \quad\text{in }L^\infty(\mathbb R^2).
\]
The function \(U_0\) is homogeneous of degree \(2-\alpha\) and
the density \(\vartheta_0\) is homogeneous of degree zero.
\end{lem}

\begin{proof}
By \eqref{ep:growth}, the functions \(U_{r_j}\) are uniformly
bounded and uniformly Lipschitz on each closed half-ball. The
asserted convergences follow by a diagonal argument and weak-star
compactness, since \(L^1(\mathbb R^2)\) is separable.

For \(0<\rho<R\) and \(X\in S_1^+\), the Cauchy--Schwarz inequality
with respect to \(\dd r/r\) gives
\[
 |U_R(X)-U_\rho(X)|^2
 =\left|\int_\rho^R r\partial_r U_r(X)\,\frac{\dd r}{r}\right|^2
 \le \log(R/\rho)\int_\rho^R r|\partial_r U_r(X)|^2\,\dd r .
\]
Integrating over \(S_1^+\) against \(t^{\alpha-1}\,\dd S\) and using
\eqref{ep:weiss-derivative}, we obtain
\begin{equation}\label{ep:scale-comparison}
 \int_{S_1^+}t^{\alpha-1}|U_R-U_\rho|^2\,\dd S
 \le \frac12\log(R/\rho)
      \bigl[\mathcal W(R)-\mathcal W(\rho)\bigr].
\end{equation}
Apply \eqref{ep:scale-comparison} at the scales \(\rho r_j\) and
\(Rr_j\). Since \(R/\rho\) is fixed and \(\mathcal W(0+)\) is finite,
the right-hand side tends to zero. Using
\(U_{Rr_j}(X)=R^{\alpha-2}U_{r_j}(RX)\) and local uniform convergence,
we obtain
\[
 R^{\alpha-2}U_0(RX)=\rho^{\alpha-2}U_0(\rho X)
 \qquad\text{for a.e. }X\in S_1^+.
\]
By continuity this holds on the closed hemisphere. Since \(\rho\)
and \(R\) are arbitrary, \(U_0\) is homogeneous of degree
\(2-\alpha\).

The homogeneity of the density follows from the weak equation.
The local Lipschitz bounds and local uniform convergence give
\(\nabla U_{r_j}\rightharpoonup^*\nabla U_0\) in \(L^\infty\)
on each half-ball. Since \(t^{\alpha-1}\nabla\eta\in L^1\) for
every smooth test function compactly supported in the closed
half-space, passage to the limit in the rescaled form of
\eqref{ep:weak-extension} gives
\begin{equation}\label{ep:limit-weak}
 \int_{\mathbb R^3_+}t^{\alpha-1}\nabla U_0\cdot\nabla\eta\,\dd X
 =2\pi c_\alpha\int_{\mathbb R^2}\vartheta_0(x)\eta(x,0)\,\dd x .
\end{equation}
For fixed \(\ell>0\), replacing \(r_j\) by \(\ell r_j\) leaves
the limit \(U_0\) unchanged by homogeneity, while the densities
converge weakly-* to \(\vartheta_0(\ell\,\cdot)\).
The two versions of \eqref{ep:limit-weak} have the same left-hand
side. Since the boundary trace of \(\eta\) is arbitrary, we conclude
\begin{equation}\label{ep:density-homogeneous}
 \vartheta_0(\ell x)=\vartheta_0(x)
 \qquad\text{for a.e. }x\in\mathbb R^2 .\qedhere
\end{equation}
\end{proof}

\subsection{Renormalized potentials and the cone angle}

We seek the angles for which the renormalized potential of a
signed cone vanishes on its upper free ray. By homogeneity,
this is equivalent to requiring that the corresponding velocity
be tangent to the ray at its intersection with the unit circle.

\smallskip
\noindent\emph{The rescaled potential and velocity.}
On the plane \(t=0\), write
\[
 P_r(x)=U_r(x,0)=r^{\alpha-2}w(rx),\qquad
 V_r(x)=\nabla^\perp P_r(x)
 =r^{\alpha-1}\bigl(u(p+rx)-We_1\bigr).
\]
Subtracting the value and the linear part of \(\psi\) at \(p\)
and using \eqref{ep:stagnation}, we obtain after rescaling
\begin{align}
 P_r(x)&=c_\alpha\int_{\mathbb R^2}
 \left[|x-y|^{-\alpha}-|y|^{-\alpha}
       -\alpha\frac{x\cdot y}{|y|^{2+\alpha}}\right]
 \vartheta(ry)\,\dd y,
 \label{ep:renormalized-potential}\\
 V_r(x)&=-c_\alpha\int_{\mathbb R^2}
 \nabla_y^\perp\bigl[|x-y|^{-\alpha}-|y|^{-\alpha}\bigr]
 \vartheta(ry)\,\dd y .
 \label{ep:renormalized-velocity}
\end{align}
For fixed \(x\), both kernels belong to \(L^1(\mathbb R^2)\).
Their singularities at \(0\) and \(x\) have order at most
\(1+\alpha<2\), and Taylor's formula gives a bound of
\(O(|y|^{-2-\alpha})\) at infinity, locally uniformly in \(x\).
Thus weak-star convergence of the densities in \(L^\infty\)
implies pointwise convergence of both integrals. Moreover, by
\eqref{eq:odd-potential-gradient-holder},
\[
 |V_r(x)-V_r(x')|
 =r^{\alpha-1}|u(p+rx)-u(p+rx')|
 \le C|x-x'|^{1-\alpha}.
\]
Hence \(V_r\) converges locally uniformly along any such
sequence. Since \(P_r(0)=0\) and \(V_r=\nabla^\perp P_r\),
the potentials converge in \(C^1_{\mathrm{loc}}(\mathbb R^2)\).

\smallskip
\noindent\emph{The velocity on the free ray.}
For \(0\le\phi\le\pi/2\), define the signed cone density by
\[
 \vartheta^{(\phi)}(x)=\operatorname{sgn}(x_2)
 \mathbf1_{\{|x_2|\cos\phi<-x_1\sin\phi\}} .
\]
At \(\phi=0\) the cone is empty, while at \(\phi=\pi/2\)
it consists of the two left quadrants with opposite signs.
Replacing \(\vartheta(ry)\) by \(\vartheta^{(\phi)}(y)\) in
\eqref{ep:renormalized-potential} and
\eqref{ep:renormalized-velocity} defines \(P^{(\phi)}\) and
\(V^{(\phi)}\), respectively. By dilation, they are homogeneous
of degrees \(2-\alpha\) and \(1-\alpha\), respectively.
Moreover, \(V^{(\phi)}=\nabla^\perp P^{(\phi)}\).
Indeed, this identity holds for the cone truncated to any disk
centered at the origin, and both integrals converge locally
uniformly as the radius tends to infinity by the decay of
the renormalized kernels.

For \(0<\phi\le\pi/2\), the unit vectors along the free rays and the outward normal
to the upper free ray are
\[
 e_\pm=(-\cos\phi,\pm\sin\phi),\qquad
 n_+=(\sin\phi,\cos\phi).
\]
The horizontal ray has direction \(-e_1\).
Integrating by parts over the two sectors in
\eqref{ep:renormalized-velocity} gives three ray integrals.
For unit vectors \(x,e\) making an angle \(v\in[0,\pi]\),
we have
\begin{equation}\label{ep:ray-velocity}
 \int_0^\infty\bigl[|x-te|^{-\alpha}-t^{-\alpha}\bigr]\,\dd t
 =\int_0^\infty
 \bigl[(1+t^2-2t\cos v)^{-\alpha/2}-t^{-\alpha}\bigr]\,\dd t
 =:J_\alpha(v).
\end{equation}
To justify the integration by parts, first cut off at radius
\(R\) and remove disks of radius \(\varepsilon\) about \(0\)
and \(x\). The outer arc contributes \(O_x(R^{-\alpha})\)
by cancellation, and the small arcs contribute
\(O_x(\varepsilon^{1-\alpha})\), even when \(x\) lies on a ray.

For an outward unit normal \(n\), the boundary factor from
\(-\nabla_y^\perp\) is \((-n_2,n_1)\). On the free rays the
normals are \((\sin\phi,\pm\cos\phi)\), so the signed factors
are \(e_\pm\). Across the horizontal ray both the normal and
the density change sign, giving \(e_1\) twice.

At \(x=e_+\), the angles with \(e_+,e_-,-e_1\) are
\(0,2\phi,\phi\), respectively. Using
\(e_++e_-=-2\cos\phi\,e_1\), we obtain
\begin{equation}\label{ep:cone-v1}
 \begin{aligned}
 V^{(\phi)}(e_+)
 &=c_\alpha\bigl[J_\alpha(0)e_+
   +J_\alpha(2\phi)e_-+2J_\alpha(\phi)e_1\bigr]\\
 &=c_\alpha[J_\alpha(0)-J_\alpha(2\phi)]e_+
   +2c_\alpha[J_\alpha(\phi)-\cos\phi\,J_\alpha(2\phi)]e_1 .
 \end{aligned}
\end{equation}
The first term in the last expression is tangent to the free
ray. Since \(n_+\cdot e_1=\sin\phi\), homogeneity gives
\begin{equation}\label{ep:cone-v2}
 \begin{aligned}
 (2-\alpha)P^{(\phi)}(e_+)
 &=e_+\cdot\nabla P^{(\phi)}(e_+)
 =n_+\cdot V^{(\phi)}(e_+)\\
 &=2c_\alpha\sin\phi
   [J_\alpha(\phi)-\cos\phi\,J_\alpha(2\phi)] .
 \end{aligned}
\end{equation}

For the cone comparison in Section~\ref{sec:mxconvex},
it is convenient to evaluate the potential at height one.
Since \((-\cot\phi,1)=e_+/\sin\phi\), homogeneity and
\eqref{ep:cone-v2} give
\begin{equation}\label{ep:cone-angle}
 (2-\alpha)P^{(\phi)}(-\cot\phi,1)
 =2c_\alpha h_\alpha(\phi),
\end{equation}
where
\begin{equation}\label{def:h-alpha}
 h_\alpha(\phi):=
 \frac{J_\alpha(\phi)-\cos\phi\,J_\alpha(2\phi)}
      {\sin^{1-\alpha}\phi},
 \qquad 0<\phi\le\pi/2 .
\end{equation}

\begin{lem}\label{ep:angle-unique}
The function \(h_\alpha\) has a unique zero
\(\phi_\alpha\in(0,\pi/2)\), with \(h_\alpha'(\phi_\alpha)<0\).
Moreover, \(h_\alpha\) is positive on \((0,\phi_\alpha)\) and
negative on \((\phi_\alpha,\pi/2]\).
For \(e_+=(-\cos\phi_\alpha,\sin\phi_\alpha)\), we have
\begin{equation}\label{ep:nonzero-cone-velocity}
 V^{(\phi_\alpha)}(e_+)
 =c_\alpha[J_\alpha(0)-J_\alpha(2\phi_\alpha)]e_+,\qquad
 (V^{(\phi_\alpha)})_1(e_+)<0 .
\end{equation}
\end{lem}

\begin{proof}
We first show that \(h_\alpha'(\phi)\) has the same sign as
\(J_\alpha(2\phi)\).

The integrand defining \(J_\alpha\) in \eqref{ep:ray-velocity}
is strictly decreasing in \(v\) for a.e. \(t>0\), so
\(J_\alpha\) is strictly decreasing on \([0,\pi]\).
Continuity follows by dominated convergence, using
\(|1-t|^{-\alpha}+t^{-\alpha}\) on \(0<t<2\) and
\(Ct^{-1-\alpha}\) on \(t\ge2\), uniformly in \(v\).

For \(0<v<\pi\), integration by parts in the definition of
\(J_\alpha\) gives
\[
 (1-\alpha)J_\alpha(v)=\cos v-\alpha\sin^2v
 \int_0^\infty(1+t^2-2t\cos v)^{-1-\alpha/2}\,\dd t .
\]
Indeed, the boundary term
\[
 (t-\cos v)(1+t^2-2t\cos v)^{-\alpha/2}-t^{1-\alpha}
\]
equals \(-\cos v\) at zero and tends to zero at infinity.
Putting \(t=\cos v+\sin v\cot s\), we obtain
\begin{equation}\label{ep:J-explicit}
 J_\alpha(v)=
 \frac{\displaystyle\cos v-\alpha\sin^{1-\alpha}v
       \int_0^{\pi-v}\sin^\alpha s\,\dd s}{1-\alpha}.
\end{equation}
By continuity this holds up to both endpoints. In particular,
$J_\alpha(0)=\frac1{1-\alpha}$, $J_\alpha(\pi)=-\frac1{1-\alpha}$.

Dividing \eqref{ep:J-explicit} by \(\sin^{1-\alpha}v\)
and differentiating, we obtain
\[
 \left(\frac{J_\alpha(v)}{\sin^{1-\alpha}v}\right)'
 =-\sin^{\alpha-2}v \qquad (0<v<\pi).
\]
To apply this identity at both \(\phi\) and \(2\phi\), write
\[
 h_\alpha(\phi)=\frac{J_\alpha(\phi)}{\sin^{1-\alpha}\phi}
 -2^{1-\alpha}\cos^{2-\alpha}\phi\,
 \frac{J_\alpha(2\phi)}{\sin^{1-\alpha}(2\phi)} .
\]
The terms obtained by differentiating the two quotients
cancel since
\[
 2^{2-\alpha}\cos^{2-\alpha}\phi\,
 \sin^{\alpha-2}(2\phi)=\sin^{\alpha-2}\phi .
\]
Differentiating the remaining prefactor gives
\begin{equation}\label{ep:normalized-H-derivative}
 h_\alpha'(\phi)=(2-\alpha)\sin^\alpha\phi\,J_\alpha(2\phi).
\end{equation}

Since \(J_\alpha\) changes sign exactly once, \(h_\alpha\)
first increases strictly and then decreases strictly.
Using \(\cos\phi(1-\cos(2\phi))=2\cos\phi\sin^2\phi\)
in \eqref{ep:J-explicit}, we find
\[
 \begin{aligned}
 h_\alpha(0+)
 &=\frac{\alpha(2^{1-\alpha}-1)}{1-\alpha}
   \int_0^\pi\sin^\alpha s\,\dd s>0,\\
 h_\alpha(\pi/2)
 &=-\frac{\alpha}{1-\alpha}
   \int_0^{\pi/2}\sin^\alpha s\,\dd s<0 .
 \end{aligned}
\]
Thus \(h_\alpha\) has a unique zero \(\phi_\alpha\), which
lies on the decreasing branch, with \(h_\alpha'(\phi_\alpha)<0\).

Finally, \eqref{ep:nonzero-cone-velocity} follows directly
from \eqref{ep:cone-v1}, since \(h_\alpha(\phi_\alpha)=0\)
and \(J_\alpha(0)>J_\alpha(2\phi_\alpha)\).
\end{proof}

\subsection{Selection of the tangent cone and convergence of derivatives}

\begin{proof}[Proof of Theorem~\ref{ep:main}]
We scale each boundary point by its distance from \(p=(a,0)\).
This keeps the point on the unit circle even if the secant becomes
vertical. Given any sequence \(h_j\downarrow0\), write
\[
 (-h_j,f(a-h_j))=r_j(-\cos\phi_j,\sin\phi_j),
 \qquad 0<\phi_j<\pi/2 .
\]
Since \(r_j\downarrow0\), we may pass to a subsequence such that
\(\phi_j\to\phi\in[0,\pi/2]\) and
\(\vartheta(r_j\,\cdot)\rightharpoonup^*\vartheta_0\), where
\(\vartheta_0\) is homogeneous of degree zero by
Lemma~\ref{ep:homogeneous-limit}.

\smallskip
\noindent\emph{The limiting cone.}
For \(0<r_jq<a\), the rescaled height \(f(a-r_jq)/r_j\) increases
with \(q\) and equals \(\sin\phi_j\) at \(q=\cos\phi_j\).
This fixes the limiting density in two regions of the upper left quadrant,
\[
 \vartheta_0(-q,z)=
 \begin{cases}
  1 &\text{if } q>\cos\phi,\quad 0<z<\sin\phi,\\
  0 &\text{if } 0<q<\cos\phi,\quad z>\sin\phi .
 \end{cases}
\]
These identities hold almost everywhere, since the rescaled densities
take the indicated values on each compact subset for all large \(j\).

The homogeneity in \eqref{ep:density-homogeneous}
holds along almost every ray in the following sense. Write
\(x=\rho\sigma\) in polar coordinates. By Fubini's theorem and the
change of variables \((\rho,\ell)\mapsto(\rho,\ell\rho)\),
\(\vartheta_0(s\sigma)=\vartheta_0(\rho\sigma)\) for almost every
pair \(s,\rho>0\) and almost every direction \(\sigma\).

In this quadrant every ray making an angle less than \(\phi\) with
the negative horizontal axis meets the first region in an open
interval. Every ray at a larger angle meets the second in the same way.
The limiting density therefore equals one below
the ray of angle \(\phi\) and zero above it, up to null sets.
Oddness and vanishing on \(x_1>0\) determine the remaining quadrants.

\smallskip
\noindent\emph{Exclusion of the empty cone.}
If \(\phi=0\), then \(\vartheta_0=0\) and
\(P_{r_j}\to0\) locally uniformly. To rule this out, fix a disk
\(B\Subset\{x_1>0,\ x_2>0\}\) and add \(p+rB\) to \(\Omega\).
The disk lies outside \(\Omega\) and has impulse of order \(r^3\).
With \(\omega=\mathbf1_\Omega\), \eqref{ep:energy-scaling} and
the definition of \(W\) give
\[
 E(\omega+\mathbf1_{p+rB})
 \le E(\omega)\left(1+\int_{p+rB}x_2\,\dd x\right)^{(4-\alpha)/3}
 = E(\omega)+W\int_{p+rB}x_2\,\dd x+O(r^6).
\]
The added disk has energy \(r^{4-\alpha}E(\mathbf1_B)\), while
the cross term minus the linear term on the right is
\[
 \int_{p+rB}(\psi(x)-Wx_2)\,\dd x=r^{4-\alpha}\int_B P_r\,\dd x .
\]
Expanding the energy and dividing by \(r^{4-\alpha}\) gives
\begin{equation}\label{ep:variational-nondegeneracy}
 -\int_B P_r\,\dd x\ge E(\mathbf1_B)-Cr^{2+\alpha}.
\end{equation}
Since the half-plane Green kernel is strictly positive,
\(E(\mathbf1_B)>0\). Taking \(r=r_j\) gives a contradiction.

\smallskip
\noindent\emph{Selection of the angle.}
For \(0<\phi\le\pi/2\), the limiting density is
\(\vartheta^{(\phi)}\). The rescaled boundary condition and
local uniform convergence give
\[
 0=P_{r_j}(-\cos\phi_j,\sin\phi_j)
   \longrightarrow P^{(\phi)}(-\cos\phi,\sin\phi).
\]
By \eqref{ep:cone-v2}, this implies
\[
 0=2c_\alpha\sin^{2-\alpha}\phi\,h_\alpha(\phi).
\]
Since \(\sin\phi>0\), Lemma~\ref{ep:angle-unique} rules out
\(\phi=\pi/2\) and gives \(\phi=\phi_\alpha\).
This is the only possible limit of the secant angles. Hence
\(f(a-h)/h\to m_\alpha=\tan\phi_\alpha\) as \(h\downarrow0\).
In particular, for some \(r_0>0\),
\begin{equation}\label{ep:linear-bounds}
 \tfrac12 m_\alpha h\le f(a-h)\le 2m_\alpha h
 \qquad (0<h<r_0).
\end{equation}

\smallskip
\noindent\emph{Convergence of the derivatives.}
For each \(q>0\) we now have \(f(a-hq)/h\to m_\alpha q\).
Thus \(\vartheta(h\,\cdot)\to\vartheta^{(\phi_\alpha)}\)
almost everywhere and in \(L^1_{\mathrm{loc}}\).
Local uniform convergence of \(V_h\) gives
\[
 h^{\alpha-1}\bigl(u(a-h,f(a-h))-We_1\bigr)
 =V_h\bigl(-1,f(a-h)/h\bigr)
 \longrightarrow V^{(\phi_\alpha)}(-1,m_\alpha).\]
Since \((-1,m_\alpha)=\sec\phi_\alpha\,e_+\), homogeneity of degree
\(1-\alpha\) and \eqref{ep:nonzero-cone-velocity} identify this limit
as \(B_\alpha(-1,m_\alpha)\), with \(B_\alpha>0\) as in
\eqref{eq:geometry-velocity}.
Since the first component is nonzero, differentiating the boundary
level condition gives
\[
 f'(a-h)=\frac{u_2(a-h,f(a-h))}{u_1(a-h,f(a-h))-W}
 \longrightarrow -m_\alpha .
\]
This agrees with the one-sided derivative. By evenness the limit of
\(f'\) at \(-a\) is \(m_\alpha\), so \(f\in C^1([-a,a])\).
The left-endpoint expansion in \eqref{eq:geometry-velocity} follows
since \(u_1\) is even in \(x_1\) and \(u_2\) is odd.
\end{proof}

The endpoint regularity established above gives the following
geometric description of the patch domains.
\begin{cor}\label{cor:patch-domains}
Let \(f\) be a centered maximizing profile and set
\[
 D_f=\{(x,z):|x|<a,\ |z|<f(x)\}.
\]
Then \(\Omega\) and \(D_f\) are bounded, simply connected
Lipschitz domains. Their boundaries are piecewise \(C^1\)
Jordan curves and hence rectifiable. At each contact
endpoint, the interior angles of \(\Omega\) and \(D_f\)
are \(\phi_\alpha\) and \(2\phi_\alpha\), respectively.
\end{cor}

\begin{proof}
The map \((x,t)\mapsto(x,tf(x))\) sends \((-a,a)\times(0,1)\) and
\((-a,a)\times(-1,1)\) homeomorphically onto \(\Omega\) and \(D_f\),
respectively. Joining the upper graph to
the axis segment or to the lower graph gives a simple closed,
piecewise \(C^1\) curve by Theorem~\ref{ep:main}. In particular,
\[
 \mathcal H^1(\partial\Omega)=2a+\int_{-a}^a\sqrt{1+f'(x)^2}\,\dd x,
 \qquad
 \mathcal H^1(\partial D_f)=2\int_{-a}^a\sqrt{1+f'(x)^2}\,\dd x .
\]
At \((a,0)\) the inward directions along the upper graph, the axis
and the lower graph are \((-1,m_\alpha)\), \((-1,0)\) and
\((-1,-m_\alpha)\). These give the stated angles, and symmetry
handles the left endpoint. Since both angles lie in \((0,\pi)\),
each boundary is locally a Lipschitz graph after rotation at either
corner.
\end{proof}

The open contact segment lies in the interior of \(D_f\). More precisely,
\begin{equation}\label{geo:sets}
 D_f=(\Omega\cup\Omega^-)\cup((-a,a)\times\{0\}),\qquad
 \overline{D_f}=\overline{\Omega\cup\Omega^-}.
\end{equation}
Thus \(\Omega\cup\Omega^-\) has two connected components, while
the distributional support of the signed patch is \(\overline{D_f}\).
Since \(f(\pm a)=0\), the zero extension of \(f\) belongs to
\(W^{1,\infty}(\mathbb R)\) with weak derivative
\(f'\mathbf1_{(-a,a)}\). The nonzero one-sided derivatives of \(f\)
at the endpoints prevent this extension from being \(C^1\) there.

\subsection{Convexity of maximizing patches}\label{sec:mxconvex}

We adapt the second-variation argument of Qin, Sim and Woo
\cite[Section~5]{QSWrigidity} for the Euler equation. The main
difficulty is to control the interaction between two points on
the same side of the free arc as the lower point moves up.
We exploit the fact that both points lie on the same level set
of the potential quotient.

\begin{prop}\label{prop:mxconvex}
Let \(0<\alpha<1\), and let \(f\) be the centered profile of any
maximizer in Theorem~\ref{thm:main}. Then
\[
 f''(x)<0\qquad (-a<x<a).
\]
In particular, the upper patch \(\Omega\) is convex, its open free
arc has strictly positive curvature, and the outer domain \(D_f\)
in \eqref{geo:sets} is strictly convex.
\end{prop}

\begin{proof}
Write \((x,y)=(x_1,x_2)\). Recall from Section~\ref{sec:direct-graph}
that \(l\) is the inverse of \(f|_{[0,a]}\), with \(l(0)=a\) and
\(l(f(0))=0\). Since \(f'<0\) on \((0,a)\), Theorem~\ref{reg:analytic}
gives real analyticity of \(l\) on \((0,f(0))\). By
\eqref{ep:main-limits} and \(f'(0)=0\),
\[
 -l'(0+)=\cot\phi_\alpha,\qquad
 \lim_{y\uparrow f(0)}(-l'(y))=+\infty,\qquad
 \int_0^{f(0)}(-l'(y))\,\dd y=a .
\]
It suffices to prove \(f''(0)<0\) and \(l''(y)<0\) for \(0<y<f(0)\).

We use the potential quotient in \eqref{eq:direct-lift-potential}.
Integrating over the angular variables and dividing by
\(\alpha c_\alpha\), we obtain
\begin{align}
 P(x,y)&=\frac{\psi(x,y)}{\alpha c_\alpha y}
 =\int_0^{f(0)}\int_{-l(t)}^{l(t)}
 K(x-\xi,y;t)\,\dd \xi\,\dd t,\label{def:Pxy}\\
 K(d,y;t)&=t\int_{-1}^1
 \frac{\dd z}{(d^2+y^2+t^2-2ytz)^{1+\alpha/2}}
 =\frac1y\int_{|y-t|}^{y+t}
 \frac{r\,\dd r}{(d^2+r^2)^{1+\alpha/2}} .
 \label{mx:kernel}
\end{align}
Here \(K\) is even and strictly decreasing in \(|d|\), and is
homogeneous of degree \(-1-\alpha\) in \((d,y,t)\).
By \eqref{ep:phase}, \(P\) is constant along the free arc.
Differentiating there and using \eqref{eq:direct-vertical}, we find,
at \((x,y)=(l(y),y)\) with \(0<y<f(0)\),
\begin{equation}\label{mx:level}
 P=\frac{W}{\alpha c_\alpha},\qquad P_y=-l'(y)P_x<0 .
\end{equation}
Fix the target \((l(y),y)\) on the right arc. The right and left
endpoints of the section at height \(t\) contribute, respectively,
\begin{equation}\label{def:K+K-}
 K_-(y,t):=K(l(y)-l(t),y;t),\qquad
 K_+(y,t):=K(l(y)+l(t),y;t).
\end{equation}
As the target moves up the arc, we claim that
\begin{equation}\label{mx:order}
 \partial_y K_+(y,t)>0,\qquad
 (t-y)\partial_y(K_-+K_+)(y,t)>0
 \quad(0<y,t<f(0),\ t\ne y).
\end{equation}
Here \(\partial_y\) includes the motion of \(l(y)\), whereas
\(K_y\) denotes the partial derivative at fixed horizontal distance.

To see how these signs enter the proof, consider the tangent
at \((l(y),y)\). Its horizontal intercept
\(S(y)=l(y)-yl'(y)\) is also the first variation of the
half-width under dilation. We have
\[
 \left.\frac{\dd}{\dd\lambda}
 \bigl[\lambda l(y/\lambda)\bigr]\right|_{\lambda=1}
 =S(y),\qquad
 \left(\frac1S\right)'(y)=\frac{yl''(y)}{S(y)^2}.
\]
Thus our goal away from the top is to prove \((1/S)'<0\).

Step~1 treats the top and shows that the distance to the
origin decreases with height. Step~2 gives a lower bound
for \(-l'\). In Step~3 we prove \(\partial_y K_+>0\) and
establish the second inequality in \eqref{mx:order} for \(t<y\).

For \(t>y\), we argue by contradiction. In Step~4 the
assumption \(\partial_y K_-\le0\) gives an upper bound for
\(-l'(y)\). The estimates for \(-P_y\) and \(-P_x\) in
Steps~5 and~6 give a lower bound by \eqref{mx:level}.
Step~7 shows that the two bounds are incompatible.

Finally, in Step~8 we use \eqref{mx:order} and the second
variation at fixed impulse to prove \((1/S)'\le0\).
The strict positivity of \(\partial_y K_+\) then rules out
equality at any interior height.

\smallskip
\noindent\textit{Step~1. The distance to the origin decreases
with height.}
We first show that
\[
 f''(0)<0,\qquad
 \Delta(y):=-l(y)l'(y)-y>0
 \quad (0<y<f(0)).
\] 
The latter inequality will control
the horizontal separation of two points at different heights.
Fix \(0<y<f(0)\), put \(x=l(y)\), and set
\[
 D(s,t)=\int_{-1}^1 z
 \left[\frac{1}{((x-s)^2+y^2+t^2-2ytz)^{1+\alpha/2}}
      -\frac{1}{((x+s)^2+y^2+t^2-2ytz)^{1+\alpha/2}}\right]\,\dd z .
\]
The bracket is positive and strictly increasing in \(z\) for
\(s,t>0\) off the singularity. Pairing \(z\) and \(-z\) gives
\(D>0\), and replacing the prefactor \(z\) by \(1\) gives
\(tD(l(t),t)<K_-(y,t)-K_+(y,t)\) for \(t\ne y\).
At \((x,y)=(l(y),y)\), we claim that
\begin{equation}\label{mx:rotate}
 \begin{aligned}
 -P_x&=\int_0^{f(0)}[K_-(y,t)-K_+(y,t)]\,\dd t,\\
 yP_x-xP_y&=\int_0^{f(0)}t\Delta(t)D(l(t),t)\,\dd t
       +\int_0^{f(0)}\int_0^{l(t)}sD(s,t)\,\dd s\,\dd t .
 \end{aligned}
\end{equation}
The first identity follows by integration in \(\xi\). For the second,
differentiate before setting \(x=l(y)\). A simultaneous
rotation of the target and source preserves the squared distance,
as expressed by the identity
\[
 \left(y\partial_x-x\partial_y+tz\partial_\xi-\xi z\partial_t
 -\frac{\xi}{t}(1-z^2)\partial_z\right)
 \big[(x-\xi)^2+y^2+t^2-2ytz\big]=0 .
\]
This identity also holds for any smooth function of the squared
distance. To justify the integrations by parts, first add
\(\varepsilon^2\) to each squared distance in \(K\) and \(D\) before
taking powers. Integrating in \(\xi\) and \(z\) by parts and pairing
the sources at \(\xi=\pm s\), we obtain
\[
 (y\partial_x-x\partial_y)\int_{-l(t)}^{l(t)} K(x-\xi,y;t)\,\dd \xi
 =-t^2D(l(t),t)+\int_0^{l(t)}s\big[t\partial_t D(s,t)+2D(s,t)\big]\,\dd s .
\]
Here \(2D\) comes from differentiating \(1-z^2\), which vanishes at
both endpoints. Write \(t\partial_t D+2D=\partial_t(tD)+D\).
Integrating in \(t\), the moving limit \(l(t)\) contributes
\(-t l(t)l'(t)D(l(t),t)\). Together with \(-t^2D(l(t),t)\) this gives
\(t\Delta(t)D(l(t),t)\). The endpoint terms vanish because of the
factor \(t\) at zero and \(l(f(0))=0\) at the top.

To let \(\varepsilon\downarrow0\), note that near \((\xi,t)=(x,y)\)
the angular integral and its first derivatives are bounded by a
constant times \((|x-\xi|+|y-t|)^{-\alpha}\) and
\((|x-\xi|+|y-t|)^{-1-\alpha}\), respectively, uniformly in
\(\varepsilon\). This follows by integrating in \(1-z\).
On the boundary \(D(l(t),t)=O(|t-y|^{-\alpha})\) near \(y\),
and \(l'\) is integrable at the top. Dominated convergence
therefore gives \eqref{mx:rotate}.

As \(x\downarrow0\) along \(y=f(x)\), both \(-P_x\) and the double
integral in \eqref{mx:rotate} are bounded below by a positive
multiple of \(x\). Indeed, for \(s>0\) and \(0<t<f(0)\),
\[
 \lim_{x\downarrow0}\frac{D(s,t)}x
 =2(2+\alpha)s\int_{-1}^1
 \frac{z\,\dd z}{(s^2+f(0)^2+t^2-2f(0)tz)^{2+\alpha/2}}>0
\]
locally uniformly. It suffices to restrict \(t\) to a compact
subinterval of \((0,f(0))\) and, in the double integral, \(s\)
to a fixed subinterval of \((0,l(t))\).
Since \(-P_x=f'(x)P_y\) along the arc and \(P\) is \(C^1\), we have
\[
 \lim_{x\downarrow0}\frac{-P_x(x,f(x))}{x}
 =f''(0)P_y(0,f(0))>0 .
\]
By \eqref{eq:direct-vertical}, \(P_y(0,f(0))<0\), so \(f''(0)<0\). It follows that the ratio of the double integral in \eqref{mx:rotate}
to \(-P_x\) stays bounded away from zero as \(y\uparrow f(0)\).

Suppose \(\Delta_*:=\inf_{0<y<f(0)}\Delta(y)\le0\).
Clearly \(\Delta_*\ge-f(0)\). By the bound on \(tD(l(t),t)\),
the first integral in the second line of \eqref{mx:rotate}
is at least \(\Delta_*(-P_x)\). The left side
is \((-P_x)\Delta(y)\) by \eqref{mx:level}. Thus the positive
double integral excludes an interior minimum, and the ratio
bound excludes a minimizing sequence tending to the top.
Since \(\Delta(0+)=a\cot\phi_\alpha>0\), this proves
\begin{equation}\label{mx:rad}
 -l(y)l'(y)>y,\qquad (l(y)^2+y^2)'=-2\Delta(y)<0.
\end{equation}

\smallskip
\noindent\textit{Step~2. A lower bound for \(-l'(y)\).}
We prove
\begin{equation}\label{mx:slope}
 -l'(y)>\cot\phi_\alpha\qquad(0<y<f(0)).
\end{equation}
For \(0<y<t\), the substitution \(r=t+yz\) in the radial formula gives
\[
 K(d,y;t)=\int_{-1}^1\frac{(t+yz)\,\dd z}{(d^2+(t+yz)^2)^{1+\alpha/2}} .
\]
Differentiating at \(y=1<t\), we find
\begin{equation}\label{mx:prim}
 K_y(d,1;t)=\partial_d(dJ(d;t))+\alpha J(d;t),\qquad
 J(d;t):=-\int_{-1}^1\frac{z\,\dd z}{(d^2+(t+z)^2)^{1+\alpha/2}}>0 .
\end{equation}
The sign follows by pairing \(z\) and \(-z\).

If \eqref{mx:slope} fails, the endpoint limits of \(-l'\) show that
it attains its minimum \(p\le\cot\phi_\alpha\) at an interior height.
Dilate the patch so that this height is \(1\), retaining the notation
\(f,l,P\). Dilation preserves the slopes and the constancy of \(P\)
on the arc. Write \(x=l(1)\), so that \(px>1\)
by \eqref{mx:rad}. At this point \eqref{mx:level} reads
\[
 0=P_y-pP_x
 =\int_0^{f(0)}\int_{x-l(t)}^{x+l(t)}
 (K_y-pK_d)(d,1;t)\,\dd d\,\dd t.
\]
We compare this integral with the one over the cone
\(t>0,\ d>p(t-1)\). Since \(-l'\ge p\), the lower limit \(x-l(t)\)
is at most \(p(t-1)\) for \(t<1\) and at least \(p(t-1)\)
for \(t>1\).

For \(t<1\), the part of the patch outside the cone has \(d<0\).
There \(K_y-pK_d<0\), since the angular integrand has the sign
of \(pd-1+tz\). For every \(0<t<f(0)\), the part of the cone with
\(d>x+l(t)\) gives a strictly positive contribution, since \(pd>1\)
and the angular weight is increasing in \(z\).

For \(1<t<f(0)\), the remaining part of the cone is
\([p(t-1),x-l(t)]\). For \(t\ge f(0)\), replace its right endpoint by
infinity. By \eqref{mx:prim}, the integral over either interval is
the increment of \(dJ-pK\) plus the integral of \(\alpha J\).
The increment is nonnegative, since
\[
 dJ-pK(d,1;t)
 =(d-p(t-1))J
 -pt\int_{-1}^1\frac{1+z}{(d^2+(t+z)^2)^{1+\alpha/2}}\,\dd z
\]
is bounded below by its value at \(d=p(t-1)\). Indeed, the first term
is nonnegative and the integral in the second decreases with \(d\).
It follows that the integral of \(K_y-pK_d\) over the cone, denoted
by \(I(p)\), is strictly positive. All these integrals converge
absolutely. The first derivatives of \(K\) have a singularity of
order at most \(1+\alpha\) at \((d,t)=(0,1)\) and decay as
\(O((d^2+t^2)^{-(2+\alpha)/2})\) at infinity.

We now compute the cone integral \(I(p)\) for arbitrary \(p>0\).
Let \(0<\phi<\pi/2\) satisfy \(\cot\phi=p\).
Translate the vertex to the origin. In the translated coordinates,
the target is \((-p,1)\) and the upper cone is
\(\{t>0,\ \xi<-pt\}\). Pairing the two phases in
\eqref{ep:renormalized-potential} gives
\[
 \frac{P^{(\phi)}(X,y)}{\alpha c_\alpha y}
 =\int_{\{t>0,\ \xi<-pt\}}
 [K(X-\xi,y;t)-2t(\xi^2+t^2)^{-1-\alpha/2}]
 \,\dd \xi\,\dd t .
\]
The subtracted term is independent of the target. Thus the derivative
of the left-hand side along \((X,y)=(-pr,r)\) at \(r=1\) is \(I(p)\).
Since \(P^{(\phi)}\) is homogeneous of degree \(2-\alpha\),
\eqref{ep:cone-angle} gives
\begin{equation}\label{mx:cone}
 I(p)=\frac{(1-\alpha)P^{(\phi)}(-p,1)}{\alpha c_\alpha}
 =\frac{2(1-\alpha)}{\alpha(2-\alpha)}h_\alpha(\phi),
 \qquad \cot\phi=p .
\end{equation}
But \(p\le\cot\phi_\alpha\) implies \(\phi\ge\phi_\alpha\).
By Lemma~\ref{ep:angle-unique}, \(I(p)\le0\), a contradiction.
This proves \eqref{mx:slope}.

For Step~4 we need a lower bound on \(\cot\phi_\alpha\). Set
\begin{equation}\label{def:T}
 T:=\frac{2}{2-\alpha}\int_0^{\pi/2}\sin^\alpha z\,\dd z .
\end{equation}
As \(p\downarrow0\), we have \(\phi\uparrow\pi/2\).
By \eqref{mx:cone}, \eqref{def:h-alpha} and \eqref{ep:J-explicit},
\[
 I(0)=\frac{2(1-\alpha)}{\alpha(2-\alpha)}
 h_\alpha(\pi/2)
 =-\frac{2}{2-\alpha}\int_0^{\pi/2}\sin^\alpha z\,\dd z
 =-T .
\]
Moreover, \(I(\cot\phi_\alpha)=0\) by \eqref{mx:cone}
and Lemma~\ref{ep:angle-unique}. For \(s=\cot\phi\),
\eqref{ep:normalized-H-derivative} and \eqref{ep:J-explicit} give
\begin{equation}\label{mx:angle}
 \frac{\alpha I'(s)}{2}
 =\frac{1}{(1+s^2)^{1+\alpha/2}}
 \left[\frac{1-s^2}{1+s^2}
 +\alpha\left(\frac{2s}{1+s^2}\right)^{1-\alpha}
       \int_0^{2\arctan s}\sin^\alpha z\,\dd z\right].
\end{equation}
Using \(\sin z\le z\) and \(\arctan s\le s\), we bound the second
term in brackets by \(4\alpha s^2/(1+\alpha)\le2s^2\). For
\(0\le s\le1\) the bracket is therefore at most \(1+s^2\), so
\(\alpha I'(s)/2\le1\). Integrating from \(0\) to \(\cot\phi_\alpha\), we obtain
\[
 \cot\phi_\alpha\ge\alpha T/2\qquad\text{whenever } \cot\phi_\alpha\le1.
\]

\smallskip
\noindent\textit{Step~3. Positivity of \(\partial_y K_+\)
and the case \(t<y\).}
We first prove that \(\partial_y K_+>0\). For \(d=l(y)+l(t)\),
differentiating the angular representation
of \(K\) in \eqref{mx:kernel} gives
\begin{equation}\label{mx:Kplus-derivative}
 \partial_y K_+(y,t)=(2+\alpha)t\int_{-1}^1
 \frac{-d\,l'(y)-y+tz}
 {(d^2+y^2+t^2-2ytz)^{2+\alpha/2}}\,\dd z>0 .
\end{equation}
Indeed, \(-d\,l'(y)>-l(y)l'(y)>y\) by \eqref{mx:rad}.
The term involving \(tz\) also has positive integral,
since for \(0<z<1\) the denominator is smaller at \(z\)
than at \(-z\).

For \(t<y\), we must show that the decrease in \(K_-\)
outweighs the increase in \(K_+\). Since \(l(y)^2+y^2\)
is strictly decreasing by \eqref{mx:rad}, the two horizontal
distances satisfy
\[
 [l(t)-l(y)][l(t)+l(y)]
 =l(t)^2-l(y)^2>y^2-t^2 .
\] 
Since \(y-tz\ge y-t>0\) for \(-1\le z\le1\), the angular
representation in \eqref{mx:kernel} gives \(K_y(d,y;t)<0\).
By evenness of \(K\) in \(d\), we may write
\[
 K_\pm(y,t)=K(l(t)\pm l(y),y;t).
\]
Differentiating in \(y\) and dropping the two negative terms
involving \(K_y\), we obtain
\[
 \partial_y(K_-+K_+)(y,t)
 <-l'(y)\bigl[K_d(l(t)-l(y),y;t)
             -K_d(l(t)+l(y),y;t)\bigr].
\]
Since \(l'(y)<0\) by \eqref{mx:slope}, it suffices to show that
\[
 -\frac{y}{2+\alpha}K_d(d,y;t)
 =d\int_{y-t}^{y+t}
   \frac{r\,\dd r}{(d^2+r^2)^{2+\alpha/2}}
\]
takes a larger value at \(d=l(t)-l(y)\) than at
\(d=l(t)+l(y)\).

For \(\alpha=0\), direct integration of the above integral gives
$\frac{2yt}{d[(d+\frac{y^2-t^2}{d})^2+4t^2]}$.
The denominator is larger at the larger distance, since
\[
 \left[d+\frac{y^2-t^2}{d}\right]_{d=l(t)-l(y)}^{d=l(t)+l(y)}
 =2l(y)\left(1-\frac{y^2-t^2}{l(t)^2-l(y)^2}\right)>0 .
\]

For \(\alpha>0\), the ratio of the above integral to its value
at \(\alpha=0\) is
$\frac{\int_{y-t}^{y+t}
       (d^2+r^2)^{-2-\alpha/2}r\,\dd r}
      {\int_{y-t}^{y+t}
       (d^2+r^2)^{-2}r\,\dd r}$.
Putting \(s=(d^2+r^2)^{-1}\), we see that this ratio is $\big(\frac1{d^2+(y-t)^2}-\frac1{d^2+(y+t)^2}\big)^{-1}
\int_{\frac1{d^2+(y+t)^2}}^{\frac1{d^2+(y-t)^2}}
s^{\alpha/2}\,\mathrm ds$, which is just the average of \(s^{\alpha/2}\) over the interval
$[\frac1{d^2+(y+t)^2},\frac1{d^2+(y-t)^2}]$.
As \(d\) decreases, both endpoints move to the right.
Since \(s^{\alpha/2}\) is strictly increasing, its average
over the interval also increases, as is seen by rescaling
the interval to \([0,1]\).
This proves
\[
 \partial_y(K_-+K_+)(y,t)<0\qquad(t<y).
\] 

\smallskip
\noindent\textit{Step~4. Reduction of the case \(t>y\)
to slope estimates.}
It remains to prove the second inequality in \eqref{mx:order}
for \(t>y\). Since \(\partial_y K_+>0\), it suffices to show
that \(\partial_y K_->0\).
Suppose to the contrary that \(\partial_y K_-\le0\) at some such pair.
As in Step~2, dilate the patch so that the target has
height \(1\), and write \(x=l(1)\) and \(p=-l'(1)\).
The two points are then \((x,1)\) and \((x-c,t)\), where
\[
 c=x-l(t)>0,\qquad 1<t<f(0).
\]
Here \(c\) is their horizontal separation.

Arguing as in \eqref{mx:Kplus-derivative}, we obtain
\begin{equation}\label{ineq:K-}
 0\ge\frac{\partial_y K_-(1,t)}{(2+\alpha)t}
 =\int_{-1}^1
 \frac{pc-1+tz}{(c^2+1+t^2-2tz)^{2+\alpha/2}}\,\dd z .
\end{equation}
To express the weight in terms of a single parameter,
choose \(0<q<1/t\) such that
\[
 c^2=\frac{(t-q)(1-tq)}q,\qquad
 c^2+1+t^2-2tz=\frac tq(1-2qz+q^2).
\]
Such a \(q\) exists and is unique since the right-hand side
of the first identity decreases from infinity to zero as
\(q\) increases from \(0\) to \(1/t\).

For \(0<q<1\), let
\[
 \mu_\alpha(q):=
 \frac{\int_{-1}^1
 \frac{z\,\dd z}{(1-2qz+q^2)^{2+\alpha/2}}}
 {\int_{-1}^1
 \frac{\dd z}{(1-2qz+q^2)^{2+\alpha/2}}}
\]
be the weighted mean of \(z\) on \([-1,1]\).
The preceding integral inequality \eqref{ineq:K-} is then equivalent to
\[
 pc-1+t\mu_\alpha(q)\le0.
\]
Together with \eqref{mx:slope}, this gives
\begin{equation}\label{mx:bad}
 \cot\phi_\alpha<p\le\frac{1-t\mu_\alpha(q)}c .
\end{equation}

Thus the failure of the desired monotonicity imposes an
upper bound on the inverse slope \(p\). To make this bound
quantitative, we need a lower bound for the weighted mean
\(\mu_\alpha(q)\). We claim that
\begin{equation}\label{mx:mean}
 \mu_\alpha(q)\ge q+
 \frac{(1+\alpha)q(1-q^2)}{3+\alpha q^2}
 \ge q+\frac{q(1-q)(1+q+\alpha)}3 .
\end{equation}
To see this, set
$s=\frac{1-q^2}{\sqrt{1-2qz+q^2}}$.
As \(z\) increases from \(-1\) to \(1\), \(s\) increases
from \(1-q\) to \(1+q\), and the weighted measure becomes
a constant multiple of \(s^{1+\alpha}\,\dd s\). Thus
\[
 \begin{aligned}
 \frac{2q(\mu_\alpha(q)-q)}{1-q^2}
 =\frac{\int_{1-q}^{1+q}
        (s^2-1+q^2)s^{\alpha-1}\,\dd s}
       {\int_{1-q}^{1+q}
        s^{1+\alpha}\,\dd s}=(1+\alpha)
   \frac{\int_{1-q}^{1+q}
        [q^2-(s-1)^2]s^{\alpha-1}\,\dd s}
        {\int_{1-q}^{1+q}
        s^{1+\alpha}\,\dd s}.
 \end{aligned}
\]
The last equality follows by integrating the derivative of
\([q^2-(s-1)^2]s^\alpha\), whose boundary values vanish.
By symmetry about \(1\) and convexity of \(s^{\alpha-1}\),
\[
 \int_{1-q}^{1+q}[q^2-(s-1)^2]s^{\alpha-1}\,\dd s
 \ge\int_{1-q}^{1+q}[q^2-(s-1)^2]\,\dd s
 =\frac{4q^3}{3}.
\]
Since \(s^\alpha\le1+\alpha(s-1)\), we also have
\[
 \int_{1-q}^{1+q}s^{1+\alpha}\,\dd s
 \le\int_{1-q}^{1+q}s[1+\alpha(s-1)]\,\dd s
 =2q\left(1+\frac{\alpha q^2}{3}\right).
\]
This proves the first inequality in \eqref{mx:mean}.
The second reduces to \(q(1+q+\alpha)\le3\).

We use \eqref{mx:mean} twice. First, since \(1/t>\mu_\alpha(q)\),
we have \(1/t-q>q(1-q^2)/3\). Both \(1-q^2\) and \(1-q/t\) exceed
\(1-t^{-2}\). This gives the separation needed in Step~6,
\begin{equation}\label{mx:distance}
 (c/t)^2=(1/t-q)(1-q/t)/q>(1-t^{-2})^2/3 .
\end{equation}
Second, \(c\ge(1-tq)/\sqrt q\) and \(t(1-q)\ge1-tq\), so
\eqref{mx:bad} and \eqref{mx:mean} give
\begin{equation}\label{mx:slope-upper}
 p\le\sqrt q\left(1-\frac{q(1+q+\alpha)}3\right)
 \le\sqrt q\left(\frac{13}{12}-\frac{2+\alpha}3q\right)
 \le\sqrt{\frac{2197}{3888(2+\alpha)}}<\frac8{15}.
\end{equation}
Here we used \(q^2\ge q-1/4\) and maximized the cubic in \(\sqrt q\).

Since \(\cot\phi_\alpha<p<1\), Step~2 gives \(p>\alpha T/2\). To compare
the two bounds, we use
\begin{equation}\label{mx:T}
 T\ge\frac{17+4\alpha}{12}.
\end{equation}
Indeed, substitute \(r=\sin z\) and separate the integral of
\(r^\alpha\). Since \(r^\alpha\ge r[1-(1-\alpha)\log r]\), we get
\[
 \begin{aligned}
 (2-\alpha)T
 =\frac{2}{1+\alpha}
   +2\int_0^1 r^\alpha\left(\frac1{\sqrt{1-r^2}}-1\right)\dd r 
   \ge\frac{2}{1+\alpha}+1+(1-\alpha)(3/2-2\log2).
 \end{aligned}
\]
Here \(\int_0^1 r\log r/\sqrt{1-r^2}\,\dd r=\log2-1\).
Using \(\log2<7/10\) and \((1+\alpha)(2-\alpha)\le9/4\), we find
\[
 T\ge\frac89+\frac{11-\alpha}{10(2-\alpha)}
 \ge\frac{17+4\alpha}{12},
\]
where the last inequality reduces to \(60\alpha^2-43\alpha+8>0\).

If \(\alpha\ge3/5\), \eqref{mx:slope-upper} and
\eqref{mx:T} give
\[
 p\le\sqrt{\frac{2197}{3888(2+\alpha)}}
 <\frac{12}{25}
 <\frac{\alpha(17+4\alpha)}{24}
 \le\frac{\alpha T}{2},
\]
contradicting the lower bound from Step~2.

\smallskip
\noindent\emph{The case \(0<\alpha<3/5\).}
The lower bound \(\alpha T/2\) degenerates as \(\alpha\downarrow0\).
We therefore seek a stronger lower bound for \(p\) by using
the fact that \(P\) is constant along the free arc.
By \eqref{mx:level},
\[
 p=-l'(1)=\frac{-P_y(x,1)}{-P_x(x,1)}.
\]
In Step~5 we estimate the numerator from below.
In Step~6 we use the level set identity
\(P(x,1)=P(x-c,t)\) to estimate the denominator from above.
Together with \eqref{mx:bad}, these estimates give
\begin{equation}\label{mx:slope-bounds}
 \frac{99-49\alpha}
 {2(64-20\alpha)t+(420-125\alpha)(t-1)/c}
 <p\le\frac{1-t\mu_\alpha(q)}{c}.
\end{equation}
In Step~7 we show that these bounds are incompatible.

\smallskip
\noindent\textit{Step~5. A lower bound for \(-P_y(x,1)\).}
Keeping \(t\) fixed, we write \((\xi,\tau)\) for the
integration variables in \eqref{def:Pxy} and set
\(d=x-\xi\). We claim that
\begin{equation}\label{mx:vert}
 \frac{1-\alpha}{T}(-P_y(x,1))>\frac{99-49\alpha}{100}.
\end{equation}
By \eqref{def:Pxy},
\[
 -P_y(x,1)=\int_0^{f(0)}\int_{x-l(\tau)}^{x+l(\tau)}
 (-K_y)(d,1;\tau)\,\dd d\,\dd\tau .
\]
We compare this integral with the one over the quadrant
\(d,\tau>0\). Recall from Step~2 that
\[
 I(s)=\int_0^\infty\int_{s(\tau-1)}^\infty
 (K_y-sK_d)(d,1;\tau)\,\dd d\,\dd\tau .
\]
As \(s\downarrow0\), the domain of integration tends to
the quadrant \(d,\tau>0\). Since \(I(0)=-T\) with $T$ defined by \eqref{def:T}, dominated
convergence gives
\begin{equation}\label{mx:strip}
 \int_0^\infty\int_0^\infty
 (-K_y)(d,1;\tau)\,\dd d\,\dd\tau
 =-I(0)=T .
\end{equation}
At \(\tau=1\), the horizontal section in the \(d\)-variable
is \([x-l(1),x+l(1)]=[0,2x]\), since \(x=l(1)\).
We compare the sections above and below this height
separately (see Figure~\ref{fig:mx-sections}).

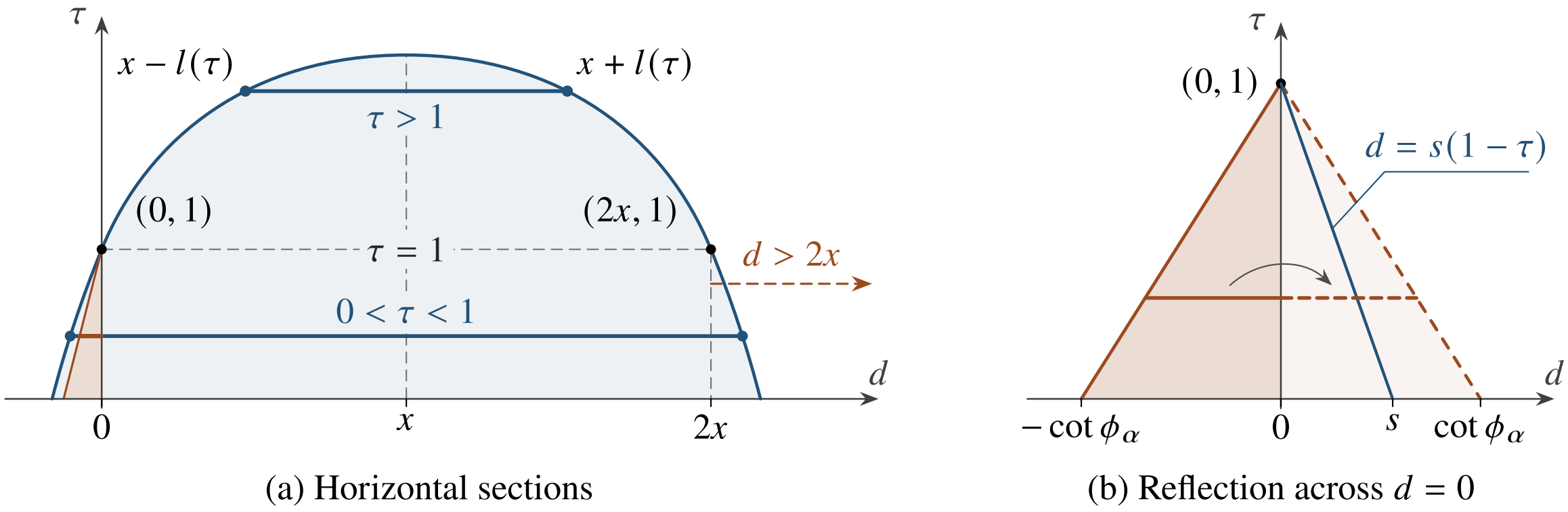
\begin{figure}[htbp]
\centering
\begin{tikzpicture}[>=Stealth,line cap=round,line join=round,font=\small]
 \definecolor{upperphase}{RGB}{34,82,121}
 \definecolor{lowerphase}{RGB}{157,74,31}
 \tikzset{axis/.style={->,black!75,line width=.48pt},
          guide/.style={black!55,thin,densely dashed},
          sectionline/.style={upperphase,line width=1.05pt}}
 \begin{scope}[x=1.24cm,y=1.46cm]
  \def\mxoutline{(-.39,0) .. controls (-.29,.33333) and (-.16,.66667) .. (0,1)
      .. controls (.36,1.75) and (1.18,2.3) .. (2.4,2.3)
      .. controls (3.62,2.3) and (4.44,1.75) .. (4.8,1)
      .. controls (4.96,.66667) and (5.09,.33333) .. (5.19,0)}
  \fill[upperphase!8] \mxoutline -- cycle;
  \fill[lowerphase!19] (0,1)--(-.30,0)--(0,0)--cycle;
  \draw[guide] (2.4,0)--(2.4,2.3);
  \draw[guide] (0,1)--(4.8,1)
    node[midway,fill=upperphase!8,text=black!85,inner sep=2pt] {\(\tau=1\)}
    --(4.8,0);
  \draw[upperphase,line width=.88pt] \mxoutline;
  \draw[lowerphase,semithick] (0,1)--(-.30,0);
  \draw[axis] (-.76,0)--(6.12,0) node[above] {\(d\)};
  \draw[axis] (0,-.06)--(0,2.56) node[left] {\(\tau\)};
  \foreach \x/\lab in {0/0,2.4/x,4.8/2x}{
   \draw[thin] (\x,0)--++(0,-.05) node[below,inner sep=2pt] {\(\lab\)};}
  \fill (0,1) circle (1.4pt)
    node[above right=2pt,xshift=3pt] {\((0,1)\)};
  \fill (4.8,1) circle (1.4pt)
    node[above left=2pt,xshift=-3pt] {\((2x,1)\)};
  \draw[sectionline] (1.13184,2.0584)--(3.66816,2.0584)
    node[midway,below=1pt,fill=upperphase!8,inner sep=2pt] {\(\tau>1\)};
  \fill[upperphase] (1.13184,2.0584) circle (1.55pt)
    node[above left=1pt,black,inner sep=1.6pt] {\(x-l(\tau)\)};
  \fill[upperphase] (3.66816,2.0584) circle (1.55pt)
    node[above right=1pt,black,inner sep=1.6pt] {\(x+l(\tau)\)};
  \draw[sectionline] (-.248124,.42)--(5.048124,.42)
    node[midway,above=1pt,fill=upperphase!8,inner sep=2pt] {\(0<\tau<1\)};
  \fill[upperphase] (-.248124,.42) circle (1.5pt);
  \fill[upperphase] (5.048124,.42) circle (1.5pt);
  \draw[lowerphase,very thick] (-.174,.42)--(0,.42);
  \draw[lowerphase,densely dashed,semithick,->] (4.8,.77)--(6.07,.77)
    node[midway,above=1pt] {\(d>2x\)};
  \node at (2.58,-.61) {(a) Horizontal sections};
 \end{scope}
 \begin{scope}[shift={(11.52cm,0)},x=1.95cm,y=3.08cm]
  \fill[lowerphase!19] (0,1)--(-1,0)--(0,0)--cycle;
  \fill[lowerphase!6] (0,1)--(1,0)--(0,0)--cycle;
  \draw[lowerphase,line width=.9pt] (-1,0)--(0,1);
  \draw[lowerphase,dashed,line width=.9pt] (0,1)--(1,0);
  \draw[axis] (-1.27,0)--(1.37,0) node[above] {\(d\)};
  \draw[axis] (0,-.03)--(0,1.195) node[left] {\(\tau\)};
  \fill (0,1) circle (1.4pt) node[left=2pt] {\((0,1)\)};
  \draw[upperphase,line width=.82pt] (0,1)--(.56,0);
  \draw[upperphase,thin] (.2576,.54)--(.52,.72)--(1.24,.72)
    node[midway,above,inner sep=2pt] {\(d=s(1-\tau)\)};
  \draw[lowerphase,line width=1pt] (-.68,.32)--(0,.32);
  \draw[lowerphase,line width=1pt,densely dashed] (0,.32)--(.68,.32);
  \draw[black!70,thin,->] (-.255,.36) to[bend left=43] (.255,.36);
  \foreach \x/\lab in {-1/{-\cot\phi_\alpha},0/0,.56/s,1/{\cot\phi_\alpha}}{
   \draw[thin] (\x,0)--++(0,-.024) node[below,inner sep=2pt] {\(\lab\)};}
  \node at (0,-.289) {(b) Reflection across \(d=0\)};
 \end{scope}
\end{tikzpicture}
\caption{Step~5 in the \((d,\tau)\)-plane (schematic).
Under the change of variables \(d=x-\xi\), the point \((x,1)\)
on the free arc corresponds to \((0,1)\).
For \(0<\tau<1\), the tail \(d>2x\) gives an upper bound for
the loss and the reflected triangle a lower bound for the gain.}
\label{fig:mx-sections}
\end{figure}

\smallskip
\noindent\emph{Horizontal sections above the target point.}
For \(1<\tau<f(0)\), the horizontal section at height \(\tau\)
corresponds to the interval \([x-l(\tau),x+l(\tau)]\) in \(d\).
For \(1<\tau<f(0)\), we claim that the contribution from the
actual section is no smaller than that from the reference half-line (see~\cite[(A.10)]{QSWrigidity}
for the Euler case):
\begin{equation}\label{eq:compa-above-target}
 \int_{x-l(\tau)}^{x+l(\tau)}(-K_y)(d,1;\tau)\,\dd d
 \ge \int_0^\infty(-K_y)(d,1;\tau)\,\dd d .
\end{equation}

Integrating \eqref{mx:prim} gives
\[
 \int_{x-l(\tau)}^{x+l(\tau)}(-K_y)(d,1;\tau)\,\dd d
 =-\bigl[dJ(d;\tau)\bigr]_{x-l(\tau)}^{x+l(\tau)}
 -\alpha\int_{x-l(\tau)}^{x+l(\tau)}J(d;\tau)\,\dd d .
\]
Since \(dJ(d;\tau)\) vanishes at zero and at infinity,
\[
 \int_0^\infty(-K_y)(d,1;\tau)\,\dd d
 =-\alpha\int_0^\infty J(d;\tau)\,\dd d<0 .
\]
As \(J>0\), the integral term on the right-hand side of the
first identity is no smaller than the integral over the reference half-line above.
Thus it remains to show that the boundary term is nonnegative, i.e.,
\begin{equation}\label{mx:J-comparison}
 (x-l(\tau))J(x-l(\tau);\tau)
 \ge (x+l(\tau))J(x+l(\tau);\tau),
\end{equation}
where $J$ is defined by \eqref{mx:prim}.
For \(\tau\ge f(0)\), the comparison is immediate since
the horizontal section is empty.

We first compare the two endpoints for the Euler kernel
(see~\cite[(A.10)]{QSWrigidity}). For \(d>0\),
direct integration gives
$\int_{\tau-1}^{\tau+1}\frac{d\,\dd r}{d^2+r^2}
 =\arctan\!(\frac{2}{d+(\tau^2-1)/d})$.
Since \(x=l(1)\), \eqref{mx:rad} gives
\(x^2-l(\tau)^2>\tau^2-1\). Thus
$\big[d+\frac{\tau^2-1}{d}\big]_{d=x-l(\tau)}^{d=x+l(\tau)}
 =2l(\tau)\big(1-\frac{\tau^2-1}{x^2-l(\tau)^2}\big)>0 $.
The integral is therefore larger at the left endpoint.

We shall use the following elementary observation.
Let \(F\) be a continuous decreasing function on
\([\tau-1,\tau+1]\). Multiplying a positive weight by
a positive decreasing function \(g\) can only increase
the weighted mean of \(F\).
Indeed, by continuity, we may choose \(r_0\) such that
\(F(r_0)\) equals the original weighted mean of \(F\).
Since both \(F\) and \(g\) are decreasing, we have
$[F(r)-F(r_0)][g(r)-g(r_0)]\ge0$,
or equivalently,
\[
 [F(r)-F(r_0)]g(r)
 \ge [F(r)-F(r_0)]g(r_0).
\]
Integrating against the original weight gives zero on
the right. Hence the new weighted mean of \(F\) is at
least \(F(r_0)\).

Raising the exponent in the denominator from \(1\) to
\(1+\alpha/2\) multiplies the integral by
$\frac{\int_{\tau-1}^{\tau+1}
       (d^2+r^2)^{-1-\alpha/2}\,\dd r}
      {\int_{\tau-1}^{\tau+1}
       (d^2+r^2)^{-1}\,\dd r}$.
This is the mean of \((d^2+r^2)^{-\alpha/2}\) with weight
\((d^2+r^2)^{-1}\). Passing from the right endpoint to
the left increases the function being averaged and
multiplies the weight by the decreasing function
$\frac{(x+l(\tau))^2+r^2}{(x-l(\tau))^2+r^2}$.
Both changes increase the mean. Consequently,
\[
 \int_{\tau-1}^{\tau+1}
 \frac{d\,\dd r}{(d^2+r^2)^{1+\alpha/2}}
\]
is also larger at \(d=x-l(\tau)\) than at \(d=x+l(\tau)\).

Finally, putting \(r=\tau+z\) in \eqref{mx:prim}, we obtain
\[
 dJ(d;\tau)=\int_{\tau-1}^{\tau+1}
 \frac{d(\tau-r)}{(d^2+r^2)^{1+\alpha/2}}\,\dd r .
\]
This is the preceding integral multiplied by the mean
of \(\tau-r\) with weight \((d^2+r^2)^{-1-\alpha/2}\).
This mean is positive by \eqref{mx:prim} and is again
larger at the left endpoint by the same observation,
since \(\tau-r\) is decreasing in \(r\).
This proves \eqref{mx:J-comparison}.

\smallskip
\noindent\emph{Horizontal sections below the target point.}
By \eqref{mx:strip} and \eqref{eq:compa-above-target},
the contribution from \(\tau>1\) to the difference
\(-P_y(x,1)-T\) is nonnegative. For \(0<\tau<1\), we have
\(l(\tau)>l(1)=x\), and \(-K_y(d,1;\tau)\) is even and
positive in \(d\) by \eqref{mx:kernel}. Thus, suppressing
the arguments of \(K_y\), we obtain
\[
 \begin{aligned}
 -P_y(x,1)-T
 &\ge\int_0^1\left[
 \int_{x-l(\tau)}^{x+l(\tau)}(-K_y)\,\dd d
 -\int_0^\infty(-K_y)\,\dd d
 \right]\dd\tau\\
 &=\int_0^1\left[
 \int_0^{l(\tau)-x}(-K_y)\,\dd d
 -\int_{x+l(\tau)}^\infty(-K_y)\,\dd d
 \right]\dd\tau .
 \end{aligned}
\]
Integrating \eqref{mx:slope} gives
\[
 l(\tau)-x
 =\int_\tau^1(-l'(y))\,\dd y
 >(1-\tau)\cot\phi_\alpha .
\]
Since \(x+l(\tau)>2x\), we conclude that
\begin{equation}\label{mx:gain-loss}
 \begin{aligned}
 -P_y(x,1)\ge{}T
 +\underbrace{\int_0^1\int_0^{(1-\tau)\cot\phi_\alpha}
 (-K_y)(d,1;\tau)\,\dd d\,\dd\tau}_{\text{gain}} -\underbrace{\int_0^1\int_{2x}^\infty
 (-K_y)(d,1;\tau)\,\dd d\,\dd\tau}_{\text{loss}}.
 \end{aligned}
\end{equation}
The two regions of integration are illustrated in
Figure~\ref{fig:mx-sections}.
To prove \eqref{mx:vert}, it therefore suffices to show
that the loss is less than \(T/100\) and the gain is
at least \(\alpha T/[2(1-\alpha)]\).

We first estimate the loss. Differentiating the angular
representation in \eqref{mx:kernel} gives, for \(d>0\),
\[
 \begin{aligned}
 -K_y(d,1;\tau)
 &=(2+\alpha)\tau\int_{-1}^1
 \frac{1-\tau z}
 {(d^2+1+\tau^2-2\tau z)^{2+\alpha/2}}\,\dd z\le 2(2+\alpha)\tau d^{-4-\alpha}.
 \end{aligned}
\]
Since \(px>1\) by \eqref{mx:rad} and \(p<8/15\) by
\eqref{mx:slope-upper}, we obtain
\[
 \begin{aligned}
 \int_0^1\int_{2x}^\infty
 (-K_y)(d,1;\tau)\,\dd d\,\dd\tau
 \le\frac{2+\alpha}{3+\alpha}(2x)^{-3-\alpha}<\frac{13}{18}\left(\frac4{15}\right)^3
 <\frac{T}{100},
 \end{aligned}
\]
where we used \(\alpha<3/5\) and \eqref{mx:T}.

To estimate the gain, we integrate along the line
segments \(d=s(1-\tau)\) issuing from \((0,1)\), with
\(0<s<\cot\phi_\alpha\), as shown in
Figure~\ref{fig:mx-sections}(b).
Recall from Step~2 that
\[
 \int_0^{\cot\phi_\alpha}I'(s)\,\dd s
 =I(\cot\phi_\alpha)-I(0)=T.
\]
This suggests comparing the contribution along each
segment with \(I'(s)\) in \eqref{mx:angle}.

In the following calculation, \(K\) and its partial derivatives
are evaluated at \((s(1-\tau),1;\tau)\).
By the chain rule and the homogeneity of \(K\),
\[
 \begin{aligned}
 (1-\tau)\frac{\dd}{\dd\tau}K(s(1-\tau),1;\tau)
 &=-dK_d+(1-\tau)K_\tau =(1+\alpha)K+K_y+K_\tau .
 \end{aligned}
\]
On the other hand, differentiating the radial representation
in \eqref{mx:kernel} gives
\[
 K_\tau-K_y
 =K+\frac{2(1-\tau)}
 {(d^2+(1-\tau)^2)^{1+\alpha/2}} .
\]
Eliminating \(K_\tau\) and using \(d=s(1-\tau)\), we find
\[
 \begin{aligned}
 (1-\tau)(-K_y)
 =\frac{(1-\tau)^{-\alpha}}
         {(1+s^2)^{1+\alpha/2}}
   +\frac{\alpha}{2}(1-\tau)K-\frac12\frac{\dd}{\dd\tau}
 \bigl[(1-\tau)^2K(s(1-\tau),1;\tau)\bigr].
 \end{aligned}
\]
The boundary term vanishes at both endpoints, since \(K=0\)
at \(\tau=0\) and \(K=O((1-\tau)^{-\alpha})\) as
\(\tau\uparrow1\).
Integrating in \(\tau\) and dropping the positive term
involving \(K\), we obtain
\begin{equation}\label{mx:gain}
 \begin{aligned}
 &(1-\alpha)\int_0^1
 (1-\tau)(-K_y)(s(1-\tau),1;\tau)\,\dd\tau \ge\frac{1}{(1+s^2)^{1+\alpha/2}}
 \ge\frac{\alpha}{2}I'(s).
 \end{aligned}
\end{equation}
For the last inequality, recall from \eqref{mx:bad} and
\eqref{mx:slope-upper} that
\(s<\cot\phi_\alpha<p<8/15\).
Since \(s^2<1/3\) and \(\alpha<3/5\), the estimate following
\eqref{mx:angle} bounds the bracket there by
$1-\frac{2s^2}{1+s^2}+\frac{4\alpha s^2}{1+\alpha} \le1 $.

Since \(1-\tau\) is the Jacobian of the change of
variables \(d=s(1-\tau)\), integrating \eqref{mx:gain}
in \(s\) from \(0\) to \(\cot\phi_\alpha\) gives
\[
 \begin{aligned}
 &\int_0^1\int_0^{(1-\tau)\cot\phi_\alpha}
 (-K_y)(d,1;\tau)\,\dd d\,\dd\tau\ge\frac{\alpha}{2(1-\alpha)}
 \bigl[I(\cot\phi_\alpha)-I(0)\bigr]
 =\frac{\alpha T}{2(1-\alpha)} .
 \end{aligned}
\]
Substituting the two bounds into \eqref{mx:gain-loss},
we obtain
\[
 \frac{1-\alpha}{T}(-P_y(x,1))
 >(1-\alpha)\left(1-\frac1{100}\right)+\frac{\alpha}{2}
 =\frac{99-49\alpha}{100}.
\]
This proves \eqref{mx:vert}.

\smallskip
\noindent\textit{Step~6. An upper bound for \(-P_x(x,1)\).}
Since \(x=l(1)\) and \(x-c=l(t)\), the boundary level
condition \eqref{mx:level} gives
\[
 P(x,1)=P(x-c,t).
\]
Write \(P=P_{>t}+P_{<t}\), where \(P_{>t}\) and \(P_{<t}\)
denote the contributions to \eqref{def:Pxy} from the
horizontal sections above and below height \(t\), respectively.
We claim that
\begin{equation}\label{mx:comparison}
 \begin{aligned}
 \frac c2\bigl(-\partial_xP_{>t}(x,1)\bigr)
 &\le P_{>t}(x-c,t)-P_{>t}(x,1)\\
 &=P_{<t}(x,1)-P_{<t}(x-c,t) \le\frac{T(2-\alpha^2)}{1-\alpha}(t-1).
 \end{aligned}
\end{equation}
The equality follows from the boundary level condition.
We prove the first inequality by a pointwise comparison
of the kernel for \(\tau>t\), and the last by estimating
the change in \(P_{<t}\) along a horizontal and a vertical
segment. The two paths are illustrated in
Figure~\ref{fig:mx-paths}.

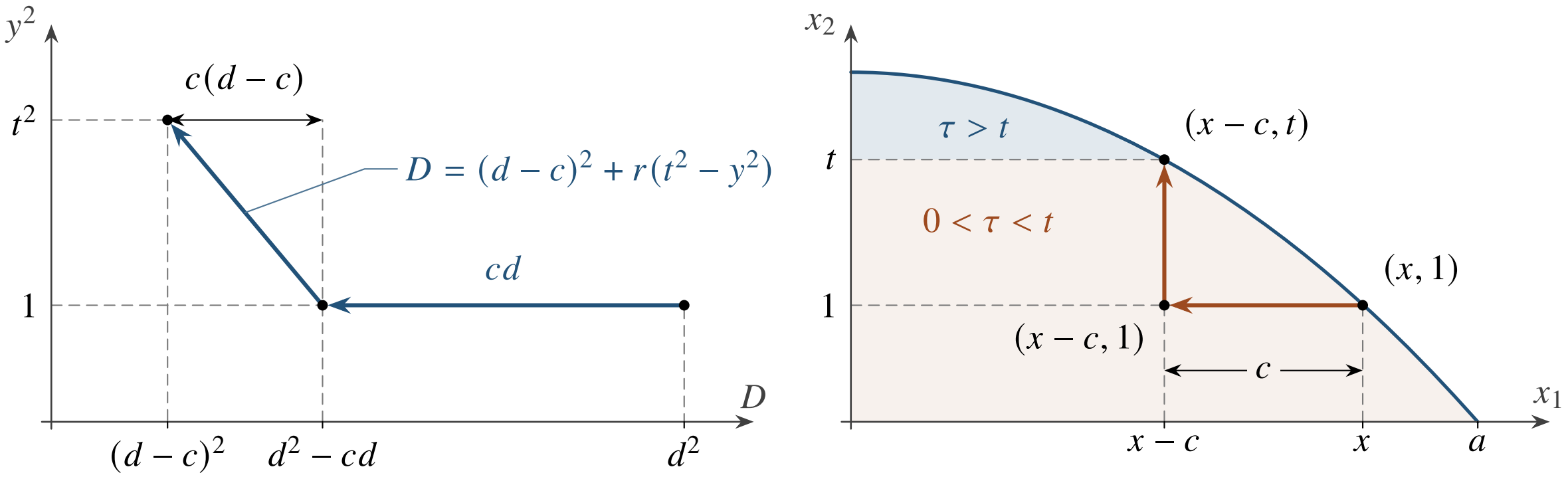
\begin{figure}[htbp]
\centering
\begin{tikzpicture}[>=Stealth,line cap=round,line join=round,font=\small]
 \definecolor{seaBlue}{RGB}{34,82,121}
 \definecolor{burntUmber}{RGB}{157,74,31}
 \tikzset{coordaxis/.style={->,black!75,line width=.5pt},
          guide/.style={black!52,thin,densely dashed},
          travel/.style={-{Stealth[length=2.3mm,width=1.65mm]},line width=1.15pt,
                         shorten <=1.4pt,shorten >=1.4pt}}
 \begin{scope}[x=1.05cm,y=1.16cm]
  \pgfmathsetmacro{\first}{6*9/49}
  \pgfmathsetmacro{\second}{6*3/7}
  \draw[guide] (0,2.59)--(\first,2.59)--(\first,0);
  \draw[guide] (0,1)--(6,1)--(6,0);
  \draw[guide] (\second,0)--(\second,2.59);
  \draw[coordaxis] (-.09,0)--(6.66,0) node[above] {\(D\)};
  \draw[coordaxis] (0,-.06)--(0,3.41) node[left] {\(y^2\)};
  \node[left] at (0,2.59) {\(t^2\)};
  \node[left] at (0,1) {\(1\)};
  \draw[seaBlue,travel] (6,1)--(\second,1) node[midway,above=3pt] {\(cd\)};
  \draw[seaBlue,travel] (\second,1)--(\first,2.59);
  \draw[<->,thin] (\first,2.59)--(\second,2.59)
    node[midway,above=3pt] {\(c(d-c)\)};
  \draw[seaBlue!80,thin] ({(\first+\second)/2},1.795)--(2.97,2.17)--(3.28,2.17);
  \node[anchor=west,inner sep=1pt,text=seaBlue] at (3.31,2.17)
       {\(D=(d-c)^2+r(t^2-y^2)\)};
  \foreach \X/\lbl in {\first/{(d-c)^2},\second/{d^2-cd},6/{d^2}}
    \draw[thin] (\X,0)--++(0,-.052) node[below,inner sep=2pt] {\(\lbl\)};
  \foreach \X/\Y in {\first/2.59,\second/1,6/1}
    \fill[black] (\X,\Y) circle[radius=1.5pt];
  \node at (3.24,-.76) {(a) The path for \(\tau>t\) in squared coordinates};
 \end{scope}
 \begin{scope}[shift={(7.96cm,0)},x=1.04cm,y=1.16cm]
  \pgfmathsetmacro{\xx}{sqrt(24)}
  \def\outline{(0,0)--(0,3) parabola (6,0)--cycle}
  \begin{scope}
   \clip \outline;
   \fill[burntUmber!8] (0,0) rectangle (6,2.25);
   \fill[seaBlue!13] (0,2.25) rectangle (6,3);
  \end{scope}
  \draw[guide] (0,2.25)--(3,2.25)--(3,0);
  \draw[guide] (0,1)--(\xx,1)--(\xx,0);
  \draw[seaBlue,line width=.96pt] (0,3) parabola (6,0);
  \draw[coordaxis] (-.09,0)--(6.69,0) node[above] {\(x_1\)};
  \draw[coordaxis] (0,-.06)--(0,3.41) node[left] {\(x_2\)};
  \node[left] at (0,2.25) {\(t\)};
  \node[left] at (0,1) {\(1\)};
  \node[above right=1.4pt] at (3,2.25) {\((x-c,t)\)};
  \node[above right=1.6pt] at (\xx,1) {\((x,1)\)};
  \node[below left=1.3pt] at (3,1) {\((x-c,1)\)};
  \node[above] at (1.18,2.32) {\color{seaBlue}\(\tau>t\)};
  \node[below] at (1.32,1.95) {\color{burntUmber}\(0<\tau<t\)};
  \draw[burntUmber,travel] (\xx,1)--(3,1);
  \draw[burntUmber,travel] (3,1)--(3,2.25);
  \draw[<->,thin] (3,.44)--node[midway,fill=burntUmber!8,inner sep=2.2pt]{\(c\)}(\xx,.44);
  \foreach \X/\lbl in {3/{x-c},\xx/{x},6/a}
    \draw[thin] (\X,0)--++(0,-.052) node[below,inner sep=2pt] {\(\lbl\)};
  \foreach \X/\Y in {3/1,3/2.25,\xx/1}
    \fill[black] (\X,\Y) circle[radius=1.5pt];
  \node at (3.19,-.76) {(b) The path for \(P_{<t}\) in physical coordinates};
 \end{scope}
\end{tikzpicture}
\caption{The two paths used in Step~6 (schematic).
In (a), \(D\) is the squared horizontal distance to a fixed
point \((\xi,\tau)\) with \(\tau>t\).
Panel (b) shows the right half of the patch.}
\label{fig:mx-paths}
\end{figure}

\smallskip
\noindent\emph{Horizontal sections above height \(t\).}
For \(\tau>t\) and \(|\xi|<l(\tau)\), we have
\[
 d=x-\xi\ge x-l(\tau)>x-l(t)=c.
\]
As the point of evaluation moves from \((x,1)\) to
\((x-c,t)\), the horizontal distance to the source
decreases from \(d\) to \(d-c\).
It therefore suffices to prove the pointwise estimate
\begin{equation}\label{mx:transport}
 K(d-c,t;\tau)-K(d,1;\tau)
 \ge-\frac c2 K_d(d,1;\tau)
 \qquad(\tau>t,\ d\ge c).
\end{equation}
For the corresponding estimate in the Euler case,
see~\cite[(A.15)]{QSWrigidity}.
We split the decrease in the squared horizontal distance as
\[
 d^2-(d-c)^2=cd+c(d-c).
\]
We use the first term to obtain the lower bound in
\eqref{mx:transport} by convexity, and the second to
compensate for the change in height from \(1\) to \(t\)
(see Figure~\ref{fig:mx-paths}(a)).

Indeed, by \eqref{mx:kernel}, \(K(d,1;\tau)\) is convex
as a function of \(d^2\). Hence
\[
 K(\sqrt{d^2-cd},1;\tau)-K(d,1;\tau)
 \ge -cd\,\frac{K_d(d,1;\tau)}{2d}
 =-\frac c2 K_d(d,1;\tau).
\]
It therefore remains to show that
\[
 K(d-c,t;\tau)\ge K(\sqrt{d^2-cd},1;\tau).
\]
To this end, we interpolate linearly in the squared
coordinates, setting
\[
 d_y^2=(d-c)^2+r(t^2-y^2),\qquad
 r=\frac{c(d-c)}{t^2-1},\qquad 1\le y\le t,
\]
with \(d_y\ge0\). Then \(d_1^2=d^2-cd\) and \(d_t=d-c\).
Since \((d_y^2)'=-2ry\), differentiating the angular
representation in \eqref{mx:kernel} gives
\[
 \frac{\dd}{\dd y}K(d_y,y;\tau)
 =(2+\alpha)\tau y\int_{-1}^1
 \frac{r-1+\tau z/y}
 {(d_y^2+y^2+\tau^2-2y\tau z)^{2+\alpha/2}}\,\dd z .
\]
We show that this derivative is nonnegative.

To use the weighted mean estimate \eqref{mx:mean} from
Step~4, we rewrite the angular weight in the same form.
For each \(y\in[1,t]\), choose \(0<w\le1\) so that
\[
 d_y^2+y^2+\tau^2-2y\tau z
 =\frac{\tau^2}{w}
 \left[1-2\frac{wy}{\tau}z+
       \left(\frac{wy}{\tau}\right)^2\right].
\]
Comparing the constant terms gives
$\frac{(1-w)^2}{w}+(1-w)\left(1-\frac{y^2}{\tau^2}\right) =\frac{d_y^2}{\tau^2}$.
Since \(y<\tau\), the left-hand side decreases strictly
from infinity to zero as \(w\) increases from zero to one.
Thus \(w\) is uniquely determined.

The derivative of \(K(d_y,y;\tau)\) now has the sign of
\(r-1+(\tau/y)\mu_\alpha(wy/\tau)\).
Since \(0<wy/\tau\le w\), \eqref{mx:mean} gives
\[
 \begin{aligned}
 r-1+\frac{\tau}{y}\mu_\alpha(wy/\tau)
 \ge r-1+w+\frac{w(1-w^2)}3 =r-(1-w)\left(1-\frac{w(1+w)}3\right).
 \end{aligned}
\]
This is nonnegative if \(1-w\le r\).

Suppose now that \(1-w>r\).
By \eqref{mx:distance},
$d-c=\frac{t^2-1}{c}r\le\sqrt3\,tr$.
Using \(t<\tau\), we obtain
\[
 \begin{aligned}
 \frac{(1-w)^2}{w}
 +(1-w)\left(1-\frac{y^2}{\tau^2}\right)
 =\frac{(d-c)^2+r(t^2-y^2)}{\tau^2} \le3r^2+r\left(1-\frac{y^2}{\tau^2}\right).
 \end{aligned}
\]
Since \(1-w>r\), it follows that
\((1-w)^2/w\le3r^2\).
The cubic estimate in \eqref{mx:slope-upper}
at \(\alpha=0\) therefore gives
\[
 \begin{aligned}
 (1-w)\left(1-\frac{w(1+w)}3\right)
 \le\sqrt{3w}\,r\left(1-\frac{w(1+w)}3\right) \le\frac{8\sqrt3}{15}\,r\le r .
 \end{aligned}
\]
Thus \(K(d_y,y;\tau)\) is nondecreasing in \(y\),
which proves \eqref{mx:transport}.
Integrating over \(t<\tau<f(0)\) and \(|\xi|<l(\tau)\),
with \(d=x-\xi\), gives the first inequality in
\eqref{mx:comparison}.

\smallskip
\noindent\emph{Horizontal sections below height \(t\).}
As shown in Figure~\ref{fig:mx-paths}(b), we move first
horizontally from \((x,1)\) to \((x-c,1)\), then
vertically to \((x-c,t)\).
The horizontal change is nonnegative after integration over each
symmetric section. At height \(1<y<t\), every section with \(y<\tau<t\)
contains \(x-c=l(t)\). Its contribution to the vertical derivative
is positive by evenness and scaling, since \eqref{mx:prim} gives
for \(s>1\) and \(R>0\)
\[
 \int_0^R K_y(d,1;s)\,\dd d
 =RJ(R;s)+\alpha\int_0^R J(d;s)\,\dd d>0 .
\]
For \(\tau<y\) we have \(K_y<0\), so extending each section to the
whole line gives a lower bound for its contribution. The radial formula
gives
\[
 \int_{\mathbb R}K(d,y;\tau)\,\dd d
 =\frac{(2-\alpha)T}{(1-\alpha)y}
 \big[(y+\tau)^{1-\alpha}-|y-\tau|^{1-\alpha}\big].
\]
Differentiating in \(y\) and integrating over \(0<\tau<y\), we find
\[
 \frac{1-\alpha}{T}\int_0^y\!\!\int_{\mathbb R}
 (-K_y)(d,y;\tau)\,\dd d\,d\tau
 =y^{-\alpha}\big[2(1-\alpha)+\alpha 2^{1-\alpha}\big]
 \le 2-\alpha^2 ,
\]
where we used \(2^{1-\alpha}\le2-\alpha\) and \(y\ge1\).
The singularity of order \(1+\alpha<2\) is integrable in the source
variables uniformly along the path. Integrating in \(y\) from \(1\) to \(t\), we obtain
\[
 P_{<t}(x,1)-P_{<t}(x-c,t)
 \le\frac{T(2-\alpha^2)}{1-\alpha}(t-1).
\]
This completes the proof of \eqref{mx:comparison}.

\smallskip
\noindent\emph{Combining the two estimates.}
By \eqref{mx:comparison},
\[
 \frac{1-\alpha}{T}
 \bigl(-\partial_xP_{>t}(x,1)\bigr)
 \le (4-2\alpha^2)\frac{t-1}{c}.
\]
It remains to estimate the contribution from the
sections below height \(t\). Integrating in \(\xi\)
and using the monotonicity of \(K\) in \(|d|\), we obtain
\[
 \begin{aligned}
 -\partial_xP_{<t}(x,1)
 =\int_0^t
 \bigl[K(x-l(\tau),1;\tau)
      -K(x+l(\tau),1;\tau)\bigr]\,\dd\tau\le\int_0^t K(0,1;\tau)\,\dd\tau.
 \end{aligned}
\]
Evaluating the last integral (recalling \eqref{mx:kernel}) and combining the two bounds
gives
\begin{equation}\label{mx:hor}
 \frac{1-\alpha}{T}(-P_x(x,1))
 \le\frac{N_\alpha}{T}
 +(4-2\alpha^2)\frac{t-1}{c},\qquad
 N_\alpha=
 \frac{2+(t-1)^{1-\alpha}-(t+1)^{1-\alpha}}{\alpha}.
\end{equation}
To reduce Step~7 to two endpoint estimates, we use the affine bounds
\begin{equation}\label{mx:affine}
 \frac{N_\alpha}{tT}\le\frac{32-10\alpha}{25},\qquad
 4-2\alpha^2\le\frac{21}{5}-\frac{5\alpha}{4}.
\end{equation}
The second is immediate by completing the square. To prove the first,
observe that \(N_\alpha\) is convex in \(\alpha\) on \([0,2/3]\).
Indeed,
\[
 N_\alpha=\int_0^1
 [(t+1)^{1-\alpha s}\log(t+1)-(t-1)^{1-\alpha s}\log(t-1)]\,\dd s,
\]
and the second derivative replaces the logarithms by their cubes
and introduces a factor \(s^2\). The difference remains positive.
At \(\alpha=0\), the derivative of \(N_0/t\) has the sign of
\(-\log(t^2-1)\), so \(N_0/t\le2\log(1+\sqrt2)<9/5\)
since \(\sinh(9/10)>1\) by the first two terms of its series.
At \(\alpha=2/3\) put \(s=(t-1)^{1/3}\). Applying H\"older's inequality
to \((1,1,s)\) and \((3/5,3/5,1/6)\) gives
\((2+s^3)^{1/3}\ge6/5+s/6\), since \(2(3/5)^{3/2}+(1/6)^{3/2}<1\).
Thus
\[
 N_{2/3}=3-\tfrac32[(2+s^3)^{1/3}-s]
 \le \tfrac65+\tfrac54s\le\tfrac53(1+s^3)=\tfrac53t ,
\]
where the last inequality follows from \(4s^3\ge3s-1\).
Interpolation yields \(N_\alpha/t\le(9-\alpha)/5\).
By \eqref{mx:T}, it remains to check that
\((32-10\alpha)(17+4\alpha)\ge60(9-\alpha)\). This follows by
concavity and evaluation at \(0\) and \(3/5\).

\Needspace{5\baselineskip}
\smallskip
\noindent\textit{Step~7. The slope bounds are incompatible.}
By \eqref{mx:vert}, \eqref{mx:hor} and \eqref{mx:affine} we now
have both bounds for \(p\) displayed at the end of Step~4.
To compare them, we eliminate \(c\) and \(t\).
Write \(1/t=X+q(1-X)\), where \(X=(1/t-q)/(1-q)\in(0,1)\).
Since \(1-q/t=(1-q)[1+q(1-X)]\), \eqref{mx:distance} and
\eqref{mx:bad}--\eqref{mx:mean} give
\[
 \frac{c^2}{t^2}=\frac{(1-q)^2}{q}X[1+q(1-X)],\qquad
 \frac{pc}{t}\le(1-q)\left[X-\frac q3(1+\alpha+q)\right].
\]
Multiply the lower bound for \(p\) by its denominator and by
\(X[1+q(1-X)]\). Substitute the preceding bounds and use
\[
 2t\sqrt{qX[1+q(1-X)]}\le t[X+q(1+q(1-X))]=1+q .
\]
We thus obtain
\begin{equation}\label{mx:impossible}
 \begin{aligned}
 &(99-49\alpha)X[1+q(1-X)]\\
 &\quad<\left[X-\frac q3(1+\alpha+q)\right]
 \left[(64-20\alpha)(1+q)+(420-125\alpha)q(1-X)\right].
 \end{aligned}
\end{equation}
Fix \(q\) and \(X\). The left side of \eqref{mx:impossible} is
affine in \(\alpha\) and the right side is a product of two decreasing
affine functions. Thus the difference, left minus right, is concave.
It suffices to show that it is positive at \(0\) and \(3/5\).
Only the coefficients vary here. No continuity of the maximizing
patches in \(\alpha\) is needed.

Divide the difference by \(q\) and collect the terms to obtain
\[
 \begin{aligned}
 &(35-29\alpha)\frac{X}{q}-(321-76\alpha)X(1-X)
 +(64-20\alpha)\left(\frac{1+\alpha+q}{3}-X\right)\\
 &\qquad+\big[64-20\alpha+(420-125\alpha)(1-X)\big]
                  \frac{q(1+\alpha+q)}3 .
 \end{aligned}
\]
Using \(q^2\ge q/2-1/16\) in the last term gives the lower bounds
\begin{equation}\label{mx:lower-bound}
 \begin{cases}
 \displaystyle \frac{35X}{q}+42q(6-5X)+11-56X-321X(1-X),
    &\alpha=0,\\[5pt]
 \displaystyle \frac{35X}{2q}+48q(6-5X)+19-45X-276X(1-X),
    &\alpha=3/5 .
 \end{cases}
\end{equation}
Here we rounded coefficients down after grouping the terms in
\(q\) and \(q(1-X)\). For example, the coefficient of \(q\) at
\(\alpha=0\) is \(160/3+210(1-X)\ge42(6-5X)\), and at
\(\alpha=3/5\) it is \(806/15+(483/2)(1-X)\ge48(6-5X)\).

We can now absorb the negative terms in \(X(1-X)\).
Since \(X(6-5X)\le9/5\), the arithmetic--geometric mean inequality
bounds the first two terms of each line in \eqref{mx:lower-bound}
from below by \(57X(6-5X)\) and \(43X(6-5X)\), respectively.
Writing \(6-5X=1+5(1-X)\), we are left with
\[
 11+X-36X(1-X)\quad\text{and}\quad
 19-2X-61X(1-X).
\]
Both exceed \(5/4\) since \(0<X<1\) and \(X(1-X)\le1/4\).
By concavity the left side of \eqref{mx:impossible} exceeds the
right by at least \(5q/4\) throughout \([0,3/5]\).
This contradiction proves \eqref{mx:order}.

\smallskip
\noindent\textit{Step~8. Second variation and positive curvature.}
We now return to the unit-impulse patch, for which
$2\int_0^{f(0)}yl(y)\,\dd y=1$.
Recall that \(S(y)=l(y)-yl'(y)\) and introduce the measure
\[
 \dd\mu(y)=yS(y)\,\dd y,\qquad 0<y<f(0).
\]
Since \(l(f(0))=0\), integration by parts gives
\[
 \int_0^{f(0)}S(y)\,\dd y
 =2\int_0^{f(0)}l(y)\,\dd y,\qquad
 \int_0^{f(0)}\dd\mu(y)
 =3\int_0^{f(0)}yl(y)\,\dd y=\frac32.
\]

For a bounded measurable function \(h\) on \((0,f(0))\), set
\begin{equation}\label{def:g-h}
 g_h(y):=P_x(l(y),y)S(y)h(y)
 +\int_0^{f(0)}(K_-+K_+)(y,t)S(t)h(t)\,\dd t .
\end{equation}
For \(h\in C_c^1(0,f(0))\), \(g_h(y)\) represents the first
variation of the boundary value of \(P\) at fixed height \(y\)
under the perturbation \(l+\varepsilon Sh\).
The first term accounts for the motion of the target point
and the second for that of the two endpoints of each
horizontal section.

We claim that
\begin{equation}\label{mx:hess}
 \begin{aligned}
 g_1(y)&=\frac{(1-\alpha)W}{\alpha c_\alpha}
          \qquad (0<y<f(0)),\\
 \int_0^{f(0)}h(y)g_h(y)\,\dd\mu(y)
 &\le0\qquad\text{whenever }
 \int_0^{f(0)}h(y)\,\dd\mu(y)=0 .
 \end{aligned}
\end{equation}
The identity for \(g_1\) reflects the scaling of \(P\), while
the inequality follows from maximality at fixed impulse.

\smallskip
\noindent\emph{The dilation identity.}
Under dilation by a factor \(\lambda\), the half-width becomes
\(\lambda l(y/\lambda)\), whose derivative at \(\lambda=1\)
is \(S(y)\). The boundary value of \(P\) is multiplied by
\(\lambda^{1-\alpha}\). Since \(S\) is unbounded near the top,
we verify the resulting identity for \(g_1\) directly by the
divergence theorem.

Fix \(0<y<f(0)\) and set \(x=l(y)\). By homogeneity of \(K\)
of degree \(-1-\alpha\), we have
\[
 \operatorname{div}_{\xi,t}
 \bigl((\xi,t)K(x-\xi,y;t)\bigr)
 =2K-\xi K_d+tK_t
 =(1-\alpha)K-xK_d-yK_y .
\]
Integrate over \(\Omega\), excluding a disk of radius
\(\varepsilon\) about \((x,y)\).
On the two sides \(\xi=\pm l(t)\), the outward unit normal
times the arc length element is
\((\pm1,-l'(t))\,\dd t\). Thus
\[
 (\pm l(t),t)\cdot(\pm1,-l'(t))
 =l(t)-tl'(t)=S(t).
\]
The flux across the horizontal axis vanishes, and the
circular arc contributes \(O(\varepsilon^{1-\alpha})\).
Since \(K\) and its first derivatives are locally integrable
for \(\alpha<1\), letting \(\varepsilon\downarrow0\) gives
\[
 \int_0^{f(0)}(K_-+K_+)(y,t)S(t)\,\dd t
 =(1-\alpha)P-xP_x-yP_y,
\]
where \(P\) and its derivatives are evaluated at \((x,y)\).
By \eqref{mx:level},
\[
 xP_x+yP_y=(l(y)-yl'(y))P_x=S(y)P_x.
\]
Substituting into \eqref{def:g-h} with \(h\equiv1\), we obtain
$g_1(y)=(1-\alpha)P(l(y),y) =\frac{(1-\alpha)W}{\alpha c_\alpha}$.

\smallskip
\noindent\emph{The second variation at fixed impulse.}
To prove the inequality in \eqref{mx:hess}, first take a bounded
measurable function \(h\) of zero \(\mu\)-mean supported in a
compact subinterval of \((0,f(0))\).
Let \(\Omega_\varepsilon\) have horizontal sections
\((-l_\varepsilon(y),l_\varepsilon(y))\), where
\begin{equation}\label{mx:variation}
 l_\varepsilon(y)=l(y)+\varepsilon S(y)h(y).
\end{equation}
For small \(|\varepsilon|\), we have \(l_\varepsilon\ge0\) and
\[
 2\int_0^{f(0)}yl_\varepsilon(y)\,\dd y
 =1+2\varepsilon\int_0^{f(0)}h(y)\,\dd\mu(y)=1.
\]
Thus \(\mathbf1_{\Omega_\varepsilon}\in\widehat K_1\) by
\eqref{eq:direct-class}. The variation need not preserve
monotonicity of the half-width.

Let \(\psi_\varepsilon\) be the potential of the perturbed
patch and its odd reflection. By symmetry of the energy kernel
and evenness in \(x\),
\[
 \frac{\dd}{\dd\varepsilon}E(\mathbf1_{\Omega_\varepsilon})
 =2\int_0^{f(0)}
 \psi_\varepsilon(l_\varepsilon(y),y)S(y)h(y)\,\dd y .
\]
We now differentiate the boundary value of
\(\psi_\varepsilon\) at \(\varepsilon=0\), taking into
account the motion of both the target and the source.

For the target, since \(\psi\in C^1\),
\[
 \left.\frac{\dd}{\dd\varepsilon}
 \psi(l_\varepsilon(y),y)\right|_{\varepsilon=0}
 =\psi_x(l(y),y)S(y)h(y).
\]
For the source, we have
\[
 \begin{aligned}
 (\psi_\varepsilon-\psi)(x,y)
 =\alpha c_\alpha y\int_0^{f(0)}
 \int_{l(t)}^{l_\varepsilon(t)}
 \bigl[K(x-\xi,y;t)+K(x+\xi,y;t)\bigr]
 \,\dd\xi\,\dd t .
 \end{aligned}
\]
Since
$0\le\alpha c_\alpha yK(d,y;t)
 \le c_\alpha|t-y|^{-\alpha}$,
the inner integral, including the prefactor and divided by
\(\varepsilon\), is bounded in absolute value by
\(CS(t)|h(t)|\,|t-y|^{-\alpha}\), uniformly in \(x\).
This bound is integrable since \(Sh\) is bounded and
\(\alpha<1\). Taking \(x=l_\varepsilon(y)\) and using
dominated convergence, we obtain
\[
 \begin{aligned}
 \left.\frac{\dd}{\dd\varepsilon}
 \psi_\varepsilon(l_\varepsilon(y),y)
 \right|_{\varepsilon=0}
 &=\psi_x(l(y),y)S(y)h(y)
 +\alpha c_\alpha y\int_0^{f(0)}
 (K_-+K_+)(y,t)S(t)h(t)\,\dd t\\
 &=\alpha c_\alpha y g_h(y)
 \end{aligned}
\]
by \eqref{def:g-h}. The same bound justifies differentiation
under the integral sign in the first variation of the energy.
Maximality therefore gives
\[
 \left.\frac{\dd^2}{\dd\varepsilon^2}
 E(\mathbf1_{\Omega_\varepsilon})\right|_{\varepsilon=0}
 =2\alpha c_\alpha\int_0^{f(0)}
 h(y)g_h(y)\,\dd\mu(y)\le0 .
\]

It remains to remove the support restriction.
By \eqref{mx:level}, at \(x=l(y)\) we have
\[
 y|P_x|S(y)
 =\frac{|l(y)\psi_x+y(\psi_y-W)|}{\alpha c_\alpha}
 \le C .
\]
The identity for \(g_1\) in \eqref{mx:hess} then gives
$y\int_0^{f(0)}(K_-+K_+)(y,t)S(t)\,\dd t\le C $.
Consequently,
\[
 yS(y)|h(y)g_h(y)|
 \le C\|h\|_\infty^2 S(y),
 \qquad S\in L^1(0,f(0)).
\]

Let \(I_n\) be compact subintervals increasing to
\((0,f(0))\) and set
\[
 h_n(y)=\mathbf1_{I_n}(y)
 \left(h(y)-\frac1{\mu(I_n)}
 \int_{I_n}h(t)\,\dd\mu(t)\right).
\]
Then \(h_n\) has zero \(\mu\)-mean,
\(\|h_n\|_\infty\le2\|h\|_\infty\), and \(h_n\to h\)
pointwise since \(h\) has zero \(\mu\)-mean.
Dominated convergence in \eqref{def:g-h} and then in the
quadratic form proves \eqref{mx:hess}.

\emph{Comparing variations.}
Since \(g_1\) is constant, we can differentiate \(g_h\) without
differentiating \(P_x\) along the free arc. Indeed, for any bounded,
locally \(C^1\) function \(h\), we write
\[
 g_h(y)=h(y)g_1+\int_0^{f(0)}(K_-+K_+)(y,t)
 S(t)[h(t)-h(y)]\,\dd t .
\]
Differentiating and using the definition of \(g_1\) to collect
the terms involving \(h'(y)\), we obtain
\begin{equation}\label{mx:linear}
 g_h'(y)=P_x(l(y),y)S(y)h'(y)
 +\int_0^{f(0)}\partial_y(K_-+K_+)(y,t)
 S(t)[h(t)-h(y)]\,\dd t .
\end{equation}
To justify the differentiation, first omit \(|t-y|<\varepsilon\).
On compact interior intervals, \(K_+\) is smooth near the diagonal,
while
\[
 K_-=O(|t-y|^{-\alpha}),\qquad
 \partial_y K_-=O(|t-y|^{-1-\alpha}).
\]
Since \(h(t)-h(y)=O(|t-y|)\), the differentiated integrand is
\(O(|t-y|^{-\alpha})\), and the boundary terms at
\(t=y\pm\varepsilon\) are \(O(\varepsilon^{1-\alpha})\).
Thus we may let \(\varepsilon\downarrow0\).

We now take \(h=1/S\) in the definition of \(g_h\).
By \eqref{mx:variation}, this corresponds formally to
\(l_\varepsilon=l+\varepsilon\). Since \(S(0+)=a\) and
\(S(y)\to\infty\) as \(y\uparrow f(0)\), \(1/S\) is bounded. 
By \eqref{def:g-h} and the first identity in \eqref{mx:rotate},
\begin{equation}\label{mx:beta}
 \begin{aligned}
 g_{1/S}(y)
 &=P_x(l(y),y)
   +\int_0^{f(0)}(K_-+K_+)(y,t)\,\dd t =2\int_0^{f(0)}K_+(y,t)\,\dd t.
 \end{aligned}
\end{equation}
On compact subintervals of \((0,f(0))\), \(l\) is bounded
away from zero and \(l'\) is bounded. Since
\(l(y)+l(t)\ge l(y)\), the angular formula in Step~3 gives
\(|\partial_y K_+(y,t)|\le Ct\) uniformly in \(t\).
We may therefore differentiate under the integral sign
and use \eqref{mx:order} to obtain
\[
 g_{1/S}'(y)
 =2\int_0^{f(0)}\partial_y K_+(y,t)\,\dd t>0.
\]

\emph{Choosing a variation of zero mean.}
Although \(g_{1/S}'>0\), the choice \(h=1/S\) does not preserve
the impulse, since
\[
 \int_0^{f(0)}\frac{1}{S(y)}\,\dd\mu(y)
 =\int_0^{f(0)}y\,\dd y
 =\frac{f(0)^2}{2}>0.
\]
To contradict \eqref{mx:hess}, it suffices to construct a
function \(h\) of zero \(\mu\)-mean such that both \(h\) and
\(g_h\) are nondecreasing and increase strictly on a common
interval. Indeed, using the zero mean of \(h\) and
\(\int_0^{f(0)}\dd\mu(y)=3/2\), we would have
\[
 \begin{aligned}
 \int_0^{f(0)}h(y)g_h(y)\,\dd\mu(y)
 =\frac13\int_0^{f(0)}\!\int_0^{f(0)}
 [h(t)-h(y)][g_h(t)-g_h(y)]\,\dd\mu(t)\,\dd\mu(y)>0 .
 \end{aligned}
\]
Since \(g_1\) is constant, adding a constant to \(h\) does not
change \(g_h'\). We may therefore prescribe \(h'\) first and
then choose the additive constant to ensure zero mean.

Suppose that \((1/S)'(y_0)>0\) for some \(0<y_0<f(0)\).
We construct \(h\) by retaining the positive part of \((1/S)'\)
on a suitable interval containing \(y_0\).

Extend \(1/S\) continuously to both endpoints. Let \(\delta\)
be a minimum point of \(1/S\) on \([0,y_0]\) and \(R\) a
maximum point on \([y_0,f(0)]\). Since \((1/S)'(y_0)>0\),
we have \(\delta<y_0<R\). Moreover, \(1/S\) vanishes at the
top, so \(R<f(0)\).

To see that \(\delta>0\), integrate \eqref{mx:slope} to obtain
\[
 \frac{a-l(y)}y>\cot\phi_\alpha
 =\lim_{t\downarrow0}\frac{a-l(t)}t .
\]
Since
$\frac{\dd}{\dd y}\frac{a-l(y)}y
 =\frac{S(y)-a}{y^2}$,
the mean value theorem gives \(S(y)>a\) at some point in
\((0,y_0)\). Thus \(1/S\) takes a value below its endpoint
value \(1/a\), which rules out \(\delta=0\).
Both extrema are therefore interior, and
\[
 (1/S)'(\delta)=(1/S)'(R)=0 .
\]

Define \(h\) by
\[
 h'(y)=\mathbf1_{(\delta,R)}(y)\big[(1/S)'(y)\big]_+,
 \qquad \int_0^{f(0)}h(y)\,\dd\mu(y)=0 .
\]
Then \(h\) is bounded and nondecreasing. The vanishing
derivatives at \(\delta\) and \(R\) ensure that \(h\in C^1\).

The choice of \(h'\) allows us to eliminate the local term
in \eqref{mx:linear} at every height. We apply this identity
to \(h\) where \(h'=0\) and to \(h-1/S\) where \(h'>0\).
We now show that \(g_h'\ge0\), with strict inequality
wherever \(h'>0\). If \(h'(y)=0\), the local term in
\eqref{mx:linear} vanishes, and the integral is nonnegative
by \eqref{mx:order} and the monotonicity of \(h\).

Suppose instead that \(h'(y)>0\). Then \(y\in(\delta,R)\)
and \(h'(y)=(1/S)'(y)\). By construction, \(h-1/S\) is
nondecreasing on \([\delta,R]\). For \(t<\delta\), we have
$h(t)=h(\delta)$, $\frac1{S(t)}\ge\frac1{S(\delta)}$,
while for \(t>R\), $h(t)=h(R)$, $\frac1{S(t)}\le\frac1{S(R)}$.
Hence
\[
 (t-y)\left[
 \left(h-\frac1S\right)(t)
 -\left(h-\frac1S\right)(y)\right]\ge0
 \qquad (0<t<f(0)).
\]
Applying \eqref{mx:linear} to \(h-1/S\) at \(y\), the local
term again vanishes and the integral is nonnegative by
\eqref{mx:order}. Consequently,
\[
 g_h'(y)\ge g_{1/S}'(y)>0 .
\]

Thus \(h\) and \(g_h\) are nondecreasing and both increase
strictly near \(y_0\). The double integral identity above
contradicts \eqref{mx:hess}. We conclude that \((1/S)'\le0\).

\emph{Strictness.}
Since \(1/S\) is now nonincreasing, the integral in
\eqref{mx:linear} with \(h=1/S\) is nonpositive by
\eqref{mx:order}. Hence
\begin{equation}\label{mx:strict}
 0<g_{1/S}'(y)
 \le P_x(l(y),y)S(y)\left(\frac1S\right)'(y).
\end{equation}
Since \(P_x(l(y),y)<0\) and \(S(y)>0\), we obtain
\[
 \left(\frac1S\right)'(y)
 =\frac{yl''(y)}{S(y)^2}<0 .
\]
Thus \(l''<0\), and hence
\[
 f''(l(y))=-\frac{l''(y)}{l'(y)^3}<0 .
\]
Step~1 covers \(x=0\), and evenness gives the other half
of the free arc.

The curvature of the open free arc is
\(-f''/(1+(f')^2)^{3/2}>0\).
Strict concavity of \(f\) makes \(D_f\) strictly convex.
Its upper half \(\Omega\) is convex, with a straight segment
on its boundary.
\end{proof}

We conclude this section with some further geometric properties
of the maximizing patches. In particular, we obtain a lower bound
on the rate at which the curvature of the free arc diverges at
the contact endpoints.
\begin{cor}\label{cor:top-asymptotics}
Let \(f\) be the centered profile of a unit-impulse maximizing
patch as in Proposition~\ref{prop:mxconvex}. Then the following
assertions hold.

\begin{enumerate}[label=\textnormal{(\roman*)}]
\item At the top,
\begin{equation}\label{eq:top-asymptotics}
 f(x)=f(0)+\frac{f''(0)}2 x^2+O(x^4)
 \qquad(x\to0),
\end{equation}
where \(f''(0)<0\). Consequently, as \(y\uparrow f(0)\),
\[
 l(y)=\sqrt{\frac{2(f(0)-y)}{-f''(0)}}
       +O\big((f(0)-y)^{3/2}\big),\qquad
 -l'(y)\sim\frac{1}{\sqrt{-2f''(0)(f(0)-y)}} .
\]

\item We have
\[
 f(0)<a,\qquad 1<a f(0)^2<3,\qquad
 f\in W^{2,1}(-a,a),\qquad
 \int_{-a}^a |f''(x)|\,\dd x=2m_\alpha .
\]

\item The curvature of the free arc diverges at both contact
endpoints. More precisely, for some \(C>0\),
\begin{equation}\label{mx:curvature-endpoint}
 -f''(a-h)=-f''(-a+h)\ge C h^{\alpha-1}
 \qquad(0<h\ll1).
\end{equation}
\end{enumerate}
\end{cor}

\begin{proof}
\textup{(i)} By evenness and analyticity of \(f\) near zero,
Taylor's formula gives \eqref{eq:top-asymptotics} and
\(f'(x)=f''(0)x+O(x^3)\). Inverting the expansion of \(f\)
and using \(l'(y)=1/f'(l(y))\) gives the stated asymptotics
for \(l\) and \(l'\).

\smallskip
\textup{(ii)} Comparing the endpoints of the right arc in
\eqref{mx:rad} gives \(f(0)<a\). By strict concavity and
monotonicity,
\[
 f(0)(1-x/a)<f(x)<f(0)\qquad(0<x<a).
\]
Squaring and integrating, we obtain
\[
 \frac{a f(0)^2}{3}
 <\int_0^a f(x)^2\,\dd x=1<a f(0)^2 .
\]
Since \(f''<0\), integration on compact subintervals and
\eqref{ep:main-limits} give
\[
 \int_{-a}^a |f''(x)|\,\dd x
 =f'(-a+)-f'(a-)=2m_\alpha .
\]
In particular, \(f\in W^{2,1}(-a,a)\).

\smallskip
\textup{(iii)} For small \(y>0\), \(l(y)+l(t)\ge a/2\)
uniformly in \(t\), so \eqref{mx:Kplus-derivative} gives
\(|\partial_y K_+(y,t)|\le Ct\).
By evenness of \(K\) in its second argument and dominated
convergence in the derivative of \eqref{mx:beta},
\[
 \lim_{y\downarrow0}g_{1/S}'(y)
 =-2\cot\phi_\alpha
   \int_0^{f(0)}K_d(a+l(t),0;t)\,\dd t>0 .
\]
Since \(a-l(y)\sim y\cot\phi_\alpha\), the velocity expansion
\eqref{eq:geometry-velocity} gives
\[
 -P_x(l(y),y)
 =\frac{u_2(l(y),y)}{\alpha c_\alpha y}
 =O(y^{-\alpha}).
\]
Combining these estimates with \eqref{mx:strict} and
\(S(y)\to a\), we obtain
\[
 0<c\le g_{1/S}'(y)
 \le (-P_x(l(y),y))\frac{y(-l''(y))}{S(y)}
 \le C y^{1-\alpha}(-l''(y))
\]
for all sufficiently small \(y>0\), since \(S(y)\to a\).
Hence \(-l''(y)\ge C y^{\alpha-1}\).

Finally, using
\[
 -f''(l(y))=\frac{-l''(y)}{(-l'(y))^3},
 \qquad -l'(y)\to\cot\phi_\alpha>0,
\]
and taking \(y=f(a-h)\sim m_\alpha h\), we obtain
\eqref{mx:curvature-endpoint} by evenness.
Since \(f'\) is bounded, the curvature satisfies the same
lower bound up to a constant.
\end{proof}

\section{Parameter limits and critical degeneration}\label{sec:parameter-limits}

In this section we prove Theorem~\ref{thm:intro-critical}.
We first determine the limits of the maximal energy and propagation
speed and prove compactness of the centered maximizers away from
\(\alpha=1\). As \(\alpha\uparrow1\), the Fourier identity from
Section~\ref{sec:nonexistence} and an energy comparison give the
scales of the maximizing patches and the two-term expansions of the
energy and speed deficits. Finally, we determine the asymptotic
behavior of the contact angle as \(\alpha\downarrow0\) and
\(\alpha\uparrow1\).

Keeping the admissible class \(\widehat K_1\)
in \eqref{eq:direct-class} fixed, we write
\[
 I_\alpha=\sup_{\omega\in\widehat K_1}E_{\mathrm{hp},\alpha}(\omega),
 \qquad 0\le\alpha<2,
\]
where the Green kernel is given by \eqref{eq_G} for \(0<\alpha<2\)
and by \eqref{eq:euler-green} for \(\alpha=0\). We allow the energy
to take the value \(+\infty\). For \(0<\alpha<1\),
Theorem~\ref{thm:main} shows that \(I_\alpha\) is attained and that
every maximizer is a unit-impulse patch with propagation speed
\(W_\alpha=(4-\alpha)I_\alpha/3\).

\subsection{Energy limits and compactness}

\begin{prop}\label{prop:speed-limits}
The maximal energies and the propagation speeds satisfy
\begin{align}
 \lim_{\alpha\downarrow0}I_\alpha&=I_0,
 &\lim_{\alpha\uparrow1}I_\alpha&=I_1=\frac{2\log 2}{\pi},
 \label{eq:parameter-energy-limits}\\
 \lim_{\alpha\downarrow0}W_\alpha&=\frac43 I_0,
 &\lim_{\alpha\uparrow1}W_\alpha&=\frac{2\log 2}{\pi}.
 \label{eq:parameter-speed-limits}
\end{align}
\end{prop}

\begin{proof}
\emph{Bounds at the endpoints.}
For \(\omega\in\widehat K_1\), the Euler kernel bound in the proof of
Lemma~\ref{lem:direct-tail} yields
\[
 \left\|\frac{\mathcal G_0[\omega]}{x_2}\right\|_\infty
 \le C\left(R+\frac{P(\omega)}{R^2}\right),\qquad R>0.
\]
Indeed, use \(G_0(x,y)/x_2\le C|x-y|^{-1}\) for \(|x-y|<R\)
and \(G_0(x,y)/x_2\le Cy_2/R^2\) elsewhere.
Taking \(R=P(\omega)^{1/3}\) for \(\omega\ne0\) gives
\(E_{\mathrm{hp},0}(\omega)\le CP(\omega)^{4/3}\).
Thus \(0<I_0<\infty\).

At \(\alpha=1\), we order the two points by height. For
\(0<y_2<x_2\), writing the difference of the two inverse distances
as an integral and using \(c_1=1/(2\pi)\), we find
\[
 \int_{\mathbb R}G_1(x,y)\,\dd y_1
 =\frac1{2\pi}\int_{x_2-y_2}^{x_2+y_2}\int_{\mathbb R}
       \frac{s}{(z^2+s^2)^{3/2}}\,\dd z\,\dd s
 =\frac1\pi\log\frac{x_2+y_2}{x_2-y_2}.
\]
Integrating in \(y_2\) gives
\[
 \int_{\{0<y_2<x_2\}}G_1(x,y)\,\dd y
 =\frac{x_2}{\pi}\int_0^1\log\frac{1+t}{1-t}\,\dd t
 =\frac{2\log 2}{\pi}x_2.
\]
By symmetry and Tonelli's theorem, restricting the energy integral
to \(y_2<x_2\) removes the factor \(1/2\). Replacing \(\omega(y)\)
by one gives the upper bound \((2\log 2/\pi)P(\omega)\). More precisely,
\[
 \frac{2\log 2}{\pi}P(\omega)-E_{\mathrm{hp},1}(\omega)
 =\int_{\mathbb R^2_+}\omega(x)
   \int_{\{0<y_2<x_2\}}G_1(x,y)(1-\omega(y))\,\dd y\,\dd x .
\]
The right-hand side is strictly positive for \(\omega\ne0\).
Indeed, finite impulse prevents \(\omega\) from being one almost
everywhere on any strip \(\mathbb R\times(0,x_2)\), and \(G_1>0\).
In particular, \(E_{\mathrm{hp},1}(\omega)<2\log 2/\pi\) for
every \(\omega\in\widehat K_1\), and \(I_1\le 2\log 2/\pi\).

\smallskip
\noindent\emph{Passage to the endpoints.}
For fixed \(\omega\in\widehat K_1\), the energy is continuous in
\(\alpha\) on \([0,1]\). Indeed, for \(x\ne y\),
\[
 G_\alpha(x,y)=\alpha c_\alpha
 \int_{|x-y|}^{|x-y^*|}t^{-1-\alpha}\,\dd t
 \le C\bigl(G_0(x,y)+G_1(x,y)\bigr).
\]
Here \(\alpha c_\alpha\) extends continuously to \(1/(2\pi)\)
at zero, and \(t^{-1-\alpha}\le t^{-1}+t^{-2}\).
The endpoint bounds thus give dominated convergence even when
\(\omega\) has infinite mass. Since \(I_\alpha\) is a supremum
over a fixed class, it follows that
\[
 \liminf_{\alpha\downarrow0}I_\alpha\ge I_0,\qquad
 \liminf_{\alpha\uparrow1}I_\alpha\ge I_1.
\]

For the reverse bounds, first suppose that \(\omega\) has bounded
support and let \(\theta\) be its odd extension. By \eqref{nonexist:eq:hamiltonian} and
\eqref{nonexist:eq:reflection},
\[
 E_{\mathrm{hp},\alpha}(\omega)
 =\frac14\int_{\mathbb R^2}|\xi|^{\alpha-2}
      |\widehat\theta(\xi)|^2\,\dd \xi,\qquad 0<\alpha\le1 .
\]
For \(0<\beta<\alpha<1\), H\"older's inequality gives
\[
 E_{\mathrm{hp},\alpha}(\omega)
 \le E_{\mathrm{hp},\beta}(\omega)^{(1-\alpha)/(1-\beta)}
     E_{\mathrm{hp},1}(\omega)^{(\alpha-\beta)/(1-\beta)}.
\]
Letting \(\beta\downarrow0\) and using continuity, we obtain
\begin{equation}\label{eq:parameter-energy-interpolation}
 E_{\mathrm{hp},\alpha}(\omega)
 \le E_{\mathrm{hp},0}(\omega)^{1-\alpha}
       E_{\mathrm{hp},1}(\omega)^\alpha .
\end{equation}
Truncation to increasing balls and monotone convergence extend
\eqref{eq:parameter-energy-interpolation} to all of \(\widehat K_1\).
Taking suprema gives \(I_\alpha\le I_0^{1-\alpha}I_1^\alpha\).
Together with the lower bounds, this proves convergence to \(I_0\)
and \(I_1\) at the respective endpoints.

\smallskip
\noindent\emph{Sharpness of the critical bound.}
Let \(f\ge0\) be bounded, measurable and compactly supported on
\(\mathbb R\), with \(\int_{\mathbb R}f^2\,\dd x_1=2\). Then the patch
\[
 \omega=\mathbf1_{\{0<x_2<f(x_1)\}}
\]
has unit impulse. We show that its impulse-preserving stretches
form a maximizing sequence at \(\alpha=1\).
Let \(\theta\) be the odd extension of \(\omega\).
By \eqref{nonexist:eq:anisotropic-intro} and
\eqref{nonexist:eq:deformed-energy}, we obtain
\[
 E_{\mathrm{hp},1}(\omega\circ A_\tau^{-1})
 =\frac14\int_{\mathbb R^2}
 \frac{|\widehat\theta(\xi)|^2}{(e^{-3\tau}\xi_1^2+\xi_2^2)^{1/2}}\,\dd \xi
 \ \uparrow\ \frac14\int_{\mathbb R^2}
 \frac{|\widehat\theta(\xi)|^2}{|\xi_2|}\,\dd \xi
 \qquad(\tau\to\infty)
\]
by monotone convergence. For \(\xi_2\ne0\), the vertical Fourier
transform is
\[
 \frac1{\sqrt{2\pi}}\int_{\mathbb R}e^{-iz\xi_2}\theta(x_1,z)\,\dd z
 =-\frac{2i(1-\cos(f(x_1)\xi_2))}{\sqrt{2\pi}\,\xi_2}.
\]
Plancherel's theorem in \(x_1\) and the substitution
\(t=f(x_1)\xi_2\) on the nonzero columns give
\begin{equation}\label{eq:parameter-critical-column-energy}
 \frac14\int_{\mathbb R^2}\frac{|\widehat\theta(\xi)|^2}{|\xi_2|}\,\dd \xi
 =\frac1\pi\int_{\mathbb R} f^2\,\dd x_1
      \int_0^\infty\frac{(1-\cos t)^2}{t^3}\,\dd t
 =\frac{2\log 2}{\pi}.
\end{equation}
For the last equality, use
\((1-\cos t)^2=2(1-\cos t)-\tfrac12(1-\cos(2t))\).
Changing variables in the second term and using
\(1-\cos t\sim t^2/2\) at zero, we get
\[
 \int_\delta^\infty\frac{(1-\cos t)^2}{t^3}\,\dd t
 =2\int_\delta^{2\delta}\frac{1-\cos t}{t^3}\,\dd t
 \longrightarrow\log 2\qquad(\delta\downarrow0).
\]
In particular, the rectangles \(R_\tau=A_\tau R_0\), with
\(R_0=(-1,1)\times(0,1)\), have unit impulse and approach the upper
bound. This proves \eqref{eq:parameter-energy-limits}.
The speed limits follow from \(W_\alpha=(4-\alpha)I_\alpha/3\).
\end{proof}

The Euler limit in \eqref{eq:parameter-speed-limits} agrees with
the known energy--speed relation for Sadovskii vortex patches
\cite{Choi.In-Jee.Sim.2025,ACJSW,HuangTongDuality}.

\begin{cor}\label{cor:critical-supremum}
For the maximization problem on \(\widehat K_1\), the following hold.
\begin{enumerate}[label=\textnormal{(\roman*)}]
\item For \(0<\alpha<1\), \(I_\alpha\) is finite and attained.
\item For \(\alpha=1\), \(I_1=2\log 2/\pi\) and the supremum is not attained.
\item For \(1<\alpha<2\), \(I_\alpha=+\infty\), even if the
supremum is restricted to bounded patches of unit impulse.
\end{enumerate}
\end{cor}

\begin{proof}
Part~\textup{(i)} is Theorem~\ref{thm:main}. Part~\textup{(ii)}
follows from Proposition~\ref{prop:speed-limits} and the strict
inequality in its proof. For part~\textup{(iii)}, use the same
rectangles \(R_\tau\). Since \(\alpha<2\), the Fourier multiplier
\((e^{-3\tau}\xi_1^2+\xi_2^2)^{(\alpha-2)/2}\) is nondecreasing in
\(\tau\). Hence \eqref{nonexist:eq:deformed-energy} gives
\[
 E_{\mathrm{hp},\alpha}(\mathbf1_{R_\tau})
 \ge e^{(\alpha-1)\tau/2}E_{\mathrm{hp},\alpha}(\mathbf1_{R_0})
 \longrightarrow+\infty\qquad(\tau\to\infty).
 \qedhere
\]
\end{proof}

We next turn to the compactness of the maximizers.
As long as the exponents stay away from \(1\), all
centered maximizers have a common support bound.
The radial monotonicity in \eqref{mx:rad} then gives
a uniform modulus of continuity for their profiles,
even in the Euler limit.


\begin{prop}\label{prop:parameter-compactness}
Let \(\alpha_n\in(0,1)\) tend to \(\alpha_*\in[0,1)\), and let
\(\omega_n\) be a centered unit-impulse maximizer at exponent
\(\alpha_n\), with profile \(f_n\) and contact half-length \(a_n\).
All patches lie in a common bounded set. After passing to a subsequence,
\[
 a_n\longrightarrow a_*>0,\qquad
 f_n\longrightarrow f_* \quad\text{uniformly on }\mathbb R,
\]
where the profiles are extended by zero. The limit \(f_*\) is even,
concave on \([-a_*,a_*]\), and positive precisely on \((-a_*,a_*)\).
The patch \(\omega_*=\mathbf1_{\{0<x_2<f_*(x_1)\}}\) has unit impulse,
maximizes \(E_{\mathrm{hp},\alpha_*}\) on \(\widehat K_1\), and satisfies
\[
 \|\omega_n-\omega_*\|_1+\|x_2(\omega_n-\omega_*)\|_1\longrightarrow0 .
\]
In particular, \(I_\alpha\) is continuous on \([0,1]\).
\end{prop}

\begin{proof}
Choose \(\beta_*<1\) with \(\sup_n\alpha_n\le\beta_*\).
By the proof of Proposition~\ref{prop:speed-limits}, the energy of the
fixed rectangle \(R_0\) is positive and continuous on \([0,\beta_*]\).
Thus \(W_{\alpha_n}=(4-\alpha_n)I_{\alpha_n}/3\) is bounded away from
zero. On the other hand, Lemma~\ref{lem:direct-tail} gives
\[
 \sup_n\sup_{x\in\mathbb R^2_+\setminus Q_R}
 \frac{\mathcal G_{\alpha_n}[\omega_n](x)}{x_2}
 \le C_{\beta_*}R^{-(1-\beta_*)/2}.
\]
Choose \(R\) so that the right-hand side is less than
\(\inf_n W_{\alpha_n}\). By \eqref{eq:direct-level-set}, all patches
lie in \(Q_R\).

Along the right half of the free arc, \eqref{mx:rad} says that
\(x^2+f_n(x)^2\) increases with \(x\). Since \(f_n\) decreases,
\[
 -2x\le (f_n^2)'(x)\le0\qquad (0<x<a_n).
\]
By evenness and \(f_n(\pm a_n)=0\), the zero extensions of \(f_n^2\)
are \(2R\)-Lipschitz. In particular,
\[
 |f_n(x)-f_n(y)|^2\le |f_n(x)^2-f_n(y)^2|\le 2R|x-y|.
\]
By Arzel\`a--Ascoli we may thus assume that \(f_n\to f_*\) uniformly
and \(a_n\to a_*\). Since \(1\le a_nR^2\) by the impulse constraint, \(a_*>0\).
The limit vanishes for \(|x|\ge a_*\), and
\(\int_0^{a_*}f_*^2\,\dd x=1\). Concavity passes to the limit first
on compact subintervals of \((-a_*,a_*)\) and then on the closed
interval by continuity. Hence \(f_*>0\) in the interior.

The symmetric difference of the patches has area
\(\int_{\mathbb R}|f_n-f_*|\,\dd x\to0\). Since \(x_2\le R\) on both
patches, the weighted convergence follows as well.
On \(Q_R\times Q_R\) the kernels converge off the diagonal and are
dominated by \(C(G_0+G_1)\), which is integrable there.
The densities converge pointwise outside the limiting graph, which has
measure zero.
For every \(\omega\in\widehat K_1\), dominated convergence on the box
and continuity of the energy of the fixed competitor give
\[
 E_{\mathrm{hp},\alpha_*}(\omega_*)
 =\lim_{n\to\infty}I_{\alpha_n}
 \ge\lim_{n\to\infty}E_{\mathrm{hp},\alpha_n}(\omega)
 =E_{\mathrm{hp},\alpha_*}(\omega).
\]
This proves maximality. Applying the same argument to every
subsequence gives \(I_{\alpha_n}\to I_{\alpha_*}\) for the full
sequence. Continuity at \(1\) follows from
Proposition~\ref{prop:speed-limits}.
\end{proof}

\subsection{Critical scales and energy asymptotics}
\label{subsec:critical-deficit}

We return to the impulse-preserving stretch of
Section~\ref{sec:nonexistence}. For \(0<\alpha<1\), the two terms
in the first variation have opposite signs. At a maximizer they
balance, and the resulting identity \eqref{eq:intro-balance}
gives a lower bound on the width. Concavity and the impulse
constraint then give an upper bound on the height.

\begin{lem}\label{lem:critical-one-sided}
Let \(f_\alpha\) be the centered profile of a unit-impulse maximizing
patch, with contact half-length \(a_\alpha\) and height
\(H_\alpha=f_\alpha(0)\). For \(\alpha<1\) sufficiently close to \(1\),
we have
\begin{align}
 H_\alpha&\le C\left(\frac{1-\alpha}{|\log(1-\alpha)|}\right)^{1/6},
 \label{eq:critical-height}\\
 a_\alpha&\ge c\left(\frac{|\log(1-\alpha)|}{1-\alpha}\right)^{1/3}.
 \label{eq:critical-width-log}
\end{align}
In particular,
\begin{equation}\label{eq:critical-aspect}
 \frac{H_\alpha}{a_\alpha}
 \le C\left(\frac{1-\alpha}{|\log(1-\alpha)|}\right)^{1/2}.
\end{equation}
The constants \(c,C>0\) are independent of \(\alpha\) and of the
choice of maximizer.
\end{lem}

\begin{proof}
Suppress the subscript \(\alpha\) and extend \(f\) by zero.
By Section~\ref{sec:mxconvex},
\[
 H<a,\qquad 1<aH^2<3.
\]
Thus \(a>1\) and \(H<\sqrt{3/a}\). It suffices to prove the lower
bound for \(a\).

Let \(\theta\) be the odd extension of \(\mathbf1_\Omega\).
Integrating first in the vertical variable gives
\begin{equation}\label{eq:critical-fourier-columns}
 \widehat\theta(\xi,\eta)
 =-\frac{i\eta}{\sqrt{2\pi}}\widehat F_\eta(\xi),\qquad
 F_\eta(x)=\frac{2(1-\cos(\eta f(x)))}{\eta^2}
 \quad(\eta\ne0).
\end{equation}
Here \(\widehat F_\eta\) denotes the one-dimensional unitary Fourier
transform. As in \eqref{eq:parameter-critical-column-energy}, we bound
the multiplier by \(|\eta|^{\alpha-2}\), apply Plancherel's theorem
in \(\xi\), and set \(t=\eta f(x)\) on each nonzero column. This gives
\begin{equation}\label{eq:critical-height-power}
 I_\alpha\le
 \frac1\pi\int_0^\infty\frac{(1-\cos t)^2}{t^{4-\alpha}}\,\dd t
       \int_{\mathbb R} f^{3-\alpha}\,\dd x
 \le \frac{2H^{1-\alpha}}{\pi}
       \int_0^\infty\frac{(1-\cos t)^2}{t^{4-\alpha}}\,\dd t .
\end{equation}
The last inequality uses \(\int_{\mathbb R}f^2\,\dd x=2\).
Since \(H<\sqrt3\) and the integral in \(t\) tends to \(\log 2\) by
dominated convergence, \(I_\alpha\) is uniformly bounded. We retain
the factor \(H^{1-\alpha}\) for the energy comparison below.

The unit impulse also gives a pointwise lower bound at low
frequencies. We claim that
\begin{equation}\label{eq:critical-central-rectangle}
 |\widehat\theta(\xi,\eta)|\ge c\eta
 \qquad\text{if}\qquad
 0\le\xi\le\frac1{2a},\quad \frac1{2a}\le\eta\le1 .
\end{equation}
Indeed, for \((x,z)\in\Omega\) we have \(|\xi x|\le1/2\) and
\(0\le\eta z\le H<\sqrt3<\pi\). Thus \(\cos(\xi x)\ge\cos(1/2)\)
and \(\sin(\eta z)\ge c\eta z\). By evenness in \(x\) and oddness in \(z\),
\[
 i\widehat\theta(\xi,\eta)
 =\frac1\pi\int_\Omega\cos(\xi x)\sin(\eta z)\,\dd x\,\dd z
 \ge c\eta\int_\Omega z\,\dd x\,\dd z=c\eta .
\]

The stretch \(A_\tau\) preserves both the amplitude and the impulse.
Hence the energy is stationary at \(\tau=0\) by maximality.
Using \eqref{nonexist:eq:positive-fourier} and
\(\int_{\mathbb R^2}(\xi^2+\eta^2)^{(\alpha-2)/2}
 |\widehat\theta|^2\,\dd \xi\,\dd \eta=4I_\alpha\), we obtain
\begin{equation}\label{eq:critical-horizontal-fourier}
 \mathcal V:=\int_{\mathbb R^2}
 \frac{\xi^2|\widehat\theta(\xi,\eta)|^2}
      {(\xi^2+\eta^2)^{(4-\alpha)/2}}\,\dd \xi\,\dd \eta
 =\frac{4(1-\alpha)}{3(2-\alpha)}I_\alpha
 \le C(1-\alpha) .
\end{equation}
On the rectangle in \eqref{eq:critical-central-rectangle} we have
\(\xi^2+\eta^2\le2\eta^2\) and \(\eta^{\alpha-2}\ge\eta^{-1}\). Restricting
the integral to this rectangle gives
\[
 C(1-\alpha)\ge\mathcal V
 \ge c\int_0^{1/(2a)}\xi^2\,\dd \xi
       \int_{1/(2a)}^1\eta^{\alpha-2}\,\dd \eta
 \ge ca^{-3}\log(2a).
\]
Since \(a>1\), we first obtain \(a\ge c(1-\alpha)^{-1/3}\).
Substituting this bound into \(\log(2a)\) yields
\((1-\alpha)a^3\ge c|\log(1-\alpha)|\), proving
\eqref{eq:critical-width-log}. The height and aspect ratio bounds
follow from \(H<\sqrt{3/a}\).
\end{proof}

We now stretch a fixed smooth profile to the height scale in
\eqref{eq:critical-height}. Comparing its energy with that of a
maximizer gives the reverse bounds on the height and width.
The logarithmic factor in this scale accounts for the second
term in the energy deficit.

\begin{prop}\label{prop:critical-geometry}
Let \(a_\alpha\) and \(H_\alpha\) be as in
Lemma~\ref{lem:critical-one-sided}, and put \(\varepsilon=1-\alpha\).
As \(\alpha\uparrow1\), we have
\[
 a_\alpha\asymp
 \left(\frac{\log(1/\varepsilon)}{\varepsilon}\right)^{1/3},
 \qquad
 H_\alpha\asymp
 \left(\frac{\varepsilon}{\log(1/\varepsilon)}\right)^{1/6},
\]
with comparison constants independent of the choice of maximizer.
Moreover,
\begin{equation}\label{eq:critical-deficit}
 I_1-I_\alpha
 =\frac{\log 2}{3\pi}\,\varepsilon
   \bigl[\log(1/\varepsilon)+\log\log(1/\varepsilon)\bigr]
   +O(\varepsilon).
\end{equation}
The same expansion holds for \(I_1-W_\alpha\).
\end{prop}

\begin{proof}
Choose \(\tau>0\) so that
\[
 e^{-3\tau}=\frac{\varepsilon}{\log(1/\varepsilon)}.
\]
Then \(H_\alpha\le Ce^{-\tau/2}\) by \eqref{eq:critical-height}
and \((1+\tau)e^{-3\tau}=O(\varepsilon)\).
We shall prove the two bounds
\[
 I_1-C\varepsilon
 \le e^{\varepsilon\tau/2}I_\alpha
 \le (e^{\tau/2}H_\alpha)^\varepsilon(I_1+C\varepsilon).
\]

\smallskip
\noindent\emph{Upper bound.}
By \eqref{eq:parameter-critical-column-energy} and the mean value theorem,
\[
 \frac2\pi\int_0^\infty
 \frac{(1-\cos t)^2}{t^{4-\alpha}}\,\dd t
 =I_1+O(\varepsilon).
\]
Indeed, for \(1/2\le\alpha\le1\) the derivative of the integrand
with respect to \(\alpha\) is bounded in absolute value by
\(C\min\{t^{1/2},t^{-3}\}|\log t|\).
The upper bound now follows from \eqref{eq:critical-height-power}.

\smallskip
\noindent\emph{Lower bound.}
Fix \(f\in C_c^\infty(\mathbb R)\) with \(f\ge0\) and
\(\int_{\mathbb R}f^2\,\dd x=2\). Let \(\omega\) be the corresponding
graph patch, \(\theta\) its odd extension, and
\(\omega_\tau=\omega\circ A_\tau^{-1}\).
We first estimate how fast \(E_{\mathrm{hp},1}(\omega_\tau)\)
approaches \(I_1\). By \eqref{nonexist:eq:reflection},
\eqref{nonexist:eq:deformed-energy} and \eqref{eq:parameter-critical-column-energy},
\[
 I_1-E_{\mathrm{hp},1}(\omega_\tau)
 =\frac14\int_{\mathbb R^2}
 \left(\frac1{|\eta|}-\frac1{\sqrt{e^{-3\tau}\xi^2+\eta^2}}\right)
 |\widehat\theta(\xi,\eta)|^2\,\dd\xi\,\dd\eta .
\]
The difference in parentheses lies between zero and
\(\min\{|\eta|^{-1},e^{-3\tau}\xi^2/(2|\eta|^3)\}\).
For this fixed profile, \(0\le F_\eta\le f^2\) and
\(F_\eta'=2f'\sin(\eta f)/\eta\), so
\(\|F_\eta\|_2\le C\) and
\(\|F_\eta'\|_2\le C\min\{1,|\eta|^{-1}\}\).
Splitting at \(|\eta|=e^{-3\tau/2}\) and applying
\eqref{eq:critical-fourier-columns} and Plancherel's theorem in \(\xi\),
we obtain
\begin{align*}
 0\le I_1-E_{\mathrm{hp},1}(\omega_\tau)
 &\le C\int_0^{e^{-3\tau/2}}\eta\|F_\eta\|_2^2\,\dd\eta
  +Ce^{-3\tau}\int_{e^{-3\tau/2}}^\infty
       \frac{\|F_\eta'\|_2^2}{\eta}\,\dd\eta\\
 &\le C(1+\tau)e^{-3\tau}\le C\varepsilon .
\end{align*}
The factor \(\tau\) comes from integrating \(1/\eta\)
over \((e^{-3\tau/2},1)\).

To pass from \(1\) to \(\alpha\), observe that for \(s>0\),
\[
 s^{\alpha-2}=s^{-1}e^{-\varepsilon\log s}
 \ge s^{-1}-\varepsilon\frac{\log s}{s}
 \ge s^{-1}-\frac{\varepsilon}{e}.
\]
Apply this inequality with \(s=(e^{-3\tau}\xi^2+\eta^2)^{1/2}\)
in \eqref{nonexist:eq:deformed-energy}. Since \(\theta\in L^2\)
is fixed and \(\omega_\tau\) has unit impulse,
\[
 e^{\varepsilon\tau/2}I_\alpha
 \ge e^{\varepsilon\tau/2}E_{\mathrm{hp},\alpha}(\omega_\tau)
 \ge E_{\mathrm{hp},1}(\omega_\tau)-C\varepsilon
 \ge I_1-C\varepsilon .
\]

\smallskip
\noindent\emph{Comparison of the two bounds.}
Since \(e^{\tau/2}H_\alpha\le C\) and \(C^\varepsilon=1+O(\varepsilon)\),
we obtain \(I_\alpha=I_1e^{-\varepsilon\tau/2}+O(\varepsilon)\).
Since \(\varepsilon\tau^2\to0\), expanding the exponential gives
\[
 I_1-I_\alpha=\tfrac12 I_1\varepsilon\tau+O(\varepsilon).
\]
Now \(3\tau=\log(1/\varepsilon)+\log\log(1/\varepsilon)\) and
\(I_1=2\log 2/\pi\), which gives \eqref{eq:critical-deficit}.
The same expansion holds for \(I_1-W_\alpha\), since
\(W_\alpha-I_\alpha=\varepsilon I_\alpha/3=O(\varepsilon)\).

Retaining \(H_\alpha\) in the upper bound gives
\[
 (e^{\tau/2}H_\alpha)^\varepsilon
 \ge\frac{I_1-C\varepsilon}{I_1+C\varepsilon}
 \ge1-C\varepsilon .
\]
Taking logarithms and dividing by \(\varepsilon\), we obtain
\(e^{\tau/2}H_\alpha\ge c\). Together with \(1<a_\alpha H_\alpha^2<3\),
this gives
\[
 c\le e^{\tau/2}H_\alpha\le C,\qquad
 c\le e^{-\tau}a_\alpha\le C .
\]
The choice of \(\tau\) gives the claimed bounds.
\end{proof}

\subsection{Asymptotics of the contact angle}

\begin{prop}\label{prop:angle-limits}
Let \(\phi_\alpha\) be the upper-patch contact angle from
Lemma~\ref{ep:angle-unique}, and let \(m_\alpha=\tan\phi_\alpha\).
Then
\begin{align}
 \tfrac\pi2-\phi_\alpha&\sim\tfrac{\pi\alpha}{4},
 & m_\alpha&\sim\frac{4}{\pi\alpha}
 &&(\alpha\downarrow0),\label{eq:angle-euler-limit}\\
 \phi_\alpha&\sim2\sqrt{(1-\alpha)\log 2},
 & m_\alpha&\sim2\sqrt{(1-\alpha)\log 2}
 &&(\alpha\uparrow1).\label{eq:angle-critical-limit}
\end{align}
\end{prop}

\begin{proof}
By Lemma~\ref{ep:angle-unique}, \(h_\alpha\) changes sign
from positive to negative at \(\phi_\alpha\).
We test the sign at two different scales, with \(x>0\) fixed.

\smallskip
\noindent\emph{The Euler limit.}
By \eqref{ep:J-explicit},
\(J_\alpha(v)=\cos v+O(\alpha)\) uniformly for \(0\le v\le\pi\).
Hence \eqref{ep:normalized-H-derivative} gives
\(h_\alpha'(\phi)=-2+o(1)\) uniformly on
\([\pi/2-\alpha x,\pi/2)\) as \(\alpha\downarrow0\).
Using the value of \(h_\alpha(\pi/2)\), we obtain
\[
 \frac{h_\alpha(\pi/2-\alpha x)}{\alpha}
 =-\frac{1}{1-\alpha}\int_0^{\pi/2}\sin^\alpha t\,\dd t+2x+o(1)
 \longrightarrow 2x-\frac\pi2 .
\]
Taking \(x\) on either side of \(\pi/4\) gives
\((\pi/2-\phi_\alpha)/\alpha\to\pi/4\).
The slope estimate follows from \(m_\alpha=\cot(\pi/2-\phi_\alpha)\).

\smallskip
\noindent\emph{The SQG limit.}
Put \(\varepsilon=1-\alpha\). The value of \(h_\alpha(0+)\) and the
monotonicity of \(J_\alpha\) give
\[
 h_\alpha(0+)=\alpha\frac{2^\varepsilon-1}{\varepsilon}
 \int_0^\pi\sin^\alpha t\,\dd t\longrightarrow2\log 2,
 \qquad |\varepsilon J_\alpha(v)|\le1\quad(0\le v\le\pi).
\]
For fixed \(y>0\), we have \(\sin^\varepsilon(2\sqrt\varepsilon\,y)\to1\)
since \(\varepsilon\log\varepsilon\to0\). At \(v=2\sqrt\varepsilon\,y\),
the integral in \eqref{ep:J-explicit} tends to \(2\) by dominated
convergence. Hence \(\varepsilon J_\alpha(2\sqrt\varepsilon\,y)\to-1\).
By \eqref{ep:normalized-H-derivative},
\[
 \sqrt\varepsilon\,h_\alpha'(\sqrt\varepsilon\,y)
 =(1+\varepsilon)\varepsilon^{-\varepsilon/2}
 \left(\frac{\sin(\sqrt\varepsilon\,y)}{\sqrt\varepsilon}\right)^{1-\varepsilon}
 \varepsilon J_\alpha(2\sqrt\varepsilon\,y)
 \longrightarrow -y .
\]
Since \(\sin(\sqrt\varepsilon\,y)\le\sqrt\varepsilon\,y\) and
\(\varepsilon^{-\varepsilon/2}\to1\), the absolute value is bounded
by \(C(1+y)\) on \((0,x)\) for small \(\varepsilon\).
Dominated convergence gives
\[
 h_\alpha(\sqrt\varepsilon\,x)
 =h_\alpha(0+)+\int_0^x\sqrt\varepsilon\,h_\alpha'(\sqrt\varepsilon\,y)\,\dd y
 \longrightarrow 2\log 2-\frac{x^2}{2}.
\]
Taking \(x\) on either side of \(2\sqrt{\log 2}\) gives
\(\phi_\alpha/\sqrt\varepsilon\to2\sqrt{\log 2}\).
Now \(m_\alpha\sim\phi_\alpha\), proving \eqref{eq:angle-critical-limit}.
\end{proof}

\begin{proof}[Proof of Theorem~\ref{thm:intro-critical}]
Part~\textup{(i)} follows from Propositions~\ref{prop:angle-limits}
and~\ref{prop:critical-geometry}. For part~\textup{(ii)},
Corollary~\ref{cor:critical-supremum} gives the value and
nonattainment of \(I_1\), and Proposition~\ref{prop:critical-geometry}
gives the two asymptotic expansions.
\end{proof}

\begingroup
\renewcommand{\addcontentsline}[3]{}

\section*{Acknowledgments}

L.~Xue thanks Professors De Huang and Jiajun Tong for
helpful discussions on this problem.

L.~Xue is supported by the National Natural Science Foundation
of China (Grant Nos.~12271045, 12571245 and 12671270).
Z.~Xue is supported by the Postdoctoral Fellowship Program
of CPSF (Grant No.~GZB20260747) and the China Postdoctoral
Science Foundation (Grant No.~2026M793420).

\section*{Development of the work and use of AI}

Inspired by Huang and Tong~\cite{HuangTong}, we began studying
Sadovskii patches for the gSQG equation in late 2024.
Our initial attempt to solve the contour equation by Schauder's
fixed point theorem encountered substantial difficulties.
We then adapted the variational approach of Choi, Jeong and
Sim~\cite{Choi.In-Jee.Sim.2025} and completed a preliminary
draft of the existence proof before using AI in this project.

Subsequent discussions with ChatGPT (OpenAI) helped us connect
the variational and free boundary approaches. Using a
four-dimensional lift and a rearrangement argument, we
established the graph structure of every maximizer. This
allowed us to derive the contour equation and study the
geometry of the free boundary. We also proved nonexistence in the graph class for
\(1\le\alpha<2\).

In the Euler case, the connection between the two approaches
was also clarified by Huang and Tong~\cite{HuangTongDuality}
and Qin, Sim and Woo~\cite{QSWrigidity}. After developing
our rearrangement argument, we learned of the latter work
and adapted its second-variation method to prove convexity
of the maximizing patches for all \(0<\alpha<1\).

We used ChatGPT to explore mathematical ideas, develop and
check proofs, and improve the exposition. We have reviewed
and verified the mathematical arguments and take full
responsibility for the content of this paper.

\endgroup

\end{document}